\documentclass[10pt,reqno]{amsart}
\usepackage[margin=0.9in]{geometry}
\usepackage{amsthm, amsmath,amsfonts,amssymb,euscript,graphics,color,slashed,bm}
\usepackage{graphicx,cite}
\usepackage{float}
\usepackage{placeins,needspace}
\usepackage{hyperref}
\usepackage{mathrsfs}
\usepackage{comment}
\usepackage{import}
\usepackage{latexsym}
\usepackage[makeroom]{cancel}

\def\inte#1{
	\displaystyle\mathop{#1\kern0pt}^\circ }

\DeclareRobustCommand{\rev}[1]{{\color{blue}#1}}
\makeatletter
\let\nsoriginalbiblabel\@biblabel
\renewcommand*{\@biblabel}[1]{\rev{\nsoriginalbiblabel{#1}}}
\makeatother

\let\al=\alpha

\let\e=\varepsilon

\let\r=\rho

\let\f=\frac

\let\wt=\widetilde

\def\cB{{\mathcal B}}

\def\cD{{\mathcal D}}
\def\cE{{\mathcal E}}

\def\cK{{\mathcal K}}

\def\cN{{\mathcal N}}

\def\cS{{\mathcal S}}

\def\virgp{\raise 2pt\hbox{,}}
\def\cdotpv{\raise 2pt\hbox{;}}

\def\C{\mathop{\mathbb C\kern 0pt}\nolimits}
\def\DD{\mathop{\mathbb D\kern 0pt}\nolimits}
\def\EE{\mathop{{\mathbb E \kern 0pt}}\nolimits}
\def\K{\mathop{\mathbb K\kern 0pt}\nolimits}
\def\N{\mathop{\mathbb N\kern 0pt}\nolimits}
\def\Q{\mathop{\mathbb Q\kern 0pt}\nolimits}
\def\R{\mathop{\mathbb R\kern 0pt}\nolimits}
\def\SS{\mathop{\mathbb S\kern 0pt}\nolimits}
\def\ZZ{\mathop{\mathbb Z\kern 0pt}\nolimits}
\def\TT{\mathop{\mathbb T\kern 0pt}\nolimits}
\def\P{\mathop{\mathbb P\kern 0pt}\nolimits}

\newcommand{\Z}{{\ZZ}}

\def\dv{\mbox{div}}
\def\dive{\mathop{\rm div}\nolimits}

\def\na{\nabla}
\def\p{\partial}

\newcommand{\beq}{\begin{equation}}
	\newcommand{\eeq}{\end{equation}}
\newcommand{\ben}{\begin{eqnarray}}
	\newcommand{\een}{\end{eqnarray}}
\newcommand{\beno}{\begin{eqnarray*}}
	\newcommand{\eeno}{\end{eqnarray*}}

\newcommand{\vv}[1]{\boldsymbol{#1}}
\newcommand{\wrefL}{\vv w^L}
\newcommand{\urefL}{\vv u^L}
\newcommand{\ewL}{\vv w_e}
\newcommand{\euL}{\vv u_e}
\newcommand{\RcutL}{\vv R_{\mathrm{cut}}^L}

\newcommand{\HstabL}{\vv H_{\mathrm{stab}}^L}

\def\div{\text{div}\,}
\def\curl{\text{curl}\,}

\newtheorem{theorem}{Theorem}[section]
\newtheorem{lemma}[theorem]{Lemma}

\newtheorem{remark}[theorem]{Remark}

\numberwithin{equation}{section}

\usepackage{titlesec}
\titleformat{\section}{\vskip5pt\large\bfseries}{\thesection.}{0.5em}{\centering\vspace{3pt}}
\titleformat{\subsection}{\vskip5pt\normalsize\bfseries}{\thesubsection.}{0.5em}{}

\begin{document}
\title[]
{Large-box Fourier spectral approximation\\ of the 3D Navier-Stokes equations on $\R^3$}

\author[]{Ling-Bing He}
\address[L.B. He]{Department of Mathematical Sciences, Tsinghua University\\ Beijing, China}
\email{hlb@tsinghua.edu.cn}

\author[]{Buyang Li}
\address[B. Li]{Department of Applied Mathematics, The Hong Kong Polytechnic University\\  Hung Hom, Hong Kong}
\email{buyang.li@polyu.edu.hk}

\author[]{Li Xu}
\address[L. Xu]{School of Mathematical Sciences, Beihang University\\  100191 Beijing, China}
\email{xuliice@buaa.edu.cn}

\author[]{Fangyan Yao}
\address[F. Yao]{Department of Applied Mathematics, The Hong Kong Polytechnic University\\  Hung Hom, Hong Kong}
\email{fangyan.yao@polyu.edu.hk}

\subjclass[2020]{Primary 35Q30; Secondary 65M12, 65M15, 65M70, 76D05.}

\keywords{incompressible Navier--Stokes equations; vorticity formulation; large-box approximation; Fourier spectral method; Lawson--Euler integrator; convergence; error estimates.}

\begin{abstract}
We develop and analyze a large-box Fourier spectral approximation to the three-dimensional incompressible Navier--Stokes equations in $\mathbb R^3$. In the vorticity formulation, the velocity is recovered by the periodic Poisson reconstruction, and the periodic solution is compared with the localized exact fields $(\varphi_L\vv u,\varphi_L\vv w)$; the cutoff residual is estimated in terms of the exact solution. The periodic model is discretized by a dealiased Fourier spectral method in space and a first-order Lawson--Euler (integrating-factor Euler) scheme in time. For strong solutions in $H^k(\R^3)$ with $k\ge3$, under a space--time energy bound and a weighted $H^{k-1}(\R^3)$ condition on the initial vorticity, we prove convergence in $H^1(Q_{2L})$ for the vorticity and in $W^{1,6}(Q_{2L})\cap L^\infty(Q_{2L})$ for the velocity. The total error bound consists of $O(L^{-1})$ from the box truncation, $O((N/L)^{-(k-2)})$ from the spectral resolution, and $O(\tau)$ from the time discretization. If the energy bound for the exact solution is uniform in time, the error bound and the thresholds for the box size $L$, the ratio $N/L$ and the time step $\tau$ are independent of the existence time $T$.
\end{abstract}

\maketitle
  
\setcounter{tocdepth}{1}
	
\section{Introduction}
\subsection{Problem formulation and literature review}
The three-dimensional incompressible Navier-Stokes equations (INS) are stated as follows:
\beq\label{eq:INS}
\left\{
\begin{aligned}
&\p_t\vv u+\vv u\cdot\na\vv u-\Delta\vv u=-\na p,\quad t>0,\,\,x\in\R^3,\\
&\dive\,\vv u=0,\\ 
&\vv u|_{t=0}=\vv u_0,
\end{aligned}
\right.
\eeq
where $\vv u=(u^1(t,x),u^2(t,x),u^3(t,x))$ and $p=p(t,x)$ represent the velocity field and the scalar pressure of the fluid, respectively, and $\vv u_0$ is the divergence-free initial velocity. This system models the motion of a viscous, incompressible fluid in the whole space $\R^3$, with the divergence-free condition reflecting the incompressibility of the fluid. For finite-energy velocities, the Biot--Savart formula shows that system \eqref{eq:INS} is equivalent to the following equations for the vorticity $\vv w:=\curl\vv u$: 
\beq\label{eq:vorticity}
\left\{
\begin{aligned}
&\p_t\vv w+\vv u\cdot\na\vv w-\Delta\vv w=\vv w\cdot\na\vv u,\quad t>0,\,\,x\in\R^3,\\
&\vv u=(-\Delta)^{-1}\na\times\vv w,\\ 
&\vv w|_{t=0}=\curl\vv u_0=:\vv w_0.
\end{aligned}
\right.
\eeq

\medskip

{The Cauchy problem \eqref{eq:INS} was first studied by Leray \cite[Section~31]{Leray}, who constructed global weak solutions with finite energy for arbitrary divergence-free initial data in $L^2(\R^3)$. However, the regularity and uniqueness of such weak solutions remain major open problems, except for initial data with special structures. For divergence-free initial velocities in the Schwartz class, the unique local $H^1$ mild solution of the unforced problem is in fact smooth; see Leray \cite[Sections~18--19]{Leray} and Tao \cite[Theorem~5.4(ii)--(iv)]{Tao13}. Koch and Tataru \cite[Theorem~2]{KT01} obtained global mild solutions for divergence-free initial data that are {sufficiently} small in the scale-invariant space $\mathrm{BMO}^{-1}(\R^3)$. For the Cauchy problem on bounded domains, Fujita and Kato \cite[Theorems~1.1--1.4]{Fujita-Kato} proved local-in-time existence and uniqueness of strong solutions for divergence-free initial data in the critical Sobolev space $H^{1/2}(\Omega)$, with global existence for sufficiently small data; see also Temam \cite[Theorem~3.2]{Temam1} and \cite[Charpter III]{Temam} for the corresponding existence theory in $H^1(\Omega)$. On the torus $\mathbb{T}^3=(\mathbb{R}/2\pi\mathbb{Z})^3$, the same Fujita-Kato type local and small-data global theory holds for zero-mean, divergence-free initial data in $H^{1/2}(\mathbb{T}^3)$ (see \cite{Ch-Ga}). Going beyond the small-data assumption, Chemin and Gallagher \cite[Theorem 1]{Ch-Ga} proved  global well-posedness in $H^{1/2}(\mathbb{T}^3)$ under a nonlinear smallness condition that allows the initial data to be arbitrarily large in the scale-invariant space $B^{-1}_{\infty,\infty}(\mathbb{T}^3)$. They also constructed explicit examples of such large data \cite[Theorem~2]{Ch-Ga}.

A recent preprint of OpenAI \cite[Theorem~1.1]{OpenAINS26} claims finite-time blowup for the INS on $\R^3$: the flow starts from rest, is driven by a smooth force compactly supported in space and time, and its velocity becomes unbounded in finite time while the kinetic energy stays bounded. A companion preprint \cite[Theorem~1.1]{OpenAIEuler26} makes the analogous claim for the unforced Euler equations, namely finite-time blowup of the velocity gradient from smooth, compactly supported, divergence-free initial data.}

On the numerical side, most rigorous numerical analysis concerns flows on bounded domains or on the torus, where the issues of truncating the INS from $\R^3$ to a bounded domain do not arise. On bounded or periodic domains, error estimates of numerical solutions to the time-dependent INS equations have been established on finite intervals $[0,T]$ under the assumption that a sufficiently regular strong solution exists throughout the interval. Examples include error estimates for finite element spatial discretization \cite{Heywood-Rannacher} and projection methods \cite{ELiu} (also see Guermond, Minev and Shen \cite{GMS}). On a fixed three-dimensional periodic cube, C.~Wang \cite[Theorems~4.1 and~5.1]{Wang21NS} proved error estimates for fully discrete Fourier pseudospectral schemes. On the two-dimensional torus, D.~Li \cite[Theorems~1.12--1.13]{DongLi21} obtained uniform-in-time maximum-norm bounds for the Fourier--Galerkin vorticity starting from bounded, mean-zero data, with a sufficiently small time step in the fully discrete case. Cheng, Luo and Wang \cite[Theorem~4.8]{CLWFourier} proved error estimates for a semi-implicit Fourier--Galerkin method on a common local time interval, uniformly for viscosities $0\leq\nu\leq1$. Related results include convergence of nonlinear Galerkin approximations for the two-dimensional periodic equations \cite[Section~5.1]{MarionTemam} and positive-time error estimates for computing solutions of the two-dimensional INS equations with initial values in the critical $L^2$ space \cite{LRZZ}. For the periodic Korteweg--de Vries equation, which also has a quadratic transport term, Cao, Li, Wu and Yao \cite[Theorem~2.1 and Corollary~2.5]{CLWYKdV} proved convergence of a filtered Fourier integrator in $H^{-1/2}$ for initial data in $H^s$, $-1/2<s\leq0$, with the Fourier cutoff coupled to the time step.

For the INS on $\R^2$ and $\R^3$, Beale and Majda \cite[pp.~244--245]{BealeMajda} discretized the equations in time by composing the exact Euler and heat flows. For sufficiently regular initial velocities with integrable vorticity, they bounded the velocity error by $O(\nu\tau)$ for standard splitting and $O(\nu\tau^2)$ for symmetric splitting, where $\nu$ is the viscosity and $\tau$ the time step. These bounds hold on any fixed finite interval in two dimensions and on a sufficiently short interval in three dimensions. On $\R^2$, Flandoli, Olivera and Simon \cite[Theorem~1.3 and Remark~1.5]{FOS20} proved that as the number of particles tends to infinity, the mollified vorticity of their stochastic particle system converges in probability to the vorticity uniformly on compact subsets.

For divergence-free $H^1$ initial velocities suitably truncated on expanding planar no-slip domains $\Omega_R=R\Omega_1$, Kelliher \cite[Theorem~8.1]{Kelliher08} proved convergence to the whole-plane solution in $L^\infty(0,T;L^2(\Omega_R))$, with convergence of the velocity gradients in $L^2(0,T;L^2(\Omega_R))$. Robinson \cite[Theorem~7.1]{Robinson} studied the three-dimensional INS equations on expanding periodic boxes: assuming that the extended periodic initial velocities converge in $H^1(\R^3)$ to the whole-space initial velocity, and the whole-space solution is strong on $[0,T]$, he proved that the extended velocities of the periodic solutions converge to the whole-space velocity in $L^r(0,T;H^1(\R^3))$ for every $1\le r<\infty$.

O\.za\'nski \cite[Theorem~1]{Ozanski} considered a ball $B_R$ with zero velocity on its boundary and the same compactly supported, divergence-free $C^5$ initial velocity as in the whole space. If the whole-space velocity is bounded in $H^5(\R^5)\cap W^{5,\infty}(\R^3)$ on $[0,T]$, then for each $0<a<3/2$ and all sufficiently large $R$, the velocity-gradient error is $O(R^{-a})$ in $L^\infty(0,T;L^2(B_R))$. The pressure-gradient error has the same rate in $L^p(0,T;L^2(B_R))$ for $1<p<\infty$. The results also hold for noncompact initial data under weighted bounds on the initial vorticity and its derivatives, using a divergence-free correction of the cutoff initial velocity on the ball (see \cite[Corollary~2]{Ozanski}). In dimensions $n\geq3$, Li and Su \cite{LiSu26} compared the continuous solutions on $\R^n$ and on a ball with no-slip boundary conditions, and estimated higher spatial derivatives of the velocity and pressure errors in $L^q$ for compactly supported initial velocities under a smallness condition on the corresponding Stokes flow.

He, Li, Xu and Yao \cite[Theorem~1.1]{HLXY1} derived error estimates for the velocity and vorticity when the INS on $\R^3$ is approximated by the INS on a periodic box $Q_{2L}=[-2L,2L]^3$. Assuming an $H^2$ energy and the corresponding dissipation bound for the whole-space strong solution on $[0,T]$, and requiring $\langle x\rangle^\gamma\vv u_0$, $\langle x\rangle^\beta\vv w_0$ and $\langle x\rangle^\beta\na\vv w_0$ to lie in $L^2(\R^3)$ with $3/2<\gamma<5/2$ and $\gamma\leq\beta\leq\gamma+1$, they compared the periodic and whole-space fields directly on $Q_{2L}$. This gave an $O(L^{-\gamma})$ velocity error in $L^2(Q_{2L})$ and an $O(L^{-\beta})$ vorticity error in $H^1(Q_{2L})$, for $t\in[0,T]$. Both rates are sharp over their weighted data class \cite[Theorem~1.4]{HLXY1}. Their analysis focuses on approximating the continuous whole-space problem with a large-box formulation, without addressing the additional errors introduced by numerical discretization in practical computations.

The aim of this paper is to estimate the total error incurred when approximating a whole-space INS flow on a periodic box using a Fourier spectral method in space and the Lawson--Euler method in time. Our estimate applies to noncompact initial velocities without a smallness assumption, provided the whole-space solution remains strong on $[0,T]$ and satisfies the energy and dissipation  bound below. A weighted $L^2$ condition on the initial vorticity and its derivatives allows us to bound the errors in the computed velocity and vorticity due to box truncation, Fourier discretization, and time stepping. For a fixed bound on the energy and dissipation of the whole-space solution, both the resulting error estimate and the requirements on the box size, spatial resolution, and time step are independent of $T$.

\subsection{Numerical scheme and main result}\label{subsection:main_results}
To construct a numerical approximation for the INS, we first truncate the problem from $\R^3$ to a large box $Q_{2L}=[-2L,2L]^3$ as follows:
\beq\label{eq:INS on torus}
\left\{\begin{aligned}
&\p_t\vv w_p^L+\vv u_p^L\cdot\na\vv w_p^L-\Delta\vv w_p^L=\vv w_p^L\cdot\na\vv u_p^L,\quad(t,x)\in(0,T]\times Q_{2L},\\
&-\Delta\vv u_p^L=\na\times\vv w_p^L,\qquad\int_{Q_{2L}}\vv u_p^L\,dx=0,\\
&\vv w_p^L|_{t=0}=\na\times(\varphi_L\vv u_0),\quad x\in Q_{2L},
\end{aligned}\right.
\eeq
with periodic boundary conditions for $\vv w_p^L$ and $\vv u_p^L$ on $Q_{2L}$. Here $\varphi\in C_c^\infty(\R^3)$ is a cut-off function satisfying
\beq\label{eq:cut-off} 
0\leq\varphi(x)\leq 1,\quad
\varphi(x)=\left\{\begin{aligned}
&1,\quad x\in Q_1:=[-1,1]^3,\\
&0,\quad x\notin Q_{2}:=[-2,2]^3,
\end{aligned}\right.\quad\text{and}\quad \varphi_L(x):=\varphi\bigl(x/L\bigr).
\eeq

The velocity is reconstructed from the periodic Poisson relation used in \cite{HLXY1} and normalized to have zero mean. {In \cite{HLXY1}, the periodic velocity is normalized by prescribing its integral to equal $\int_{\R^3}{\vv u_0\,dx}$; this integral vanishes for divergence-free $\vv u_0\in L^1(\R^3)$ (since $\widehat{\vv u}_0$ is continuous at the origin and $\xi\cdot\widehat{\vv u}_0(\xi)=0$ implies $\widehat{\vv u}_0(\vv 0)=\vv 0$). Imposing zero mean directly removes the $L^1(\R^3)$ assumption and thus covers non-integrable data.} The curl form of the initial condition ensures that the periodic vorticity is divergence-free, and, by periodicity, it has zero mean. As detailed in Remark \ref{rmk:recover}, any sufficiently smooth solution $(\vv u_p^L,\vv w_p^L)$ of \eqref{eq:INS on torus} with periodic boundary conditions and the initial condition $\vv w_p^L|_{t=0}=\na\times(\varphi_L\vv u_0)$  satisfies $\operatorname{div}\vv u_p^L=\operatorname{div}\vv w_p^L=0$ and $\int_{Q_{2L}}\vv w_p^L\,dx=0$; moreover, \eqref{eq:INS on torus} is precisely the INS in vorticity form on the periodic box $Q_{2L}$, and the reconstructed velocity satisfies $\na\times\vv u_p^L=\vv w_p^L$.

\medskip 

Before defining the numerical scheme, we introduce the Fourier projector $\Pi_N$. It acts on the frequencies $\vv k=(k_1,k_2,k_3)\in\Z^3$ with \(\|\vv k\|_{\infty}:=\max\{|k_1|,|k_2|,|k_3|\}\leq N\). For a periodic function $f$ on $Q_{2L}$, it is defined by
\begin{align}\label{def:pin}
(\Pi_N f)^{(\vv k)} =
\begin{cases}
f^{(\vv k)}, & \text{if } \|\vv k\|_{\infty} \le N,\\
0, & \text{if } \|\vv k\|_{\infty}  > N,
\end{cases}
\end{align}
where $f^{(\vv k)}$ denotes the Fourier coefficient given by $f^{(\vv k)}:=\int_{Q_{2L}}f(x)e^{-i\vv k\cdot\f{\pi x}{2L}}\,dx$. We also denote by $I_N$ the trigonometric interpolation operator such that for any \(f\in H^s(Q_{2L})\) with \(s>\frac32\), the function \(I_Nf\in\mathcal P_N\) (the space of trigonometric polynomials of degree at most $N$) satisfies
\begin{align}\label{def:in}
(I_N f)(x)=f(x)  \ \ {\rm for} \  \  x\in D^3,
\end{align}
where
\[
D=\left\{2L\cdot\frac{2n}{2N+1}: n=-N,\ldots,N\right\}.
\]
The grid $D^3$ has $2N+1$ points per direction, with mesh
width $h=4L/(2N+1)$.

We use a Fourier spectral discretization in space and the first-order Lawson--Euler method in time, obtained by applying explicit Euler after the integrating-factor transformation \cite[Section~2.7]{HO10}. 
We divide the time interval $[0,T]$ into $M$ subintervals of size $\tau=\f{T}{M}$ as follows
\beno 
[0,T]=\bigcup_{n=0}^{M-1}[t_n,t_{n+1}],\quad t_n=n\tau.
\eeno

Given \(\vv w^0=\Pi_N[\na\times(\varphi_L\vv u_0)]\), for \(n\ge0\), we define the iterative scheme
\begin{equation}\label{eq:scheme}
\left\{
\begin{aligned}
&-\Delta\vv u^n=\na\times\vv w^n,\qquad\int_{Q_{2L}}\vv u^n\,dx=0,\\
&\vv w^{n+1}
=
e^{\tau\Delta}\vv w^n
+\tau e^{\tau\Delta}\,
\mathcal N_N(\vv w^n,\vv u^n),
\end{aligned}
\right.
\end{equation}
where 
\beq\label{eq:NN-def}
\mathcal N_N(\vv w,\vv u)
:=\Pi_N\Big[(\Pi_N \vv w)\cdot(\Pi_N\nabla \vv u)-(\Pi_N \vv u)\cdot(\Pi_N\nabla \vv w)\Big].
\eeq

At each step, we solve the Poisson equation for $\vv u^n$ in Fourier space and then compute $\mathcal N_N(\vv w^n,\vv u^n)$. Since each quadratic product $f$ in \eqref{eq:NN-def} belongs to $\mathcal P_{2N}$, its outer projection satisfies $\Pi_N f=\Pi_N I_{2N}f$, where $I_{2N}$ can be evaluated by FFT. Equivalently, we zero-pad the Fourier coefficients of the factors to $P>3N$ grid points per direction, multiply on this grid, and retain the modes $\|\vv k\|_\infty\le N$. Since the product has no frequencies beyond $2N$ in any direction, {the discarded modes with $N<\|\vv k\|_\infty\le 2N$ do not alias into the retained range.}

The Poisson reconstruction gives a divergence-free velocity. The initial vorticity $\vv w^0=\Pi_N[\na\times(\varphi_L\vv u_0)]$ is divergence-free and, by periodicity, has zero mean, since $\Pi_N$ commutes with derivatives and preserves the zero Fourier mode. Since $\vv w^n\in\mathcal P_N$ and $\vv u^n$ is obtained from $-\Delta\vv u^n=\na\times\vv w^n$, both $\vv w^n$ and $\vv u^n$ belong to $\mathcal P_N$. Moreover, whenever $\vv w^n$ is divergence-free,
\[
\mathcal N_N(\vv w^n,\vv u^n)
=\Pi_N\na\times(\vv u^n\times\vv w^n).
\]
Since a periodic curl is divergence-free and has zero mean, and since the heat semigroup preserves these two properties, the iteration in \eqref{eq:scheme} preserves them as well. Thus $\operatorname{div}\vv w^n=0$ and
$\int_{Q_{2L}}\vv w^n\,dx=0$ for every $n\geq0$.

\smallskip

Our error analysis assumes that a strong solution of the unforced system exists on $[0,T]$. Our main result is summarized in the following theorem.

\begin{theorem}[Numerical approximation]\label{thm:t5} Let $k\in\Z_{\geq 3}$ and $T>0$. Let $\vv u\in C([0,T];H^k(\R^3))$ be a strong solution to \eqref{eq:INS} with $\vv u_0\in H^k(\R^3)$ satisfying
\beq\label{eq:ansatz 1}
\sup_{0\leq t\leq T}\|\vv u\|_{H^k}^2+\int_0^T\|\na \vv u\|_{H^k}^2dt\leq \cE_{0,T},
\eeq
 and
\beq\label{eq:ansatz 2}
\langle x\rangle \nabla^j  \vv w_0 \in L^2(\mathbb{R}^3),\qquad \forall\, j=0,1,\dots, k-1,
\eeq
where $\cE_{0,T}>0$ is a given bound for the energy and dissipation of this solution on $[0,T]$.

Let $(\vv u^n,\vv w^n)$ denote the numerical solution defined in \eqref{eq:scheme}. Then
there exist $L_{0,T}^{w} := c_0^{w}e^{c\cE_{0,T}}\geq 1$, and constants $N_{0,T,L}^w:=\bigl(\wt c_0^w e^{c_*\cE_{0,T}^2}\bigr)^{\f{1}{k-2}}L$ and $\tau_{0,T}^w:=\bigl(\wt c_0^w e^{c_*\cE_{0,T}^2}\bigr)^{-1}$ such that for all $L\geq L_{0,T}^{w}$, $N\geq N_{0,T,L}^w$ and $0<\tau\leq\tau_{0,T}^w$,
\beq\label{eq:error}
\begin{aligned}
&\max_{0\leq n\leq M}\bigl(\|\vv w(t_n)-\vv w^n\|_{H^1(Q_{2L})}+\|\vv u(t_n)-\vv u^n\|_{W^{1,6}(Q_{2L})}+\|\vv u(t_n)-\vv u^n\|_{L^\infty(Q_{2L})}\bigr)\\
&\qquad{+\max_{0\leq n\leq M}\bigl(\|\vv w(t_n)\|_{H^1(\R^3\setminus Q_{2L})}+\|\vv u(t_n)\|_{W^{1,6}(\R^3\setminus Q_{2L})}+\|\vv u(t_n)\|_{L^\infty(\R^3\setminus Q_{2L})}\bigr)}\\
&\leq C_0^we^{C\cE_{0,T}^2}[(NL^{-1})^{-(k-2)}+\tau]+C_0^we^{C\cE_{0,T}}L^{-1}.
\end{aligned}\eeq
Here and in what follows, $c\geq 1$, $c_*\geq 1$ and $C\geq 1$ denote constants independent of the initial data, while $c_0^w\geq1$,  $\wt{c}_0^w\geq1$ and $C_0^w\geq1$ denote constants depending on $\|\vv u_0\|_{H^k}$ and $\sum_{j=0}^{k-1}\|\langle x\rangle\na^j\vv w_0\|_{L^2}^2$. All constants are independent of $T,L,N,\tau$, but may depend on the fixed $k$ and the cutoff function $\varphi$. Both $C$ and $C_0^w$ may vary from line to line. 
\end{theorem}
\begin{remark}\label{rmk:weighted-error-extension}
1). The error bound on the right-hand side (RHS) of \eqref{eq:error} consists of two terms of distinct origins. The first term $C_0^we^{C\cE_{0,T}^2}[(NL^{-1})^{-(k-2)}+\tau]$ stems from the numerical error for the periodic solution; it combines the Fourier error $(NL^{-1})^{-(k-2)}$ and the first-order temporal error $O(\tau)$.  For a fixed energy bound $\cE_{0,T}$, both its prefactor, and the thresholds $\tau_{0,T}^w,N_{0,T,L}^w$ are independent of $T$. The second term $C_0^we^{C\cE_{0,T}}L^{-1}$ is the domain-truncation error from replacing $\R^3$ by $Q_{2L}$; it contains the localization and periodic-comparison errors in Section~\ref{sec:main-idea}. Its prefactor and the box threshold $L_{0,T}^w$ are also independent of $T$ for a fixed energy bound.

2). The proof is carried out for the weight $\langle x \rangle$. Indeed, a stronger vorticity weight $\langle x\rangle^\gamma$ does not by itself imply an $O(L^{-\gamma})$ truncation error for arbitrary $\gamma>1$. For example, let $\vv u_0$ be the Leray projection of $\psi\vv e$ onto divergence-free fields, with $\psi$ smooth, radial and compactly supported of nonzero integral and $\vv e$ a constant unit vector. Then $\vv w_0=\nabla\psi\times\vv e$ is compactly supported,  while $\vv u_0$ has a dipole far-field of order $|x|^{-3}$. For a radial cutoff, the initialization error $\|\nabla\varphi_L\times\vv u_0\|_{L^2}$ is of order $L^{-5/2}$, ruling out the proposed rate for $\gamma>5/2$. Higher-order estimates must also account for this velocity cutoff error.
\end{remark}

\begin{remark}\label{rmk:threshold}
1). The {\it a priori} assumption \eqref{eq:ansatz 1} is standard. For divergence-free initial data $\vv u_0\in H^k(\R^3)$ with $k\geq1$, local strong-solution theory \cite[Theorem~5.4(ii)]{Tao13} gives $\vv u\in C([0,T];H^k(\R^3))\cap L^2(0,T;H^{k+1}(\R^3))$ on a sufficiently short interval, so that \eqref{eq:ansatz 1} holds.
If $\|\vv u_0\|_{H^k}$ is sufficiently small, the nonlinear term in the $H^k$ energy estimate is bounded by $C_k\|\vv u\|_{H^k}\|\nabla\vv u\|_{H^k}^2$ and can be absorbed by the dissipation. A standard continuation argument then gives \eqref{eq:ansatz 1} uniformly for all $T$. For the role of regularity assumptions in bounded-domain numerical analysis, see \cite{Heywood-Rannacher}. The condition \eqref{eq:ansatz 2} is a mild localization assumption on the initial vorticity and its derivatives.

2). Throughout this article, we treat $\cE_{0,T}$ as a fixed constant and do not track its explicit $T$-dependence, which is problem-specific.

3). When $\cE_{0,T}=\cE_{0}$ is independent of $T$, the threshold $L_{0,T}^w=c_0^{w}e^{c\cE_0}$ for the periodic large-box approximation to the INS is independent of $T$. By contrast, the sufficient threshold in \cite[Theorem~1.1]{HLXY1} is $c_0^w e^{c\cE_{0,T}}e^{C_0T}$ under the weighted velocity and vorticity assumptions adopted there.
\end{remark}

\subsection{Main idea of the proof.}\label{sec:main-idea} The proof of Theorem \ref{thm:t5} proceeds along the chain of approximations 
\[
(\vv u,\vv w)
\longrightarrow
(\vv u^L,\vv w^L)
\longrightarrow
(\vv u_p^L,\vv w_p^L)
\longrightarrow
(\vv u^n,\vv w^n),	
\] 
where $(\vv u^L,\vv w^L)=(\varphi_L\vv u,\varphi_L\vv w)$ are the localized exact fields used in \cite{HLXY1}, $(\vv u_p^L,\vv w_p^L)$ is the periodic large-box solution, and $(\vv u^n,\vv w^n)$ is the fully discrete solution. The total error is thus decomposed as
\[
\begin{aligned}
(\vv u,\vv w)-(\vv u^n,\vv w^n)
={}&\bigl[(\vv u,\vv w)-(\vv u^L,\vv w^L)\bigr]
+\bigl[(\vv u^L,\vv w^L)-(\vv u_p^L,\vv w_p^L)\bigr]+\bigl[(\vv u_p^L,\vv w_p^L)-(\vv u^n,\vv w^n)\bigr].
\end{aligned}
\]
The analysis proceeds in three steps:

{\bf Step 1. Propagation of the weighted Sobolev energy.} In their analysis of a moving-window Fourier spectral method for the Schr\"odinger equation, Iserles, Li and Yao \cite[Sections~4.1--4.2]{ILY} used spatial decay to estimate the error introduced by a smooth cutoff. Likewise, we propagate the weighted Sobolev energy of the vorticity $\vv w$, which controls the far-field tail of the vorticity and is used to estimate the cutoff residual. By integration by parts and the basic energy identity, the weighted energy bound for the vorticity depends on the energy bound $\cE_{0,T}$ and on the polynomial factor $T^{\lceil \gamma \rceil-1}$, where $\lceil \gamma \rceil$ denotes the smallest integer not less than $\gamma$, the exponent of the weight; in particular, for the first-order weight $\gamma=1$, it depends on $T$ only through $\cE_{0,T}$  (see Theorem \ref{cor:c1}).

Consequently, the vorticity residual is estimated by direct integration by parts; this leaves the square-integrable factor $\|\na\vv u(t)\|_{H^{k-1}}$. Combined with the first-order weighted $L^2$ estimate for the vorticity, i.e., the bound for $\sum_{j=0}^{k-1}\|\langle x\rangle\na^j\vv w\|_{L^2}$, this yields a truncation error of order $L^{-1}$ without an additional factor of $T$. For higher weights, however, the bound on the weighted vorticity energy in Theorem~\ref{cor:c1} grows at most polynomially in $T$ for fixed $\cE_{0,T}$.

{\bf Step 2. Comparison with the periodic large-box solution.} We compare $\vv w^L$ with the periodic vorticity $\vv w_p^L$ on $Q_{2L}$ and estimate the cutoff residual, leading to the closure of the large-box error via the full periodic dissipation. 

More precisely, let $\vv u_e=\vv u^L-\vv u_p^L,\,\vv w_e=\vv w^L-\vv w_p^L$; then $\vv w_e$ satisfies a semilinear heat equation whose nonlinear terms include $\vv w_e\cdot\na\vv u_e$. Since $\vv w_e\cdot\na\vv u_e$ is defined on $Q_{2L}$, it cannot be estimated as on $\R^3$, where the diffusion controls it. Indeed, on $Q_{2L}$ the Sobolev embedding inequality (see Lemma \ref{lem:Sobolev}) produces an additional lower-order term $\|\vv w_e\|_{L^2}^2$, since the estimate for $\vv u_e$ is recovered from that for $\vv w_e$ via an elliptic equation. This may cause an additional $T$-dependent factor in the estimate. 

To overcome this difficulty, we decompose $\vv w_e$ into the two parts as follows 
\beno 
\vv w_e:=\overline{\vv w_e}+\vv z_L,\quad \overline{\vv w_e}:=\f{1}{|Q_{2L}|}\int_{Q_{2L}}\vv w_e\,dx,
\eeno
where $\int_{Q_{2L}}\vv z_L\,dx=0$. 
The mean $\overline{\vv w_e}$ satisfies 
\beq\label{eq:intro 1}
|\overline{\vv w_e}|\lesssim L^{-\f32}\|\na\vv u\|_{L^2},\quad |\overline{\vv w_e}|\lesssim L^{-\f52}\|\vv u\|_{L^2},
\eeq
where the first bound is used when integrating $\|\na\vv u\|_{L^2}^2$ in time, and the second when an additional factor $L^{-1}$ is needed.  The estimate for $\vv w_e$ is thus reduced to that for $\vv z_L$, which also satisfies a semilinear heat equation, and the problematic term $\vv w_e\cdot\na\vv u_e$ is reduced to $\vv z_L\cdot\na\vv u_e$. The estimate for $\vv u_e$ is then recovered from $\vv z_L$ and $\overline{\vv w_e}$. Moreover, $\vv z_L$ satisfies the zero-mean condition, which allows the Sobolev embedding inequality for $\vv z_L$ to take the same form as on $\R^3$ (see Lemma \ref{lem:Sobolev}), without the lower-order term $\|\vv z_L\|_{L^2}^2$. This together with \eqref{eq:intro 1} ensures that the nonlinear error terms are absorbed by the dissipation, which removes an explicit dependence on $T$ from the lower bound on $L$.

{\bf Step 3. Discretization and error combination.} We discretize the periodic large-box problem by the Fourier spectral projection and the exponential (Lawson--Euler) time integrator. Since both the periodic and numerical solutions are divergence-free and zero-mean, the Fourier discretization uses a periodic zero-mean Poisson inverse operator and a divergence-free projected initial vorticity. We then derive the equation for the velocity error and obtain its $H^2(Q_{2L})$ estimate.  More precisely, denoting by $\vv e_u^n$ the velocity error at $t_n=n\tau$, we obtain the iteration scheme 
\beno 
\vv{e}_u^{n+1}= e^{\tau\Delta}\,\vv{e}_u^n
  +\tau\,\Phi^{n+1}+\vv\rho^{n+1},
\eeno
where $\tau\,\Phi^{n+1}$ and $\vv\rho^{n+1}$ are source terms. 

To control these source terms, we introduce the full heat dissipation for the velocity error
\beno
\cD_n:=\|\vv{e}_u^{n}\|_{H^2}^2-\|e^{\tau\Delta}\vv{e}_u^{n}\|_{H^2}^2.
\eeno
Then we derive 
\beq\label{eq:intro 2}
\tau\|\na e^{\tau\Delta}\,\vv{e}_u^n\|_{H^2}^2\leq\f12\cD_n,\quad \tau\|\na\,\vv{e}_u^n\|_{H^1}^2\leq C\cD_n.
\eeq 
Both inequalities follow from the heat-semigroup estimates in Lemma~\ref{lem:heat-decay} for $0<\tau\le1$. Hence, via \eqref{eq:intro 2}, $\cD_n$ absorbs the quadratic error terms. 
The second inequality in \eqref{eq:intro 2} is crucial: it ensures that the error bound, the threshold for the Fourier truncation $N/L$, and the threshold for the time step $\tau$ all carry no additional dependence on $T$. The vorticity error in $H^1(Q_{2L})$ and the velocity error in $W^{1,6}(Q_{2L})\cap L^\infty(Q_{2L})$ follow from the velocity error in $H^2(Q_{2L})$. The resulting spectral and temporal errors are then combined with the large-box error from Step 2 to yield the total error bound.

\medskip
\noindent
{\bf Organization of the paper.}
Section 2 collects notations, definitions and technical lemmas used throughout the article. Section 3 proves the propagation of the weighted vorticity energy. Section 4 compares the periodic large-box approximation with the localized exact fields and proves the first-order truncation estimate. Section 5 analyzes the Fourier spectral and Lawson--Euler discretization of the periodic problem and completes the proof of Theorem \ref{thm:t5}. Section 6 reports the numerical experiments.

\section{Preliminaries}
\subsection{Notation and periodic Fourier operators}
The notation $f\lesssim g$ means that $f\leq Cg$ for some constant $C>0$. Similarly, $g\gtrsim f$ is equivalent to $f\lesssim g$, and $f\sim g$ means that both $f\lesssim g$ and $g\lesssim f$ hold. For vectors $\vv a=(a_1,a_2,a_3)$ and $\vv b=(b_1,b_2,b_3)$, the components of the tensor $\vv a\otimes\vv b$ are defined by $(\vv a\otimes \vv b)_{jk}=a_j b_k$, and those of the matrix $\na\vv a$ are given by $(\na\vv a)_{jk}=\p_ka_j$.

The notation $C\geq 1$ represents a generic constant, which may change from line to line. Specific constants of this type are denoted by $c,c_1,c_2,...$ or $C_1,C_2,...$. The notation $C_0^w\geq1$ denotes a constant depending on $\|\vv u_0\|_{H^k}$ and $\sum_{j=0}^{k-1}\|\langle x\rangle\na^j\vv w_0\|_{L^2}^2$, which may vary from line to line. Specific constants depending on the same parameters as that of $C_0^w$ are denoted by $c_0^w, c_{01}^w, c_{02}^w,...$ or $C_{01}^w, C_{02}^w,...$. Unless otherwise stated, constants may depend on the fixed regularity indices, exponents, and cutoff $\varphi$, but are independent of $T,L,N,\tau$. In Section~3, they may also depend on the fixed weight exponent $\gamma$.

For $k\in\Z_{\geq 1}$, we denote by  $\na^kf$ the collection of all partial derivatives $\p^\al f$ with $|\al|=k$ where $\al\in(\Z_{\geq 0})^3$. We use $\na^0 f=f$.
If $A,\,B$ are two operators, $[A,B]:=AB-BA$ denotes their commutator.
	
Let $\Omega\subset\R^3$. When the domain is clear from context, we use $\|\cdot\|_{L^p}$ to denote the standard $L^p(\Omega)$-norm for $1\leq p \leq \infty$. For any $s\in\R$, $H^s(\Omega)$ denotes the classical $L^2$-based inhomogeneous Sobolev space equipped with the norm $\|\cdot\|_{H^s}$.  The $L^2(\Omega)$-inner product of functions $f$ and $g$ is defined by
\beno 
(f\,|\,g):=\int_{\Omega}f\cdot\overline{g}\,dx.
\eeno
For vector- or tensor-valued functions, the product in the integral is understood componentwise. For $m\in\Z_{\geq1}$, the $H^m(\Omega)$-inner product of functions $f$ and $g$ is given by
\beno 
(f\,|\,g)_{H^m}:=\sum_{|\al|\leq m}\int_{\Omega}\p^\al f\cdot\overline{\p^\al g}\,dx.
\eeno

For $m\in\Z_{\geq 1}$ and $p\in[1,\infty]$, the $L^p$-based Sobolev space is denoted by $W^{m,p}(\Omega)$, equipped with the norm $\|\cdot\|_{W^{m,p}}$. We set $W^{0,p}(\Omega)=L^p(\Omega)$.

Let $Q_{aL}:=[-aL,aL]^3$ with $a>0$. For any periodic function $f$ on $Q_{aL}$, its Fourier expansion is
\beno 
f(x)=\f{1}{(2aL)^3}\sum_{\vv k\in\Z^3}f^{(\vv k)}e^{i\f{\pi \vv k}{aL}\cdot x},
\eeno
where the Fourier coefficients $\{f^{(\vv k)}\}_{\vv k\in\Z^3}$ are defined by
\beno 
f^{(\vv k)}:=\int_{Q_{aL}}f(x)e^{-i\f{\pi \vv k}{aL}\cdot x}dx.
\eeno
Here $f^{(\vv k)}$ is used on every $Q_{aL}$ whenever the domain is unambiguous. 

Whenever the domain is clear from context, the operators $\Pi_N$ defined in \eqref{def:pin} and $I_N$ defined in \eqref{def:in} are also used on $Q_{aL}$.

\subsection{Analytic tools}
This subsection collects the Fourier, interpolation, Sobolev, product, and div--curl estimates used in the analysis. All constants in this subsection may depend on the fixed constant $a >0$ appearing in $Q_{aL}$.

\begin{lemma}[Fourier expansion]\label{lem:Fourier}
For any smooth periodic function $f$ on $Q_{aL}$ with $a>0$,  we have
\beq\label{eq:Fourier norm}\begin{aligned}
\|f\|_{L^2(Q_{aL})}^2&=(2aL)^{-3}\sum_{\vv k\in\Z^3}|f^{(\vv k)}|^2,\\
\|\na^l f\|_{L^2(Q_{aL})}^2&\sim(2aL)^{-3}\sum_{\vv k\in\Z^3}\left|\f{\pi\vv k}{aL}\right|^{2l}\cdot|f^{(\vv k)}|^2,\quad\forall\, l\in\Z_{\geq 1}.
\end{aligned}\eeq
\end{lemma}


As a consequence of Lemma~\ref{lem:Fourier}, we obtain the following
Bernstein-type estimates.  These estimates are the
scaled-torus version of the standard Bernstein inequalities; see
\cite[Theorems~2.2--2.3, pp.~19--21]{Guo} for the one-dimensional estimates and
\cite[Lemma~3.5]{ILY} for the scaled version.
\begin{lemma}[Bernstein-type inequality]\label{lem:Bernstein}
Let $m\in\Z_{\geq0}$ and  $N\ge L\ge1$. For any smooth periodic function $f$ on $Q_{aL}$, we have
\beq\label{eq:Bernstein}\begin{aligned}
&\|\Pi_{N}  f\|_{H^m} \lesssim (NL^{-1})^m\|f\|_{L^2},\quad 
\|(I-\Pi_{N}) f\|_{L^2} \lesssim (NL^{-1})^{-m} \| f\|_{H^m}.
\end{aligned}\eeq
\end{lemma}



The next lemma is the Sobolev inequality on the periodic domain.
\begin{lemma}[Sobolev embedding]\label{lem:Sobolev}
Let $L\geq1$. For any smooth $2L$-periodic function $f$ on $Q_L$, there hold
\begin{align}\label{eq:sobolev}
&\|f\|_{L^6(Q_L)}\lesssim L^{-1}\|f\|_{L^2(Q_L)}+\|\na f\|_{L^2(Q_L)},\\
\label{lem:linfty-h2}
&\|f\|_{L^\infty(Q_L)}
\lesssim
\|\nabla f\|_{H^1(Q_L)}
+ L^{-3/2}\|f\|_{L^2(Q_L)}
\lesssim
\|f\|_{H^2(Q_L)}.
\end{align}
In particular, if $\int_{Q_{L}}f(x)\,dx=0$, there hold
\begin{align}\label{eq:poincare}
&L^{-1}\|f\|_{L^2(Q_L)}+\|f\|_{L^6(Q_L)}\lesssim \|\na f\|_{L^2(Q_L)},\quad
\|f\|_{L^\infty(Q_L)}\lesssim
\|\nabla f\|_{H^1(Q_L)}.
\end{align}
Moreover, \eqref{eq:sobolev}, \eqref{lem:linfty-h2} and \eqref{eq:poincare} remain valid on $Q_{aL}$. 
\end{lemma}
\begin{proof}
Assume that $f$ is a smooth $2L$-periodic function on $Q_L$. Defining 
\beno 
f_L(x):=f(Lx),\quad\forall\,x\in Q_1:=[-1,1]^3.
\eeno
we have for $1\leq p<\infty$,
\beq\label{eq:A 1}\begin{aligned}
&\|f_L\|_{L^p(Q_1)}=\bigl(\int_{Q_1}|f(Lx)|^pdx\bigr)^{\f{1}{p}}=L^{-\f{3}{p}}\|f\|_{L^p(Q_L)},\\
&\|\na^l f_L\|_{L^p(Q_1)}\sim L^{l-\f3p}\|\na^l f\|_{L^p(Q_L)},\quad\forall\, l\in\Z_{\geq 1}.
\end{aligned}
\eeq

The classical Sobolev inequality on $Q_1$ gives
\beno
\|f_L\|_{L^6(Q_1)}\lesssim\|f_L\|_{H^1(Q_1)}\lesssim\|f_L\|_{L^2(Q_1)}+\|\na f_L\|_{L^2(Q_1)}.
\eeno
This together with \eqref{eq:A 1} yields \eqref{eq:sobolev}. The same scaling proves \eqref{eq:sobolev} for all $f\in H^1(Q_L)$.

The estimate \eqref{lem:linfty-h2} holds for constant $f$. Now, assuming that $f$ is not constant, we first obtain
\begin{align*}
\|f\|_{L^\infty(Q_L)}
&\le \|f_L\|_{L^\infty(Q_1)} 
\le \sum_{1\le \|\vv k\|_{\infty}\le R} | f_L^{(\vv k)}|
   + \sum_{\|\vv k\|_{\infty}>R} |f_L^{(\vv k)}|
   + |f_L^{(\vv 0)}| \\
&\lesssim
R^{1/2}\|\nabla f_L\|_{L^2(Q_1)}
+ R^{-1/2}\|\nabla^2 f_L\|_{L^2(Q_1)}
+ \|f_L\|_{L^2(Q_1)},\quad\forall\, R>0.
\end{align*}
In the last inequality, we used the Cauchy--Schwarz inequality, Parseval's identity
and the estimates
\[
\sum_{1\leq\|\vv k\|_{\infty}\leq R}|\vv k|^{-2}\lesssim R,
\qquad
\sum_{\|\vv k\|_{\infty}>R}|\vv k|^{-4}\lesssim R^{-1}.
\]
Taking
$
R=\|\nabla^2 f_L\|_{L^2(Q_1)}\|\nabla f_L\|_{L^2(Q_1)}^{-1}, $ we derive
\[
\|f\|_{L^\infty(Q_L)}
\lesssim
\|\nabla f_L\|_{L^2(Q_1)}^{1/2}\|\nabla^2 f_L\|_{L^2(Q_1)}^{1/2}
+\|f_L\|_{L^2(Q_1)},
\]
which along with \eqref{eq:A 1} and $L\geq 1$ implies \eqref{lem:linfty-h2}. 

If $\int_{Q_L}f(x)\,dx=0$, then $\int_{Q_1}f_L(x)\,dx=0$. Using the Poincar\'e inequality, we obtain
\beno
\|f_L\|_{L^2(Q_1)}\lesssim\|\na f_L\|_{L^2(Q_1)},
\eeno
which together with \eqref{eq:A 1} implies 
\beno 
L^{-1}\|f\|_{L^2(Q_L)}\lesssim \|\na f\|_{L^2(Q_L)}.
\eeno 
This together with \eqref{eq:sobolev} implies the first inequality in \eqref{eq:poincare}. The second inequality in \eqref{eq:poincare} is a consequence of the proof of \eqref{lem:linfty-h2}. This completes the proof of the lemma.
\end{proof}

The Moser-type product estimate on $Q_{aL}$ is given in the following lemma.

\begin{lemma}[Moser-type product estimate]\label{lem:kp}
Let $L\geq1$ and $m\in \Z_{\geq 0}$, and let \(2\le p_1, q_1, p_2, q_2 \le \infty\) satisfy $\frac{1}{p_1} + \frac{1}{q_1} =\frac{1}{p_2} + \frac{1}{q_2} =\frac12$. For any $f\in W^{m,p_1}(Q_L)\cap L^{q_2}(Q_L),\,
g\in W^{m,p_2}(Q_L)\cap L^{q_1}(Q_L)$, we have
\beq\label{eq:morse estimate}
\| fg\|_{H^m} \lesssim \| f\|_{W^{m,p_1}} \| g\|_{L^{q_1}} + \| g\|_{W^{m,p_2}} \| f\|_{L^{q_2}}.
\eeq
In particular, there hold
\begin{equation}\label{eq:one lower product}
\|fg\|_{H^m}\lesssim\|f\|_{H^{m+1}}\|g\|_{H^{m+1}}.
\end{equation}
and, for $2\leq p,q\leq\infty$ with $1/p+1/q=1/2$, there holds
\begin{equation}\label{eq:leibniz holder product}
\|fg\|_{H^m}\lesssim\|f\|_{W^{m,p}}\|g\|_{W^{m,q}}.
\end{equation}
Moreover, \eqref{eq:morse estimate}, \eqref{eq:one lower product} and \eqref{eq:leibniz holder product} are also valid on $Q_{aL}$ and $\R^3$.
\end{lemma}
\begin{proof} We first derive \eqref{eq:morse estimate}.  
For $m=0$, it follows directly from H\"older's inequality. For $m=1$,  H\"older's inequality yields
\beq\label{eq:A 2b} 
\|fg\|_{H^1}\lesssim\|fg\|_{L^2}+\|(\na f)g+f\na g\|_{L^2}\lesssim\|f\|_{W^{1,p_1}}\|g\|_{L^{q_1}}+\|f\|_{L^{q_2}}\|\na g\|_{L^{p_2}}.
\eeq
This establishes \eqref{eq:morse estimate} for $m=1$.

Let $m\in\Z_{\geq 2}$. For any $1\leq |\al|\leq m$, the Leibniz rule yields
\beq\label{eq:A 2a} 
\|\p^\al(fg)\|_{L^2}\lesssim\sum_{\beta\leq\al}\|\p^\beta f\|_{L^{p}}\|\p^{\al-\beta}g\|_{L^{q}},
\eeq
where $p,q\in[2,\infty]$ and $\f{1}{p}+\f{1}{q}=\f12$. 

When $1\leq|\beta|\leq |\al|-1$, we take
\beq\label{eq:A 2}
\f1p=\f{1}{p_1}\cdot\f{|\beta|}{|\al|}+\f{1}{q_2}\cdot\Bigl(1-\f{|\beta|}{|\al|}\Bigr),
\quad \f1q=\f{1}{p_2}\cdot\Bigl(1-\f{|\beta|}{|\al|}\Bigr)+\f{1}{q_1}\cdot\f{|\beta|}{|\al|}.
\eeq

Let $f_L(x):=f(Lx)$ and $g_L(x):=g(Lx)$ for $x\in Q_1$. Scaling gives
\beno 
\|\p^\beta f\|_{L^{p}(Q_L)}=L^{-|\beta|+\f3p}\|\p^\beta f_L\|_{L^p(Q_1)},\quad \|\p^{\al-\beta} g\|_{L^{q}(Q_L)}=L^{-|\al-\beta|+\f3q}\|\p^{\al-\beta} g_L\|_{L^q(Q_1)},
\eeno
which together with $\f{1}{p}+\f{1}{q}=\f12$ implies
\beq\label{eq:A 3}
\|\p^\beta f\|_{L^{p}(Q_L)}\|\p^{\al-\beta} g\|_{L^{q}(Q_L)}\lesssim L^{-|\al|+\f32}\|\p^\beta f_L\|_{L^p(Q_1)}\|\p^{\al-\beta} g_L\|_{L^q(Q_1)}.
\eeq

Applying Gagliardo-Nirenberg interpolation inequality on $Q_1$ with \eqref{eq:A 2} gives
\beno\begin{aligned}
&\|\p^\beta f_L\|_{L^p(Q_1)}\lesssim\|f_L\|_{W^{|\al|,p_1}(Q_1)}^{\f{|\beta|}{|\al|}}\cdot\|f_L\|_{L^{q_2}(Q_1)}^{1-\f{|\beta|}{|\al|}},\quad
\|\p^{\al-\beta} g_L\|_{L^q(Q_1)}\lesssim\|g_L\|_{W^{|\al|,p_2}(Q_1)}^{1-\f{|\beta|}{|\al|}}\cdot\|g_L\|_{L^{q_1}(Q_1)}^{\f{|\beta|}{|\al|}},
\end{aligned}\eeno
which implies
\beq\label{eq:A 4}
\begin{aligned}
\|\p^\beta f_L\|_{L^p(Q_1)}\|\p^{\al-\beta} g_L\|_{L^q(Q_1)}&\lesssim\bigl(\|f_L\|_{W^{|\al|,p_1}(Q_1)}\|g_L\|_{L^{q_1}(Q_1)}\bigr)^{\f{|\beta|}{|\al|}}\\
&\qquad\cdot\bigl(\|g_L\|_{W^{|\al|,p_2}(Q_1)}\|f_L\|_{L^{q_2}(Q_1)}\bigr)^{1-\f{|\beta|}{|\al|}}.
\end{aligned}\eeq

By the definitions of $f_L$, for $j\in\Z_{\geq 0}$ and $r\in[1,\infty]$, we have
\beno 
\|f_L\|_{W^{j,r}(Q_1)}\lesssim\sum_{l=0}^j\|\na^l[f(Lx)]\|_{L^r(Q_1)}\lesssim\sum_{l=0}^jL^{l-\f3r}\|\na^lf(x)\|_{L^r(Q_L)}\lesssim L^{j-\f3r}\|f\|_{W^{j,r}(Q_L)}.
\eeno
Using this estimate and $\f{1}{p_1}+\f{1}{q_1}=\f{1}{p_2}+\f{1}{q_2}=\f12$, we derive from \eqref{eq:A 3} and \eqref{eq:A 4} that
\beno\begin{aligned}
\|\p^\beta f\|_{L^{p}(Q_L)}\|\p^{\al-\beta} g\|_{L^{q}(Q_L)}&\lesssim 
\bigl(\|f\|_{W^{|\al|,p_1}(Q_L)}\|g\|_{L^{q_1}(Q_L)}\bigr)^{\f{|\beta|}{|\al|}}\bigl(\|g\|_{W^{|\al|,p_2}(Q_L)}\|f\|_{L^{q_2}(Q_L)}\bigr)^{1-\f{|\beta|}{|\al|}},
\end{aligned}\eeno
which implies
\beq\label{eq:A 5}
\|\p^\beta f\|_{L^{p}}\|\p^{\al-\beta} g\|_{L^{q}}
\lesssim \|f\|_{W^{|\al|,p_1}(Q_L)}\|g\|_{L^{q_1}(Q_L)}+\|g\|_{W^{|\al|,p_2}(Q_L)}\|f\|_{L^{q_2}(Q_L)},
\eeq
provided that $1\leq|\beta|\leq |\al|-1$.

For $\beta=\vv 0$, we take  $(p,q)=(q_2,p_2)$; for $\beta=\al$, we take $(p,q)=(p_1,q_1)$. In both cases, applying H\"older's inequality yields \eqref{eq:A 5}. Hence, we derive from \eqref{eq:A 2a} that
\beq\label{eq:A 6}
\|\p^\al(fg)\|_{L^2}\lesssim\|f\|_{W^{|\al|,p_1}(Q_L)}\|g\|_{L^{q_1}(Q_L)}+\|g\|_{W^{|\al|,p_2}(Q_L)}\|f\|_{L^{q_2}(Q_L)},\quad\forall\, 1\leq|\al|\leq m,
\eeq
which together with \eqref{eq:A 2b} yields \eqref{eq:morse estimate}. 

\smallskip

In particular, taking $p_1=p_2=6$ and $q_1=q_2=3$, we derive from \eqref{eq:morse estimate} that 
\begin{align*}
\|fg\|_{H^m}
&\lesssim\|f\|_{W^{m,6}}\|g\|_{L^3}
+\|g\|_{W^{m,6}}\|f\|_{L^3}
\lesssim \|f\|_{H^{m+1}}\|g\|_{H^{m+1}},
\end{align*}
where we used  $L\geq 1$, \eqref{eq:sobolev} and $\|f\|_{L^3}\leq\|f\|_{L^2}^{\f12}\|f\|_{L^6}^{\f12}\overset{\eqref{eq:sobolev}}{\lesssim} \|f\|_{H^1}$ in the last inequality. This establishes \eqref{eq:one lower product}.

Finally, taking $p_1=q_2=p$ and $p_2=q_1=q$ in \eqref{eq:morse estimate}, we obtain \eqref{eq:leibniz holder product}. The lemma is proved.
\end{proof}

The last lemma is about the weighted div--curl estimate.
\begin{lemma}[div-curl]\label{lem:div-curl}
Let $\lambda(x)$ be a smooth positive function on $\R^3$. For any smooth vector field $\vv v\in H^1(\R^3)$ satisfying 
\beno 
\sqrt\lambda\na\vv v\in L^2(\R^3),\quad\f{|\na\lambda|}{\sqrt\lambda}\vv v\in L^2(\R^3),
\eeno 
we have
\beq\label{eq:div-curl}
\|\sqrt\lambda\na\vv v\|_{L^2}^2\leq2\|\sqrt\lambda\dive\vv v\|_{L^2}^2+2\|\sqrt\lambda\curl\vv v\|_{L^2}^2+9\Bigl\|\f{|\na\lambda|}{\sqrt\lambda}\vv v\Bigr\|_{L^2}^2.
\eeq
\end{lemma}
\begin{proof}
For any smooth vector field $\vv v$, we have
\beno 
-\Delta\vv v=\curl\curl\vv v-\na\dive\vv v.
\eeno
Taking the $L^2$-inner product of this identity with $\lambda\vv v$ yields
\beno\begin{aligned}
\int_{\R^3}\lambda|\na\vv v|^2dx&=-\int_{\R^3}\sum_{j=1}^3\p_j\vv v\cdot\p_j\lambda\vv v\,dx+\int_{\R^3}\curl\vv v\cdot\curl(\lambda\vv v)dx+\int_{\R^3}\dive\vv v\cdot\dive(\lambda\vv v)dx\\
&\leq\int_{\R^3}\lambda|\curl\vv v|^2dx+\int_{\R^3}\lambda|\dive\vv v|^2dx+3\int_{\R^3}|\na\lambda|\cdot|\na\vv v|\cdot|\vv v|dx\\
&\overset{\text{Young}}{\leq}\int_{\R^3}\lambda|\curl\vv v|^2dx+\int_{\R^3}\lambda|\dive\vv v|^2dx+\f92\int_{\R^3}\f{|\na\lambda|^2}{\lambda}|\vv v|^2dx+\f12\int_{\R^3}\lambda|\na\vv v|^2dx,
\end{aligned}\eeno
which implies
\beno 
\|\sqrt\lambda\na\vv v\|_{L^2}^2\leq2\|\sqrt\lambda\dive\vv v\|_{L^2}^2+2\|\sqrt\lambda\curl\vv v\|_{L^2}^2+9\Bigl\|\f{|\na\lambda|}{\sqrt\lambda}\vv v\Bigr\|_{L^2}^2.
\eeno
This establishes \eqref{eq:div-curl} and completes the proof of the lemma.
\end{proof}
\begin{remark}
In applications, we take $\lambda=\langle x\rangle^{2\gamma}$, which  satisfies
\beno
|\na\lambda|\lesssim|\lambda|.
\eeno
Hence, \eqref{eq:div-curl} becomes
\beno
\|\sqrt\lambda\na\vv v\|_{L^2}^2\lesssim\|\sqrt\lambda\dive\vv v\|_{L^2}^2+\|\sqrt\lambda\curl\vv v\|_{L^2}^2+\bigl\|\sqrt\lambda\vv v\bigr\|_{L^2}^2.
\eeno
In particular, for a smooth divergence-free vector field $\vv u$,  taking $\vv v=\p^\al\vv u$ with $\al\in(\Z_{\geq0})^3$ and $|\al|\geq 1$, we obtain
\beq\label{eq:div-curl 1}
\|\sqrt\lambda\na\p^\al\vv u\|_{L^2}^2\lesssim\|\sqrt\lambda\p^\al(\curl\vv u)\|_{L^2}^2+\bigl\|\sqrt\lambda\na^{|\al|}\vv u\bigr\|_{L^2}^2.
\eeq

For $m\in\Z_{\geq 1}$ , we can iterate \eqref{eq:div-curl 1} to derive 
\beq\label{eq:div-curl 2}
\|\sqrt\lambda\na^{m+1}\vv u\|_{L^2}^2\lesssim\sum_{l=1}^m\|\sqrt\lambda\na^l(\curl\vv u)\|_{L^2}^2+\bigl\|\sqrt\lambda\na\vv u\bigr\|_{L^2}^2.
\eeq
Using this estimate and \eqref{eq:div-curl}, for $m\in\Z_{\geq 0}$, we obtain
\beq\label{eq:div-curl 3}
\|\sqrt\lambda\na^{m+1}\vv u\|_{L^2}^2\lesssim\sum_{l=0}^m\|\sqrt\lambda\na^l(\curl\vv u)\|_{L^2}^2+\Bigl\|\f{|\na\lambda|}{\sqrt\lambda}\vv u\Bigr\|_{L^2}^2.
\eeq
\end{remark}

\subsection{Periodic elliptic reconstruction}
The periodic velocity $\vv u_p^L$ is determined by the Poisson equation together with the zero-mean condition $\int_{Q_{2L}}\vv u_p^L\,dx=0$ in \eqref{eq:INS on torus}. To solve for $\vv u_p^L$ from \eqref{eq:INS on torus} and derive the corresponding estimate, we introduce the zero-mean inverse operator $\cK_L$ on the periodic box $Q_{2L}$, defined by
\begin{equation}\label{eq:periodic velocity operator}
\mathcal K_L\vv q:=(-\Delta)^{-1}\na\times\vv q,
\qquad \int_{Q_{2L}}\mathcal K_L\vv q\,dx=\vv 0.
\end{equation}
Denoting by $\xi_{\vv k}:=\pi\vv k/(2L)$, there holds
\beq\label{eq:periodic a}
(\mathcal K_L\vv q)^{(\vv k)}
=\frac{i\xi_{\vv k}\times\vv q^{(\vv k)}}{|\xi_{\vv k}|^2}\quad(\vv k\ne\vv0)\quad\text{and}
\quad (\mathcal K_L\vv q)^{(\vv0)}=\vv 0.
\eeq
This is the periodic Poisson inverse, with no cutoff of a convolution kernel.

\begin{lemma}[Periodic elliptic estimates]\label{lem:velocity-operator}
Let $L\geq1$ and $r\in\Z_{\geq1}$. For any smooth  periodic vector field $\vv q$ on $Q_{2L}$, we have $\dive (\mathcal K_L\vv q)=0$ and
\beq\label{eq:l8}
L^{-1}\|\mathcal K_L\vv q\|_{L^2}\lesssim\|\vv q\|_{L^2},
\qquad
\|\na^r\mathcal K_L\vv q\|_{L^2}\lesssim\|\na^{r-1}\vv q\|_{L^2}\lesssim\|\vv q\|_{H^{r-1}},
\eeq
Moreover, if $\dive\,\vv q=0$ and $\int_{Q_{2L}}\vv q\,dx=0$, we have
\[
\na\times\mathcal K_L\vv q=\vv q.
\]
\end{lemma}
\begin{proof} By the definition of $\cK_L$, we first have $\dive (\mathcal K_L\vv q)=0$. 

By the definition of $\cK_L$ and the fact that $|\xi_{\vv k}|\geq\pi/(2L)$ for $\vv k\ne\vv 0$, using \eqref{eq:Fourier norm}, we obtain 
\begin{align*}
&L^{-2}\|\mathcal K_L\vv q\|_{L^2}^2
\leq (4L)^{-3}\sum_{\vv k\ne\vv 0}
 L^{-2}|\xi_{\vv k}|^{-2}|\vv q^{(\vv k)}|^2
\leq \frac{4}{\pi^2}\|\vv q\|_{L^2}^2,\\
&\|\na^l\mathcal K_L\vv q\|_{L^2}^2
\lesssim (4L)^{-3}\sum_{\vv k\ne\vv 0}
 |\xi_{\vv k}|^{2(l-1)}|\vv q^{(\vv k)}|^2
\lesssim\|\na^{l-1}\vv q\|_{L^2}^2,\qquad l\in\Z_{\geq1},
\end{align*}
which yields \eqref{eq:l8}. 



If $\dive\vv q=0$ and
$\int_{Q_{2L}}\vv q\,dx=0$, we have 
\beno 
i\xi_{\vv k}\cdot\vv q^{(\vv k)}=0\quad(\vv k\in\Z^3),\quad \vv q^{(\vv 0)}=\vv 0,
\eeno 
which along with \eqref{eq:periodic a} implies
 that
$\bigl(\na\times\mathcal K_L\vv q\bigr)^{(\vv 0)}=\vv 0=\vv q^{(\vv 0)}$ and 
\beno 
\bigl(\na\times\mathcal K_L\vv q\bigr)^{(\vv k)}
=i\xi_{\vv k}\times\frac{i\xi_{\vv k}\times\vv q^{(\vv k)}}{|\xi_{\vv k}|^2}
=\f{i\xi_{\vv k}}{|\xi_{\vv k}|^2}\bigl(i\xi_{\vv k}\cdot\vv q^{(\vv k)}\bigr)+\vv q^{(\vv k)}=\vv q^{(\vv k)},
\quad\vv k\ne\vv0.
\eeno
Thus, we obtain $\na\times\mathcal K_L\vv q=\vv q$, which completes the proof of the lemma.
\end{proof}

\section{Propagation of the weighted vorticity energy}
To control the residuals produced by the localization $\varphi_L\vv u$ and $\varphi_L\vv w$, we require the following theorem on the propagation of the weighted energies of the exact solution.

\begin{theorem}[Propagation of weighted vorticity]\label{cor:c1}
Let $\gamma>0$, $k\in\Z_{\geq 2}$ and let $\vv u\in C([0,T];H^k(\R^3))$ be a solution to \eqref{eq:INS} satisfying \eqref{eq:ansatz 1}.
Assume that
\beq\label{eq:ansatz 3}
\langle x\rangle^\gamma\vv w_0,\, \langle x\rangle^\gamma\na \vv w_0,\, \cdots,\, \langle x\rangle^\gamma\na^{k-1} \vv w_0\in L^2(\R^3).
\eeq
Then the following estimate holds
\beq\label{eq:propagation 2}
\begin{aligned}
&\sup_{0\leq t\leq T}\sum_{j=0}^{k-1}\|\langle x\rangle^\gamma\na^j\vv w\|_{L^2}^2
	+\sum_{j=0}^{k-1}\int_0^T\|\langle x\rangle^\gamma\na\na^j\vv w\|_{L^2}^2d\tau\\
&\leq Ce^{C\cE_{0,T}}(1+T^{\lceil \gamma \rceil-1})\Bigl(\|\vv u_0\|_{L^2}^2+\sum_{j=0}^{k-1}\|\langle x\rangle^\gamma\na^j\vv w_0\|_{L^2}^2\Bigr),
\end{aligned}\eeq
where $\lceil \gamma \rceil$ denotes the smallest integer not less than $\gamma$ and $C$ may depend on $k$ and $\gamma$.
\end{theorem}
\begin{proof}
Since $\cS(\R^3)$ is dense in $H^{k-1}(\R^3)$ and weighted $H^{k-1}(\R^3)$, it suffices to prove \eqref{eq:propagation 2} for $\vv w\in C((0,T];\cS(\R^3))$ (see \cite{Temam}).  We now divide the proof into several steps.

{\bf Step 1. Estimate for $\p^\al\vv w$ with $|\al|\leq k-1$.}
 Applying $\p^\al$ to the vorticity equation in \eqref{eq:vorticity} yields
\beq\label{eq:w 1} 
\p_t(\p^\al\vv w)-\Delta(\p^\al\vv w)=-\vv u\cdot\na(\p^\al\vv w)-[\p^\al,\vv u]\cdot\na\vv w+\p^\al(\vv w\cdot\na\vv u).
\eeq
Taking $L^2$-inner product of \eqref{eq:w 1} with $\langle x\rangle^{2\gamma}\p^\al\vv w$ leads to
\beq\label{eq:w 2}\begin{aligned} 
&\f12\f{d}{dt}\|\langle x\rangle^\gamma\p^\al\vv w\|_{L^2}^2-\bigl(\Delta(\p^\al\vv w)\,|\,\langle x\rangle^{2\gamma}\p^\al\vv w\bigr)=-\bigl(\vv u\cdot\na(\p^\al\vv w)\,|\,\langle x\rangle^{2\gamma}\p^\al\vv w\bigr)\\
&\qquad-\bigl([\p^\al,\vv u]\cdot\na\vv w\,|\,\langle x\rangle^{2\gamma}\p^\al\vv w\bigr)+\bigl(\p^\al(\vv w\cdot\na \vv u)\,|\,\langle x\rangle^{2\gamma}\p^\al\vv w\bigr)
\end{aligned}\eeq

For the term $-\bigl(\Delta(\p^\al\vv w)\,|\,\langle x\rangle^{2\gamma}\p^\al\vv w\bigr)$,  integration by parts shows
\beno\begin{aligned} 
-(\Delta(\partial^\alpha \vv w) \,|\, \langle x\rangle^{2\gamma}\partial^\alpha \vv w)&= \|\langle x\rangle^\gamma \nabla \partial^\alpha \vv w\|_{L^2}^2+2\gamma\int_{\R^3}(\langle x\rangle^{2\gamma-2} x\cdot\nabla)\partial^\alpha \vv w \cdot\partial^\alpha\vv wdx\\
&=\|\langle x\rangle^\gamma \nabla \partial^\alpha \vv w\|_{L^2}^2-\gamma\int_{\R^3}\na\cdot(\langle x\rangle^{2\gamma-2} x)|\partial^\alpha \vv w|^2dx\\
&\geq\|\langle x\rangle^\gamma \nabla \partial^\alpha \vv w\|_{L^2}^2-\gamma(2\gamma+3)\|\langle x\rangle^{\gamma-1}\partial^\alpha \vv w\|_{L^2}^2,
\end{aligned}\eeno
which together with \eqref{eq:w 2} implies
\beq\label{eq:w 3}
\begin{aligned}
&\f12\f{d}{dt}\|\langle x\rangle^\gamma\p^\al\vv w\|_{L^2}^2+\|\langle x\rangle^\gamma \nabla \partial^\alpha \vv w\|_{L^2}^2\leq (2\gamma^2+3\gamma)\|\langle x\rangle^{\gamma-1} \partial^\alpha \vv w\|_{L^2}^2-\bigl(\vv u\cdot\na(\p^\al\vv w)\,|\,\langle x\rangle^{2\gamma}\p^\al\vv w\bigr)\\
&\qquad\qquad\qquad-\bigl([\p^\al,\vv u]\cdot\na\vv w\,|\,\langle x\rangle^{2\gamma}\p^\al\vv w\bigr)+\bigl(\p^\al(\vv w\cdot\na \vv u)\,|\,\langle x\rangle^{2\gamma}\p^\al\vv w\bigr).
\end{aligned}\eeq

{\bf Step 2. Estimates for the right-hand side (RHS) of \eqref{eq:w 3}.}

{\it Step 2.1. Estimate for $\bigl(\vv u\cdot\na(\p^\al\vv w)\,|\,\langle x\rangle^{2\gamma}\p^\al\vv w\bigr)$.} Integration by parts together with $\dv\,\vv u=0$ gives
\beno\begin{aligned}
\bigl|\bigl(\vv u\cdot\na(\p^\al\vv w)\,|\,\langle x\rangle^{2\gamma}\p^\al\vv w\bigr)\bigr|
&=\bigl|-\f12\bigl(\vv u\cdot\na(\langle x\rangle^{2\gamma})\,|\,|\p^\al\vv w|^2\bigr)\bigr|
\leq\gamma\|\vv u\|_{L^\infty}\|\langle x\rangle^\gamma \partial^\alpha \vv w\|_{L^2}\|\langle x\rangle^{\gamma-1} \partial^\alpha \vv w\|_{L^2}\\
&\lesssim\|\na\vv u\|_{H^1}\|\langle x\rangle^\gamma \partial^\alpha \vv w\|_{L^2}\|\langle x\rangle^{\gamma-1} \partial^\alpha \vv w\|_{L^2},
\end{aligned}\eeno 
which together with Young's inequality implies
\beq\label{eq:w 4}
\bigl|\bigl(\vv u\cdot\na(\p^\al\vv w)\,|\,\langle x\rangle^{2\gamma}\p^\al\vv w\bigr)\bigr|
\leq\f14\|\langle x\rangle^{\gamma-1} \partial^\alpha \vv w\|_{L^2}^2+C\|\na\vv u\|_{H^1}^2\|\langle x\rangle^\gamma \partial^\alpha \vv w\|_{L^2}^2.
\eeq

{\it Step 2.2. Estimate for $\bigl([\p^\al,\vv u]\cdot\na\vv w\,|\,\langle x\rangle^{2\gamma}\p^\al\vv w\bigr)$.} For $1\leq|\al|\leq k-1$, Leibniz' rule gives 
\beno\begin{aligned} 
\bigl|\bigl([\p^\al,\vv u]\cdot\na\vv w\,|\,\langle x\rangle^{2\gamma}\p^\al\vv w\bigr)\bigr|
&\lesssim\sum_{\beta<\al}\|\p^{\al-\beta}\vv u\|_{L^\infty}\|\langle x\rangle^\gamma\partial^{\beta} \na\vv w\|_{L^2}\|\langle x\rangle^\gamma \partial^\alpha \vv w\|_{L^2}\\
&\lesssim\|\na\vv u\|_{H^{|\al|+1}}\sum_{l=0}^{|\al|-1}\|\langle x\rangle^\gamma\na^l\na\vv w\|_{L^2}\|\langle x\rangle^\gamma \partial^\alpha \vv w\|_{L^2},
\end{aligned}\eeno
which implies 
\beq\label{eq:w 5}
\begin{aligned}
\bigl|\bigl([\p^\al,\vv u]\cdot\na\vv w\,|\,\langle x\rangle^{2\gamma}\p^\al\vv w\bigr)\bigr|
&\lesssim\sum_{l=0}^{|\al|-1}\|\langle x\rangle^\gamma\na^l\na\vv w\|_{L^2}\cdot\|\na\vv u\|_{H^{k}}\|\langle x\rangle^\gamma \partial^\alpha \vv w\|_{L^2}.
\end{aligned}\eeq

{\it Step 2.3. Estimate for $\bigl(\p^\al(\vv w\cdot\na \vv u)\,|\,\langle x\rangle^{2\gamma}\p^\al\vv w\bigr)$.} For $|\al|=0$, integration by parts together with $\div\vv w=0$ yields
\beno
\bigl(\vv w\cdot\na \vv u\,|\,\langle x\rangle^{2\gamma}\vv w\bigr)=-\bigl(\langle x\rangle^{2\gamma}\vv u\,|\,\vv w\cdot\na\vv w\bigr)
-2\gamma\bigl( \vv u\cdot\vv w\,|\,\vv w\cdot\langle x\rangle^{2(\gamma-1)}x\bigr),
\eeno
which implies
\beq\label{eq:w 6}\begin{aligned}
\bigl|\bigl(\vv w\cdot\na \vv u\,|\,\langle x\rangle^{2\gamma}\vv w\bigr)\bigr|
&\leq\|\vv u\|_{L^\infty}\bigl(\|\langle x\rangle^{\gamma}\na\vv w\|_{L^2}\|\langle x\rangle^{\gamma}\vv w\|_{L^2}
+2\gamma\|\langle x\rangle^{\gamma}\vv w\|_{L^2}\|\langle x\rangle^{\gamma-1}\vv w\|_{L^2}\bigr)\\
&\leq\f14\|\langle x\rangle^{\gamma-1}\vv w\|_{L^2}^2+\f{1}{4}\|\langle x\rangle^\gamma\na\vv w\|_{L^2}^2+C\|\na\vv u\|_{H^1}^2\|\langle x\rangle^\gamma\vv w\|_{L^2}^2,
\end{aligned}\eeq
where the last step uses $\|\vv u\|_{L^\infty}\lesssim\|\na\vv u\|_{H^1}$ and Young's inequality.

For $1\leq|\al|\leq k-1$, we first have
\beno\begin{aligned}
&\bigl|\bigl(\p^\al(\vv w\cdot\na \vv u)\,|\,\langle x\rangle^{2\gamma}\p^\al\vv w\bigr)\bigr|
\lesssim\|\langle x\rangle^\gamma\p^\al(\vv w\cdot\na \vv u)\|_{L^2}\|\langle x\rangle^\gamma \partial^\alpha \vv w\|_{L^2}\\
&\lesssim\Bigl(\sum_{\beta<\al}\|\langle x\rangle^\gamma\p^{\al-\beta}\vv w\|_{L^2}\|\p^{\beta}\na\vv u\|_{L^\infty}+\|\langle x\rangle^\gamma\vv w\|_{L^6}\|\p^{\al}\na\vv u\|_{L^3}\Bigr)\|\langle x\rangle^\gamma \partial^\alpha \vv w\|_{L^2}\\
&\lesssim\|\na\vv u\|_{H^{|\al|+1}}\Bigl(\sum_{l=0}^{|\al|-1}\|\langle x\rangle^\gamma\na^l\na\vv w\|_{L^2}+\|\langle x\rangle^{\gamma-1}\vv w\|_{L^2}\Bigr)\|\langle x\rangle^\gamma \partial^\alpha \vv w\|_{L^2},
\end{aligned}\eeno
which implies
\beq\label{eq:w 7}\begin{aligned}
\bigl|\bigl(\p^\al(\vv w\cdot\na \vv u)\,|\,\langle x\rangle^{2\gamma}\p^\al\vv w\bigr)\bigr|&
\lesssim\Bigl(\sum_{l=0}^{|\al|-1}\|\langle x\rangle^\gamma\na^l\na\vv w\|_{L^2}+\|\langle x\rangle^{\gamma-1}\vv w\|_{L^2}\Bigr)\cdot\|\na\vv u\|_{H^{k}}\|\langle x\rangle^\gamma \partial^\alpha \vv w\|_{L^2}. 
\end{aligned}\eeq

{\bf Step 3. Estimate for $\sum_{j=0}^{k-1}\|\langle x\rangle^\gamma\na^j\vv w\|_{L^2}$.} 
Using \eqref{eq:w 3}, \eqref{eq:w 4} and \eqref{eq:w 6}, we obtain 
\beq\label{eq:w 8}
\begin{aligned}
&\f{d}{dt}\|\langle x\rangle^\gamma\vv w\|_{L^2}^2+\f32\|\langle x\rangle^\gamma \nabla\vv w\|_{L^2}^2\leq (4\gamma^2+6\gamma+1)\|\langle x\rangle^{\gamma-1}\vv w\|_{L^2}^2+C\|\na\vv u\|_{H^k}^2\|\langle x\rangle^\gamma\vv w\|_{L^2}^2.
\end{aligned}\eeq

For $|\al|=j$ and $1\leq j\leq k-1$, using \eqref{eq:w 4}, \eqref{eq:w 5} and \eqref{eq:w 7}, and then summing \eqref{eq:w 3} over $|\al|=j$, we get
\beno
\begin{aligned}
&\f{d}{dt}\|\langle x\rangle^\gamma\na^j\vv w\|_{L^2}^2+2\|\langle x\rangle^\gamma \nabla^{j+1}\vv w\|_{L^2}^2\leq (4\gamma^2+6\gamma+\f12)\|\langle x\rangle^{\gamma-1} \na^j\vv w\|_{L^2}^2\\
&\qquad+C\Bigl(\sum_{l=0}^{j-1}\|\langle x\rangle^\gamma\na^l\na\vv w\|_{L^2}+\|\langle x\rangle^{\gamma-1}\vv w\|_{L^2}\Bigr)\cdot\|\na\vv u\|_{H^{k}}\|\langle x\rangle^\gamma \na^j\vv w\|_{L^2}\\
&\qquad+C\|\nabla\vv u\|_{H^1}^2\|\langle x\rangle^\gamma\nabla^j\vv w\|_{L^2}^2,
\end{aligned}\eeno
which together with Young's inequality shows 
\beq\label{eq:w 9}
\begin{aligned}
\f{d}{dt}\|\langle x\rangle^\gamma\na^j\vv w\|_{L^2}^2+2\|\langle x\rangle^\gamma \nabla^{j+1} \vv w\|_{L^2}^2&\leq(4\gamma^2+6\gamma+1)\sum_{l=0}^{j-1}\|\langle x\rangle^\gamma\na^{l+1}\vv w\|_{L^2}^2+\|\langle x\rangle^{\gamma-1}\vv w\|_{L^2}^2\\
&\qquad+C\|\na\vv u\|_{H^k}^2\|\langle x\rangle^\gamma\na^j\vv w\|_{L^2}^2.
\end{aligned}\eeq

Denoting by $a_\gamma:=4\gamma^2+6\gamma+1$, we define
\beno\begin{aligned}
E_w(t)&:=\sum_{j=0}^{k-1}2^{-j}a_{\gamma}^{-j}\|\langle x\rangle^\gamma \nabla^j \vv{w}\|_{L^2}^2,\quad
D_w(t):=\f32\cdot\sum_{j=0}^{k-1}2^{-j}a_\gamma^{-j}\|\langle x\rangle^\gamma \nabla^{j+1} \vv{w}\|_{L^2}^2.
\end{aligned}\eeno
Then we have
\beq\label{eq:w 10}
E_w(t)\sim\sum_{j=0}^{k-1}\|\langle x\rangle^\gamma \nabla^j \vv{w}\|_{L^2}^2,\quad D_w(t)\sim\sum_{j=0}^{k-1}\|\langle x\rangle^\gamma\na^{j+1} \vv{w}\|_{L^2}^2. 
\eeq

With $E_w(t)$ and $D_w(t)$, we deduce from \eqref{eq:w 8} and \eqref{eq:w 9} that
\beno
\begin{aligned}
\f{d}{dt}E_w(t)+D_w(t)&\leq\sum_{j=1}^{k-1}2^{-j}a_\gamma^{-(j-1)}\sum_{l=0}^{j-1}\|\langle x\rangle^\gamma\na^{l+1}\vv{w}\|_{L^2}^2\\
&\qquad+C\|\langle x\rangle^{\gamma-1}\vv w\|_{L^2}^2
+C\|\na\vv u\|_{H^k}^2\sum_{j=0}^{k-1}\|\langle x\rangle^\gamma\na^j\vv w\|_{L^2}^2.
\end{aligned}\eeno
Since 
\beno\begin{aligned}
\sum_{j=1}^{k-1}2^{-j}a_\gamma^{-(j-1)}\sum_{l=0}^{j-1}\|\langle x\rangle^\gamma\na^{l+1}\vv{w}\|_{L^2}^2
&=\sum_{l=0}^{k-2}\sum_{j=l+1}^{k-1}2^{-j}a_\gamma^{-(j-1)}\|\langle x\rangle^\gamma\na^{l+1}\vv{w}\|_{L^2}^2\\
&\leq\sum_{l=0}^{k-2}2^{-l}a_\gamma^{-l}\|\langle x\rangle^\gamma\na^{l+1}\vv{w}\|_{L^2}^2
\leq\f23 D_w(t),
\end{aligned}\eeno
using \eqref{eq:w 10}, we obtain 
\beno
\begin{aligned}
\f{d}{dt}E_w(t)+D_w(t)&\leq\f23 D_w(t)+C\|\langle x\rangle^{\gamma-1}\vv w\|_{L^2}^2+C\|\na\vv u\|_{H^k}^2\cdot E_w(t),
\end{aligned}\eeno
which implies
\beq\label{eq:w 11}
\f{d}{dt}E_w(t)+\f13 D_w(t)\leq C\|\langle x\rangle^{\gamma-1}\vv w\|_{L^2}^2+C\|\na\vv u\|_{H^k}^2\cdot E_w(t).
\eeq

Applying Gronwall's inequality to \eqref{eq:w 11} yields
\beno 
E_w(t)+\f13\int_0^tD_w(\tau)d\tau\leq\exp\Bigl(C\int_0^t\|\na\vv u\|_{H^k}^2d\tau\Bigr)\cdot\Bigl(E_w(0)+C\int_0^t\|\langle x\rangle^{\gamma-1}\vv w\|_{L^2}^2d\tau\Bigr),
\eeno
which together with \eqref{eq:w 10} implies
\beq\label{eq:w 12}\begin{aligned}
&\sum_{j=0}^{k-1}\|\langle x\rangle^\gamma\na^j\vv w\|_{L^2}^2+\sum_{j=0}^{k-1}\int_0^t\|\langle x\rangle^\gamma\na^{j+1}\vv w\|_{L^2}^2d\tau\\
&\leq C\exp\Bigl(C\int_0^t\|\na\vv u\|_{H^k}^2d\tau\Bigr)\cdot\Bigl(\sum_{j=0}^{k-1}\|\langle x\rangle^\gamma\na^j\vv w_0\|_{L^2}^2
+\int_0^t\|\langle x\rangle^{\gamma-1}\vv w\|_{L^2}^2d\tau\Bigr),\quad\forall\, t\in[0,T].
\end{aligned}\eeq

{\bf Step 4. Closing the estimates.} We use assumption \eqref{eq:ansatz 1} (with $k\in\Z_{\geq 2}$) to close the estimates.

{\it  i). For the case $\gamma\in(0,1]$,} since 
\beno 
\int_0^t\|\langle x\rangle^{\gamma-1}\vv w\|_{L^2}^2d\tau
\leq\int_0^t\|\vv w\|_{L^2}^2d\tau\leq\int_0^t\|\na\vv u\|_{L^2}^2d\tau,
\eeno
using \eqref{eq:ansatz 1} (with $k\in\Z_{\geq 2}$) and the basic energy identity 
\beq\label{eq:basic energy}
\f12\|\vv u\|_{L^2}^2+\int_0^t\|\na\vv u\|_{L^2}^2d\tau=\f12\|\vv u_0\|_{L^2}^2,\quad\forall\,t\in[0,T],
\eeq
we derive from \eqref{eq:w 12} that
\beq\label{eq:w 13}\begin{aligned}
&\sup_{0\leq t\leq T}\sum_{j=0}^{k-1}\|\langle x\rangle^\gamma\na^j\vv w\|_{L^2}^2+\sum_{j=0}^{k-1}\int_0^T\|\langle x\rangle^\gamma\na^{j+1}\vv w\|_{L^2}^2d\tau\\
&\leq Ce^{C\cE_{0,T}}\Bigl(\|\vv u_0\|_{L^2}^2+\sum_{j=0}^{k-1}\|\langle x\rangle^\gamma\na^j\vv w_0\|_{L^2}^2\Bigr).
\end{aligned}\eeq

{\it ii). For the case $\gamma\in(1,2]$,} since $\gamma-1\in(0,1]$, using \eqref{eq:w 13} with exponent $\gamma-1$, we obtain
\beno 
\int_0^T\|\langle x\rangle^{\gamma-1}\vv w\|_{L^2}^2dt
\leq CTe^{C\cE_{0,T}}\Bigl(\|\vv u_0\|_{L^2}^2+\sum_{j=0}^{k-1}\|\langle x\rangle^{\gamma-1}\na^j\vv w_0\|_{L^2}^2\Bigr),
\eeno
which together with \eqref{eq:w 12} implies
\beq\label{eq:w 14}\begin{aligned}
&\sup_{0\leq t\leq T}\sum_{j=0}^{k-1}\|\langle x\rangle^\gamma\na^j\vv w\|_{L^2}^2+\sum_{j=0}^{k-1}\int_0^T\|\langle x\rangle^\gamma\na\na^j\vv w\|_{L^2}^2d\tau\\
&\leq Ce^{C\cE_{0,T}}(1+T)\Bigl(\|\vv u_0\|_{L^2}^2+\sum_{j=0}^{k-1}\|\langle x\rangle^\gamma\na^j\vv w_0\|_{L^2}^2\Bigr).
\end{aligned}\eeq

{\it iii). For the case $\gamma\in(m,m+1]$,} repeating the procedure of case ii) $m$ times, we obtain 
\beq\label{eq:w 15}\begin{aligned}
&\sup_{0\leq t\leq T}\sum_{j=0}^{k-1}\|\langle x\rangle^\gamma\na^j\vv w\|_{L^2}^2+\sum_{j=0}^{k-1}\int_0^T\|\langle x\rangle^\gamma\na\na^j\vv w\|_{L^2}^2d\tau\\
&\leq Ce^{C\cE_{0,T}}(1+T^m)\Bigl(\|\vv u_0\|_{L^2}^2+\sum_{j=0}^{k-1}\|\langle x\rangle^\gamma\na^j\vv w_0\|_{L^2}^2\Bigr).
\end{aligned}\eeq
This proves \eqref{eq:propagation 2} and completes the proof of the theorem.
\end{proof}
\begin{remark}
1). We shall use Theorem \ref{cor:c1} for $k\in\Z_{\geq 3}$ and $\gamma=1$.

2). The factor $T^{\lceil \gamma \rceil-1}$ in \eqref{eq:propagation 2} grows at most polynomially in $T$. The weighted-energy bound in \cite[Theorem~3.1]{HLXY1} contains $e^{C_0T}$, and \cite[Remark~3.2]{HLXY1} discusses a refinement. In particular, when $\gamma=1$, \eqref{eq:propagation 2} is uniform in $T$ whenever $\cE_{0,T}$ is independent of $T$, because \eqref{eq:propagation 2} does not involve the lowest-order weighted energy estimate for $\vv u$.
\end{remark}

\section{Periodic large-box approximation}
To approximate the solution on $\R^3$ by the periodic large-box solution, we proceed in two stages: we first localize the solution to obtain the compactly supported fields $(\vv u^L,\vv w^L)=(\varphi_L\vv u,\varphi_L\vv w)$ and estimate the residuals generated by the cut-off; we then compare these localized fields with the periodic large-box solution $(\vv u_p^L,\vv w_p^L)$. Combining the two estimates, we finally obtain the truncation estimate in Theorem \ref{thm:t3}. 
We shall use \eqref{eq:propagation 2} with $\gamma=1$ as follows:
\begin{align}\label{eq:propagation 2a}
&\sup_{0\leq t\leq T}\sum_{j=0}^{k-1}\|\langle x\rangle\na^j\vv w\|_{L^2}^2
+\sum_{j=0}^{k-1}\int_0^T\|\langle x\rangle\na^{j+1}\vv w\|_{L^2}^2\,dt
\leq C_0^we^{c_1\cE_{0,T}}.
\end{align}
Throughout this section, norms of periodic fields are taken on $Q_{2L}$, and norms of exact
fields are taken on $\R^3$, unless a domain is indicated.

\subsection{The reference fields supported on a box}
With the cut-off function $\varphi_L$ given in \eqref{eq:cut-off}, we define
\begin{equation}\label{eq:reference fields}
\wrefL=\varphi_L\vv w,\qquad \urefL=\varphi_L\vv u.
\end{equation}
Then $\wrefL$ and $\urefL$ are compactly supported in $Q_{2L}$, and hence can be regarded as periodic fields on
$Q_{2L}$.

\begin{lemma}
\label{lem:reference-fields}
Under the assumptions of Theorem \ref{cor:c1} with $k\in\Z_{\geq2}$ and
$\gamma=1$,  $(\wrefL,\urefL)$ solve
\begin{equation}\label{eq:reference system}
\left\{\begin{aligned}
&\p_t\wrefL+\urefL\cdot\na\wrefL-\Delta\wrefL
=\wrefL\cdot\na\urefL+\RcutL,\quad x\in\R^3,\,t\in(0,T],\\
&-\Delta\urefL=\na\times\wrefL+\vv\rho_L,\\
&\wrefL|_{t=0}=\varphi_L\vv w_0,\quad  \urefL|_{t=0}=\varphi_L\vv u_0,
\end{aligned}\right.
\end{equation}
where the residuals $\RcutL$ and $\vv\rho_L$, given by
\begin{align}\label{eq:sr3}
\RcutL:=&\varphi_L\vv u\cdot\na[(\varphi_L-1)\vv w]
+\varphi_L\Delta\vv w-\Delta(\varphi_L\vv w)+\varphi_L\vv w\cdot\na[(1-\varphi_L)\vv u],\\
\vv\rho_L:=&\na\times(\na\varphi_L\times\vv u)
-\na(\vv u\cdot\na\varphi_L),
\label{eq:elliptic residual}
\end{align}
satisfy $\operatorname{supp}\RcutL,\ \operatorname{supp}\vv\rho_L
\subset\overline{Q_{2L}\setminus Q_L}$. 
For $0\leq t\leq T$ and $L\geq 1$, there hold
\begin{align}
&\int_{Q_{2L}}\vv\rho_L\,dx=0,\quad \|\vv\rho_L\|_{H^{k-2}}\leq CL^{-1}\|\vv u\|_{H^{k-1}},\label{eq:elliptic residual bound}\\
&\|\RcutL\|_{H^{k-2}}
\leq C_0^we^{C\cE_{0,T}}L^{-1}\|\na\vv u\|_{H^{k-1}}.
\label{eq:residual pointwise}
\end{align}
Moreover, for every periodic $\vv v\in H^1(Q_{2L})$ with $\int_{Q_{2L}}\vv v(x)\,dx=0$, and for any $\eta\in(0,1)$, there holds
\begin{align}\label{eq:residual pairing}
|(\RcutL\,|\,\vv v)|
&\leq\eta\|\na\vv v\|_{L^2}^2+\eta^{-1}C_{0}^we^{C\cE_{0,T}}L^{-2}\|\na\vv u\|_{H^1}^2.
\end{align}
\end{lemma}
\begin{proof} We divide the proof into three steps.

{\bf Step 1. Derivation of \eqref{eq:reference system}.}
Since $\wrefL=\varphi_L\vv w,\,\urefL=\varphi_L\vv u$, the vorticity equation in \eqref{eq:vorticity} yields
\begin{align*}
\p_t\wrefL+\urefL\cdot\na\wrefL-\Delta\wrefL
={}&\varphi_L(-\vv u\cdot\na\vv w+\Delta\vv w
+\vv w\cdot\na\vv u)+\varphi_L\vv u\cdot\na(\varphi_L\vv w)-\Delta(\varphi_L\vv w)\\
={}&\wrefL\cdot\na\urefL+\RcutL,
\end{align*}
where $\RcutL$ is given by \eqref{eq:sr3} and satisfies $\operatorname{supp}\RcutL\subset \overline{Q_{2L}\setminus Q_L}$. 

For the velocity,
using $\operatorname{div}\vv u=0$ and $\na\times\vv u=\vv w$, we get
\begin{align*}
-\Delta\urefL
&=\na\times\bigl(\na\times(\varphi_L\vv u)\bigr)
-\na\operatorname{div}(\varphi_L\vv u)\\
&=\na\times\bigl(\varphi_L\vv w+\na\varphi_L\times\vv u\bigr)
-\na(\vv u\cdot\na\varphi_L)=\na\times\wrefL+\vv\rho_L,
\end{align*}
where $\vv\rho_L$ is given in \eqref{eq:elliptic residual} and satisfies $\operatorname{supp}\vv\rho_L
\subset\overline{Q_{2L}\setminus Q_L}$.
The initial values in \eqref{eq:reference system} follow directly from \eqref{eq:reference fields}.  Hence, we obtain \eqref{eq:reference system}.

\smallskip

{\bf Step 2. Estimate for $\vv\rho_L$.}
By the definition of $\vv\rho_L$, we first have
\beno 
\int_{Q_{2L}}\vv\rho_L\,dx=0.
\eeno 
By \eqref{eq:leibniz holder product} and $L\geq1$, we obtain
\begin{align*}
\|\vv\rho_L\|_{H^{k-2}}
&\lesssim\|\na\varphi_L\times\vv u\|_{H^{k-1}}
+\|\vv u\cdot\na\varphi_L\|_{H^{k-1}}\\
&\lesssim\|\na\varphi_L\|_{W^{k-1,\infty}}\|\vv u\|_{H^{k-1}}\lesssim L^{-1}\|\vv u\|_{H^{k-1}},
\end{align*}
which yields \eqref{eq:elliptic residual bound}.

{\bf Step 3. Estimates for $\RcutL$.}
By the Leibniz rule, we first obtain
\beq\label{eq:Rcut 1}
\begin{aligned}
\RcutL&=\varphi_L(1-\varphi_L)
 (\vv w\cdot\na\vv u-\vv u\cdot\na\vv w)\\
 &\quad+\varphi_L\bigl[(\vv u\cdot\na\varphi_L)\vv w
 -(\vv w\cdot\na\varphi_L)\vv u\bigr]
 -2\na\varphi_L\cdot\na\vv w-\Delta\varphi_L\vv w.
\end{aligned}\eeq

{\it Step 3.1. Estimate for $\|\RcutL(t)\|_{H^{k-2}}$.} For the first term in \eqref{eq:Rcut 1}, applying \eqref{eq:leibniz holder product}, \eqref{eq:one lower product} and $\|f\|_{L^\infty}\lesssim\|\na f\|_{H^1}$, we have for every $k\geq2$
\begin{align*}
&\quad\|\varphi_L(1-\varphi_L)\vv u\cdot\na\vv w\|_{H^{k-2}}+\|\varphi_L(1-\varphi_L)\vv w\cdot\na\vv u\|_{H^{k-2}}\\
&\lesssim\|\varphi_L(1-\varphi_L)\langle x\rangle^{-1}\|_{W^{k-2,\infty}}\bigl(
\|\vv u\cdot\langle x\rangle\na\vv w\|_{H^{k-2}}
+\|\langle x\rangle\vv w\cdot\na\vv u\|_{H^{k-2}}\bigr)\\
&\lesssim L^{-1}\bigl(\|\vv u\|_{W^{k-2,\infty}}
\|\langle x\rangle\na\vv w\|_{H^{k-2}}+\|\langle x\rangle\vv w\|_{H^{k-1}}
\|\na\vv u\|_{H^{k-1}}\bigr)\\
&\lesssim L^{-1}\|\na\vv u\|_{H^{k-1}}
\sum_{j=0}^{k-1}\|\langle x\rangle\na^j\vv w\|_{L^2}.
\end{align*}

For the second term in \eqref{eq:Rcut 1}, a similar argument yields
\begin{align*}
\|\varphi_L[(\vv u\cdot\na\varphi_L)\vv w
 -(\vv w\cdot\na\varphi_L)\vv u]\|_{H^{k-2}}
&\lesssim \|\varphi_L\na\varphi_L\langle x\rangle^{-1}\|_{W^{k-2,\infty}}
\|(\langle x\rangle\vv w)\otimes\vv u\|_{H^{k-2}}\\
&\lesssim L^{-2}\|\na\vv u\|_{H^{k-1}}
\sum_{j=0}^{k-2}\|\langle x\rangle\na^j\vv w\|_{L^2}.
\end{align*}
While for the remaining terms, we get
\begin{align*}
\|2\na\varphi_L\cdot\na\vv w+\Delta\varphi_L\vv w\|_{H^{k-2}}
&\lesssim\bigl(\|\na\varphi_L\|_{W^{k-2,\infty}}
+\|\Delta\varphi_L\|_{W^{k-2,\infty}}\bigr)\|\vv w\|_{H^{k-1}}\lesssim L^{-1}\|\na\vv u\|_{H^{k-1}},
\end{align*}
where we used $L\geq1$ and $\vv w=\na\times\vv u$ in the last inequality.

Consequently, using  \eqref{eq:propagation 2a}, we arrive at
\begin{align*}
\|\RcutL\|_{H^{k-2}}
&\leq CL^{-1}\Bigl(1+\sum_{j=0}^{k-1}
 \|\langle x\rangle\na^j\vv w\|_{L^2}\Bigr)
 \|\na\vv u\|_{H^{k-1}}\leq C_0^we^{C\cE_{0,T}}L^{-1}\|\na\vv u\|_{H^{k-1}}.
\end{align*}
This establishes \eqref{eq:residual pointwise}.

{\it Step 3.2. Estimate for $(\RcutL\,|\,\vv v)$.} For any periodic $\vv v\in H^1(Q_{2L})$ with $\int_{Q_{2L}}\vv v(x)\,dx=0$, using integration by parts and $\operatorname{div}\vv u=0$, we have
\begin{align*}
-\bigl(\varphi_L(1-\varphi_L)\vv u\cdot\na\vv w\,|\,\vv v\bigr)
&=\bigl(\varphi_L(1-\varphi_L)\vv w\otimes\vv u\,|\,\na\vv v\bigr)+\bigl((1-2\varphi_L)(\vv u\cdot\na\varphi_L)\vv w\,|\,\vv v\bigr),\\
-\bigl(2\na\varphi_L\cdot\na\vv w\,|\,\vv v\bigr)
&=\bigl(2\vv w\otimes\na\varphi_L\,|\,\na\vv v\bigr)
+\bigl(2(\Delta\varphi_L)\vv w\,|\,\vv v\bigr).
\end{align*}
Here the $L^2$-inner product is taken over $Q_{2L}$.
Combining these identities with the remaining terms in \eqref{eq:Rcut 1}, we get
\begin{align*}
(\RcutL\,|\,\vv v)
&=\bigl(\varphi_L(1-\varphi_L)\vv w\otimes\vv u
 +2\vv w\otimes\na\varphi_L\,|\,\na\vv v\bigr)\\
&\quad+\bigl(\varphi_L(1-\varphi_L)\vv w\cdot\na\vv u
 -\varphi_L(\vv w\cdot\na\varphi_L)\vv u+(1-\varphi_L)(\vv u\cdot\na\varphi_L)\vv w
 +(\Delta\varphi_L)\vv w\,|\,\vv v\bigr),
\end{align*}
which along with the properties of $\varphi_L$,  H\"older's and Sobolev inequalities implies
\begin{align*}
|(\RcutL\,|\,\vv v)|
&\lesssim L^{-1}\bigl(\|\langle x\rangle\vv w\|_{L^2(\R^3)}\|\vv u\|_{L^\infty(\R^3)}
+\|\vv w\|_{L^2(\R^3)}\bigr)\|\na\vv v\|_{L^2(Q_{2L})}\\
&\quad+L^{-1}\bigl(\|\langle x\rangle\vv w\|_{L^2(\R^3)}\|\na\vv u\|_{L^3(\R^3)}
+\|\langle x\rangle\vv w\|_{L^3(\R^3)}\|\vv u\|_{L^6(\R^3)}
+\|\vv w\|_{L^2(\R^3)}\bigr)\|\vv v\|_{L^6(Q_{2L})}\\
&\lesssim L^{-1}\|\na\vv u\|_{H^1}\bigl(1+\|\langle x\rangle\vv w\|_{L^2}+\|\langle x\rangle\na \vv w\|_{L^2}\bigr)\|\na\vv v\|_{L^2(Q_{2L})}.
\end{align*}
In the last inequality, we used 
$
\|\langle x\rangle\vv w\|_{L^3}\lesssim \|\langle x\rangle\vv w\|_{L^2}+\|\langle x\rangle\na \vv w\|_{L^2}$, and the inequality $\|\vv v\|_{L^6(Q_{2L})}\lesssim \|\na\vv v\|_{L^2(Q_{2L})}$ for $\int_{Q_{2L}}\vv v(x)\,dx=0$, which follows from \eqref{eq:poincare}.

Hence, using \eqref{eq:propagation 2a} with $k\geq2$, we derive
\[
|(\RcutL\,|\,\vv v)|\leq C_0^we^{C\cE_{0,T}}L^{-1}
\|\na\vv u\|_{H^1}\|\na\vv v\|_{L^2},
\]
which along with Young's inequality implies \eqref{eq:residual pairing}. This completes the proof of the lemma.
\end{proof}
\begin{remark}
By this lemma, for fixed $T>0$, the residuals $\RcutL$ and $\vv\rho_L$ converge to zero as $L\rightarrow+\infty$. Consequently, the INS \eqref{eq:vorticity} on $\R^3$ can be formally approximated by the INS \eqref{eq:INS on torus} in a large box.
\end{remark}

\subsection{The periodic large-box approximation}
Motivated by Lemma \ref{lem:reference-fields}, we revisit the system \eqref{eq:INS on torus}, which is rewritten as
\beq\label{eq:INS on Q 2L}
\left\{\begin{aligned}
&\p_t\vv w_p^L-\Delta\vv w_p^L
=\cN(\vv w_p^L,\vv u_p^L),\quad x\in Q_{2L},\,\,t>0,\\
&-\Delta\vv u_p^L=\na\times\vv w_p^L, \quad\int_{Q_{2L}}\vv u_p^L\,dx=0,\\
&\vv w_p^L|_{t=0}=\na\times(\varphi_L\vv u_0),
\end{aligned}\right.
\eeq
with periodic boundary conditions for $\vv u_p^L$ and $\vv w_p^L$ on $Q_{2L}$. The bilinear operator $\cN(\cdot,\cdot)$ is  defined by
\beq\label{eq:N-def}
\cN(\vv f,\vv g)=\vv f\cdot\na\vv g-\vv g\cdot\na\vv f,
\eeq
for vector fields  $\vv f$ and $\vv g$ that are either periodic on $Q_{2L}$ or supported in $Q_{2L}$.

\begin{lemma}\label{lem:estimate for N}
For any sufficiently smooth periodic vector fields $\vv f,\vv g,\vv h$ on $Q_{2L}$ with $\int_{Q_{2L}}\vv h(x)\,dx=0$, and for any $L\geq 1$, there hold 
\beq\label{eq:est for N}
\|\mathcal N(\vv f,\vv g)\|_{H^{r-1}}
\lesssim\bigl(L^{-1}\|\vv f\|_{L^2}+\|\na\vv f\|_{H^{r-1}}\bigr)\bigl(L^{-1}\|\vv g\|_{L^2}+\|\na\vv g\|_{H^r}\bigr),\quad r\in\Z_{\geq1},
\eeq
\beq\label{eq:est for N-0}
\bigl|\bigl(\mathcal N(\vv f,\vv g)\,|\,\vv h\bigr)\bigr|\lesssim
\left\{\begin{aligned}
&\|\vv f\|_{L^3}\bigl(L^{-1}\|\vv g\|_{L^2}+\|\na\vv g\|_{L^2}\bigr)\|\na\vv h\|_{L^2},\\
&\bigl(L^{-1}\|\vv f\|_{L^2}+\|\na\vv f\|_{L^2}\bigr)\|\vv g\|_{L^3}\|\na\vv h\|_{L^2}.
\end{aligned}\right.
\eeq
Moreover, if $\div\vv h=0$ and $\vv v:=\cK_L\vv h$, there holds
\beq\label{eq:N to u}
\cK_L\cN(\vv h,\vv v)=-\P_0(\vv v\cdot\na\vv v),
\eeq
where $\cK_L$ is the zero-mean inverse operator on $Q_{2L}$ given in \eqref{eq:periodic velocity operator}, and $\P_0$ is the Leray projection onto divergence-free, zero-mean vector fields on $L^2(Q_{2L})$, given by
\beq\label{eq:def of Leray}
(\P_0\vv f)^{(\vv k)}=\Bigl(I-\frac{\vv k\otimes\vv k}{|\vv k|^2}\Bigr)\vv f^{(\vv k)} \quad (\vv k\neq\vv 0),\quad (\P_0\vv f)^{(\vv 0)}=\vv 0.
\eeq
\end{lemma}
\begin{proof}
We first prove \eqref{eq:est for N} and \eqref{eq:est for N-0}. Using \eqref{eq:one lower product} and
\eqref{eq:leibniz holder product} with $r\in\Z_{\geq1}$, we first obtain
\beno
\|\mathcal N(\vv f,\vv g)\|_{H^{r-1}}
\lesssim\|\vv f\|_{W^{r-1,6}}\|\na\vv g\|_{W^{r-1,3}}
+\|\vv g\|_{W^{r-1,\infty}}\|\na\vv f\|_{H^{r-1}},
\eeno
which along with Leibniz rule, \eqref{eq:sobolev}, \eqref{lem:linfty-h2} and $L\geq 1$ implies \eqref{eq:est for N}.

In view of \eqref{eq:N-def}, using integration by parts for the term $\bigl(\vv g\cdot\na\vv f\,|\,\vv h\bigr)$, we get
\begin{align*}
\bigl|\bigl(\mathcal N(\vv f,\vv g)\,|\,\vv h\bigr)\bigr|&\leq \bigl|\bigl(\vv f\cdot\na\vv g\,|\,\vv h\bigr)\bigr|+\bigl|\bigl(\vv f\na\cdot\vv g\,|\,\vv h\bigr)\bigr|+\bigl|\bigl(\vv f\,|\,\vv g\cdot\na\vv h\bigr)\bigr|\\
&\lesssim\|\vv f\|_{L^3}\|\na\vv g\|_{L^2}\|\vv h\|_{L^6}+\|\vv f\|_{L^3}\|\vv g\|_{L^6}\|\na\vv h\|_{L^2}\\
&\lesssim\|\vv f\|_{L^3}\bigl(L^{-1}\|\vv g\|_{L^2}+\|\na\vv g\|_{L^2}\bigr)\|\na\vv h\|_{L^2},
\end{align*}
where we used \eqref{eq:sobolev} for $\vv g$, and \eqref{eq:poincare} for $\vv h$ with $\int_{Q_{2L}}\vv h(x)\,dx=0$ in the last inequality. This establishes  the first inequality in \eqref{eq:est for N-0}. Similarly, applying integration by parts to the term $\bigl(\vv f\cdot\na\vv g\,|\,\vv h\bigr)$, we derive the second inequality in \eqref{eq:est for N-0}. 


\medskip

We now prove \eqref{eq:N to u}. Since $\div\vv h=0$  and $\vv v=\cK_L\vv h$, by Lemma \ref{lem:velocity-operator}, we have $\na\times\vv v=\vv h$ and $\div\vv v=0$. Consequently, there holds
\beno 
\cN(\vv h,\vv v)=-\na\times(\vv h\times \vv v)=-\na\times[(\na\times\vv v)\times \vv v]=-\na\times[(\vv v\cdot \nabla)\vv v],
\eeno
where we used the identity
$
(\na\times\vv f)\times\vv f=(\vv f\cdot\na)\vv f-\tfrac12\na|\vv f|^2$ in the last equality. Applying the operator $\cK_L=(-\Delta)^{-1}\na\times$ to $\cN(\vv h,\vv v)$ and using $\cK_L\curl=\P_0$, we obtain
\beno
\cK_L\cN(\vv h,\vv v)=-\P_0(\vv v\cdot\na\vv v).
\eeno
This establishes \eqref{eq:N to u} and completes the proof of the lemma.
\end{proof}
\begin{remark}\label{rmk:recover}
If $(\vv w_p^L,\vv u_p^L)$ is a smooth enough solution to \eqref{eq:INS on Q 2L}, we first have $-\Delta(\div\vv u_p^L)=0$, which along with the periodic boundary implies that
$\operatorname{div}\vv u_p^L=0$. 
Taking divergence of the vorticity equation in \eqref{eq:INS on Q 2L} and using $\operatorname{div}\vv u_p^L=0$, we get
\[
\p_t\operatorname{div}\vv w_p^L
+\vv u_p^L\cdot\na\operatorname{div}\vv w_p^L
-\Delta\operatorname{div}\vv w_p^L=0,\quad \operatorname{div}\vv w_p^L|_{t=0}=0.
\]
By deriving the $L^2$-energy estimate for $\operatorname{div}\vv w_p^L$, we obtain $\operatorname{div}\vv w_p^L=0$. This together with $\operatorname{div}\vv u_p^L=0$ implies $\cN(\vv w_p^L,\vv u_p^L)=\na\times(\vv u_p^L\times\vv w_p^L)$. Then by \eqref{eq:INS on Q 2L} and the periodic boundary conditions for $\vv w_p^L$ and $\vv u_p^L$, we get  
\beno 
\f{d}{dt}\int_{Q_{2L}}\vv w_p^L\,dx=0, \quad \int_{Q_{2L}}\vv w_p^L|_{t=0}\,dx=0,
\eeno
which yields $\int_{Q_{2L}}\vv w_p^L\,dx=0$.
Consequently, with $\operatorname{div}\vv w_p^L=0$ and $\int_{Q_{2L}}\vv w_p^L\,dx=0$, using Lemma \ref{lem:velocity-operator}, we obtain
\beno 
\vv u_p^L=\cK_L\vv w_p^L\quad\text{and}\quad \na\times\vv u_p^L=\vv w_p^L.
\eeno
Applying the operator $\cK_L=(-\Delta)^{-1}\na\times$ to the equation for $\vv w_p^L$ in \eqref{eq:INS on Q 2L} and to the initial condition $\vv w_p^L|_{t=0}=\na\times(\varphi_L\vv u_0)$, and using \eqref{eq:N to u}, we recover the INS system on $Q_{2L}$ as follows:
\beq\label{eq:eq for upl}
\p_t\vv u_p^L-\Delta\vv u_p^L=-\P_0(\vv u_p^L\cdot\na\vv u_p^L),\quad\vv u_p^L|_{t=0}=\P_0(\varphi_L\vv u_0).
\eeq
\end{remark}

The short-time existence of a solution to \eqref{eq:INS on Q 2L} follows by rescaling the box and applying classical periodic local theory (see {\cite[p.~680]{Ch-Ga}} and \cite[Theorem~3.2]{Temam1}). However, since \eqref{eq:INS on Q 2L} is used as an approximation to \eqref{eq:vorticity}, we still need { that, for $L$ sufficiently large, its solution exists over a given time interval $[0,T]$.}

\begin{theorem}[Periodic large-box approximation]\label{thm:t3}
Under the assumptions of Theorem \ref{cor:c1} with $k\in\Z_{\geq2}$ and $\gamma=1$, there exist constants $c_0^w\geq1$ and $c\geq c_1\geq1$ such that,
for all 
$
L\geq L_{0,T}^w:=c_0^we^{c\cE_{0,T}},
$
system \eqref{eq:INS on Q 2L} admits a unique solution
$\vv w_p^L\in C\bigl([0,T];H^{k-1}(Q_{2L})\bigr)\cap L^2\bigl(0,T;H^{k}(Q_{2L})\bigr)$, satisfying
\beq\label{eq:error estimate 2}\begin{aligned}
&\sup_{0\leq t\leq T}\Bigl(
\|\vv w-\vv w_p^L\|_{H^{k-1}(Q_{2L})}^2
+\|\na(\vv u-\vv u_p^L)\|_{H^{k-1}(Q_{2L})}^2
+\|\vv u-\vv u_p^L\|_{W^{k-1,6}(Q_{2L})}^2\\
&\qquad\qquad+\|\vv u-\vv u_p^L\|_{W^{k-2,\infty}(Q_{2L})}^2\Bigr)
\leq C_0^we^{c\cE_{0,T}}L^{-2}.
\end{aligned}\eeq
Moreover, there also holds
\begin{align}\label{eq:error estimate 2a}
&\sup_{t\leq T}\Bigl(\|\vv w_p^L\|_{H^{k-1}}^2
+\|\vv u_p^L\|_{H^{k}}^2+\|\vv u_p^L\|_{W^{k-1,6}}^2+\|\vv u_p^L\|_{W^{k-2,\infty}}^2\Bigr)\notag\\
&\quad+\int_0^T\Bigl(\|\vv w_p^L\|_{H^{k}}^2
+\|\na\vv u_p^L\|_{H^{k}}^2+\|\vv u_p^L\|_{W^{k-1,6}}^2+\|\vv u_p^L\|_{W^{k-2,\infty}}^2\Bigr)\,dt
\leq C_0^w+C\cE_{0,T}.
\end{align}
\end{theorem}
\begin{proof} We divide the proof into four steps.

{\bf Step 1. Reduction of the problem.} To solve \eqref{eq:INS on Q 2L} over $[0,T]$, we reduce the problem by using the localized vorticity $\vv w^L$ in \eqref{eq:reference system}.

{\it Step 1.1. The first reduction.} 
In order to solve \eqref{eq:INS on Q 2L} over $[0,T]$ and derive the error estimates between $(\vv w^L,\vv u^L)$ and $(\vv w_p^L,\vv u_p^L)$, we define
\beno\label{eq:comparison errors}
\ewL:=\wrefL-\vv w_p^L,\qquad
\euL:=\urefL-\vv u_p^L.
\eeno
Noticing that $\int_{Q_{2L}}\vv u_p^L\,dx=0$, the solvability of \eqref{eq:INS on Q 2L} over $[0,T]$ is reduced to that of the following system for $(\ewL,\euL)$:
\begin{equation}\label{eq:direct comparison}
\left\{\begin{aligned}
&\p_t\ewL-\Delta\ewL=\HstabL+\RcutL,\quad x\in Q_{2L},\,\,t\in(0,T],\\
&-\Delta\euL=\na\times\ewL+\vv\rho_L,
\qquad\int_{Q_{2L}}\euL\,dx=\int_{Q_{2L}}\varphi_L\vv u\,dx,\\
&\ewL|_{t=0}=-\na\varphi_L\times\vv u_0,
\end{aligned}\right.
\end{equation}
where
\begin{align}\label{eq:stability difference}
\HstabL=\cN(\vv w^L,\vv u^L)-\cN(\vv w_p^L,\vv u_p^L)=\cN(\vv w_e,\vv u_p^L)+\cN(\vv w^L,\vv u_e).
\end{align}
The means of $\vv w_e$ and $\vv u_e$ may be nonzero.

{\it Step 1.2. The second reduction.}
We decompose $\vv w_e$ into its mean and its mean-zero part, written as
\beno 
\vv w_e=\overline{\vv w_e}+\vv z_L\quad \text{with}\quad \overline{\vv w_e}(t):=\f{1}{|Q_{2L}|}\int_{Q_{2L}}\vv w_e(t,x)\,dx,\quad \vv z_L:=\vv w_e-\overline{\vv w_e}.
\eeno 
These definitions together with $\int_{Q_{2L}}\vv w_p^L\,dx=0$ yield
\beno 
\overline{\vv w_e}=\f{1}{|Q_{2L}|}\int_{Q_{2L}}\vv w^L(t,x)\,dx,\quad \int_{Q_{2L}}\vv z_L\,dx=0.
\eeno 
Using $\vv w^L=\varphi_L\na\times\vv u=\na\times(\varphi_L\vv u)-\na\varphi_L\times\vv u$, $\|\varphi_L\|_{L^2}\lesssim L^{\f32}$, $\|\nabla\varphi_L\|_{L^2}\lesssim L^{1/2}$ and the zero integral of a periodic curl, we obtain by Cauchy--Schwarz
\beq\label{eq:est for mean}
|\overline{\vv w_e}|\lesssim L^{-\f32}\|\na\vv u\|_{L^2},\quad
|\overline{\vv w_e}|\lesssim L^{-\f52}\|\vv u\|_{L^2},
\eeq
which implies
\beq\label{eq:est for mean 1}
\|\vv w_e\|_{L^2}\lesssim \|\vv z_L\|_{L^2}+ L^{-1}\|\vv u\|_{L^2},\quad \|\na\vv w_e\|_{H^l}=\|\na\vv z_L\|_{H^l},\quad l\in\Z_{\geq 0}.
\eeq
Hence,  the {\it a priori} estimate for $(\vv w_e,\vv u_e)$ is reduced to the {\it a priori} estimate for $\vv z_L$.

Since $\int_{Q_{2L}}\vv z_L\,dx=0$, we derive from \eqref{eq:direct comparison} that
\beq\label{eq:comp 1}
\left\{\begin{aligned}
&\p_t\vv z_L-\Delta\vv z_L=\HstabL+\RcutL-\p_t\overline{\vv w_e},\quad x\in Q_{2L},\,\,t\in(0,T],\\
&-\Delta\vv u_e=\na\times\vv z_L+\vv\rho_L,\quad \int_{Q_{2L}}\euL\,dx=\int_{Q_{2L}}\varphi_L\vv u\,dx,\\
&\vv z_L|_{t=0}=\vv w_e|_{t=0}-\overline{\vv w_e}(0).
\end{aligned}\right.
\eeq

{We shall prove the solvability of \eqref{eq:comp 1} over $[0,T]$ for sufficiently large $L$ by employing the {\it a priori} estimates for $(\vv z_L,\vv u_e)$ together with a continuity argument.}


{\bf Step 2. The {\it a priori} estimate for $\euL$.} Denoting by $\xi_{\vv k}=\frac{\pi\vv k}{2L}$, we derive from \eqref{eq:comp 1} that 
\beq\label{eq:c 1}
\euL^{(\vv k)}=\f{i\xi_{\vv k}\times \vv z_L^{(\vv k)}}{|\xi_{\vv k}|^{2}}+|\xi_{\vv k}|^{-2}\rho_L^{(\vv k)}=(\mathcal K_L\vv z_L)^{(\vv k)}+|\xi_{\vv k}|^{-2}\rho_L^{(\vv k)},\quad \vv k\ne\vv0.
\eeq
By \eqref{eq:elliptic residual}, we have
\beno 
\rho_L^{(\vv k)}=i\xi_{\vv k}\times(\na\varphi_L\times\vv u)^{(\vv k)}
-i\xi_{\vv k}(\vv u\cdot\na\varphi_L)^{(\vv k)},
\eeno 
which along with \eqref{eq:c 1}, Lemma \ref{lem:Fourier} and $|\xi_{\vv k}|\geq\f{\pi}{2L}$ for $\vv k\neq\vv 0$ implies
\begin{align*}
(4L)^{-3}\sum_{\vv k\neq\vv 0}|\euL^{(\vv k)}|^2
\lesssim\left\{\begin{aligned}
&\|\mathcal K_L\vv z_L\|_{L^2}^2+L^2\|\na\varphi_L\|_{L^\infty}^2\|\vv u\|_{L^2}^2\lesssim\|\mathcal K_L\vv z_L\|_{L^2}^2+\|\vv u\|_{L^2}^2,\\
&\|\mathcal K_L\vv z_L\|_{L^2}^2+L^2\|\na\varphi_L\|_{L^3}^2\|\vv u\|_{L^6(\R^3)}^2\lesssim\|\mathcal K_L\vv z_L\|_{L^2}^2+L^2\|\na\vv u\|_{L^2}^2,
\end{aligned}\right.
\end{align*}
where we use the facts that $\|\na\varphi_L\|_{L^3}\lesssim 1$ and $\|\vv u\|_{L^6(\R^3)}\lesssim \|\na\vv u\|_{L^2}$ in the second inequality.

For $\vv k=\vv 0$, by H\"older's inequality and $\|\varphi_L\|_{L^p}\lesssim L^{3/p}$ for $p\geq 1$,  we have 
\begin{align*}
|\euL^{(0)}|=\left|\int_{Q_{2L}}\varphi_L\vv u\,dx\right|\lesssim
\left\{\begin{aligned}
&\|\varphi_L\|_{L^2}\|\vv u\|_{L^2}
\lesssim L^{\f32}\|\vv u\|_{L^2},\\
&L^{\f32}\|\varphi_L\|_{L^3}\|\vv u\|_{L^6}
\lesssim L^{\f52}\|\na\vv u\|_{L^2}.
\end{aligned}\right.
\end{align*} 
Consequently, by Lemma \ref{lem:Fourier} and the estimates in \eqref{eq:l8}, we obtain 
\beno
\|\vv u_e\|_{L^2}^2=(4L)^{-3}\sum_{\vv k\in\Z^3}|\euL^{(\vv k)}|^2\lesssim\left\{\begin{aligned}
& L^2\|\vv z_L\|_{L^2}^2+\|\vv u\|_{L^2}^2,\\
& L^2\|\vv z_L\|_{L^2}^2+L^2\|\na \vv u\|_{L^2}^2.
\end{aligned}\right.
\eeno

A similar argument also yields, for any $l\in\Z_{\geq0}$,
\begin{align*}
\|\na\vv u_e\|_{H^l}
&\lesssim\|\na\mathcal K_L\vv z_L\|_{H^l}+\|\na\varphi_L\otimes\vv u\|_{H^l}
\lesssim\left\{\begin{aligned}
&\|\vv z_L\|_{H^l}+L^{-1}\|\vv u\|_{H^l},\\
&\|\vv z_L\|_{H^l}+\|\na \vv u\|_{H^l}.
\end{aligned}\right.
\end{align*}
Hence,  we obtain for any $l\in\Z_{\geq 0}$,
\beq\label{eq:c 2}
L^{-1}\|\vv u_e\|_{L^2}\lesssim
\begin{cases}
\|\vv z_L\|_{L^2} +L^{-1}\|\vv u\|_{L^2},\\
\|\vv z_L\|_{L^2}+\|\na\vv u\|_{L^2},
\end{cases}
\quad
\|\na\vv u_e\|_{H^l}\lesssim
\begin{cases}
\|\vv z_L\|_{H^l}+L^{-1}\|\vv u\|_{H^l},\\
\|\vv z_L\|_{H^l}+\|\na\vv u\|_{H^l},
\end{cases}
\eeq 
where the first line is suited to large $L$, and the second to the case when the time integrability of $\na\vv u$ is used, i.e., $\int_0^T\|\na\vv u\|_{H^k}^2\,d\tau\leq\cE_{0,T}$.
This together with \eqref{eq:sobolev} and $\|\vv u_e\|_{L^3}\lesssim\|\vv u_e\|_{L^2}^{\f12}\|\vv u_e\|_{L^6}^{\f12}$ implies
\beq\label{eq:c 2a}
\|\vv u_e\|_{L^3}\lesssim L^{\f12}\|\vv z_L\|_{L^2}
+L^{-\f12}\|\vv u\|_{L^2},\quad \|\vv u_e\|_{L^3}\lesssim L^{\f12}\|\vv z_L\|_{L^2}+L^{\f12}\|\na\vv u\|_{L^2}.
\eeq

Applying \eqref{eq:sobolev} and \eqref{lem:linfty-h2} to $\p^\alpha\euL$, using $L\geq1$, we obtain
\begin{align*}
\|\euL\|_{W^{k-1,6}}
&\lesssim L^{-1}\|\euL\|_{L^2}+\|\na\euL\|_{H^{k-1}},\\
\|\euL\|_{W^{k-2,\infty}}
&\lesssim L^{-\f32}\|\euL\|_{L^2}+\|\na\euL\|_{H^{k-1}},
\end{align*}
which along with \eqref{eq:c 2} and $L\geq 1$  implies
\beq\label{eq:c 3}\begin{aligned}
&\|\na\euL\|_{H^{k-1}}
+\|\euL\|_{W^{k-1,6}}+\|\euL\|_{W^{k-2,\infty}}
\lesssim
\left\{\begin{aligned}
&\|\vv z_L\|_{H^{k-1}}+L^{-1}\|\vv u\|_{H^{k-1}},\\
&\|\vv z_L\|_{H^{k-1}}+\|\na\vv u\|_{H^{k-1}}.
\end{aligned}\right.
\end{aligned}\eeq

{\bf Step 3. The {\it a priori} estimate for $\vv z_L$.} Taking the $H^{k-1}$-inner product of 
\eqref{eq:comp 1} with $\vv z_L$, and using integration by parts and $\int_{Q_{2L}}\vv z_L\,dx=0$, we obtain
\begin{align}\label{eq:raw continuous energy}
&\frac12\frac{d}{dt}\|\vv z_L\|_{H^{k-1}}^2+\|\na\vv z_L\|_{H^{k-1}}^2
=\sum_{|\alpha|\leq k-1}(\p^\alpha\HstabL\,|\,\p^\alpha\vv z_L)
+\sum_{|\alpha|\leq k-1}(\p^\alpha\RcutL\,|\,\p^\alpha\vv z_L)\notag\\*
&\qquad\leq\f14\|\na\vv z_L\|_{H^{k-1}}^2
+C\bigl(\|\HstabL\|_{H^{k-2}}^2
+\|\RcutL\|_{H^{k-2}}^2\bigr)
+(\HstabL\,|\,\vv z_L)+(\RcutL\,|\,\vv z_L).
\end{align}


{\it Step 3.1. Estimate for $\|\HstabL\|_{H^{k-2}}$.} 
Using the expression of $\HstabL$ in \eqref{eq:stability difference}, we first have
\beq\label{eq:H a}
\HstabL=\cN(\vv z_L,\vv u^L)-\cN(\vv z_L,\vv u_e)+\cN(\vv w^L,\vv u_e)+\overline{\vv w_e}\cdot\na(\vv u^L-\vv u_e).
\eeq 
Applying \eqref{eq:est for N} with $r=k-1$ and $L\geq 1$ to the first two terms, and then using \eqref{eq:poincare} for the term involving $\vv z_L$ (which satisfies $\int_{Q_{2L}}\vv z_L\,dx=0$), we obtain
\begin{align*}
\|\HstabL\|_{H^{k-2}}
&\lesssim\|\na\vv z_L\|_{H^{k-2}}\bigl(L^{-1}\|\vv u^L\|_{L^2}+\|\na\vv u^L\|_{H^{k-1}}+L^{-1}\|\vv u_e\|_{L^2}+\|\na\vv u_e\|_{H^{k-1}}\bigr)\\
&\quad+\|\vv w^L\|_{H^{k-1}}\bigl(L^{-1}\|\vv u_e\|_{L^2}+\|\na\vv u_e\|_{H^{k-1}}\bigr)+|\overline{\vv w_e}|\bigl(\|\na\vv u^L\|_{H^{k-1}}+\|\na\vv u_e\|_{H^{k-1}}\bigr).
\end{align*}
Since $\vv u^L=\varphi_L\vv u$ and $\vv w^L=\varphi_L\na\times\vv u$, using  the Leibniz rule, $\|\varphi_L\|_{L^3}\lesssim L$, and $L\geq 1$, we get
\beq\label{eq:c 4a}
\begin{aligned}
&\|\vv u^L\|_{L^2}\lesssim\|\varphi_L\|_{L^3}\|\vv u\|_{L^6}\lesssim L\|\na\vv u\|_{L^2},\quad
\|\na\vv u^L\|_{H^l}+\|\vv w^L\|_{H^l}\lesssim \|\na\vv u\|_{H^l},\quad l\in\Z_{\geq 0}.
\end{aligned}\eeq
By these estimates together with \eqref{eq:est for mean}, \eqref{eq:c 2} and $L\geq1$,  we have
\begin{align*}
\|\HstabL\|_{H^{k-2}}&\lesssim\|\na\vv z_L\|_{H^{k-2}}\bigl(\|\na\vv u\|_{H^{k-1}}+\|\vv z_L\|_{H^{k-1}}\bigr)+\|\na\vv u\|_{H^{k-1}}\bigl(\|\vv z_L\|_{H^{k-1}}+L^{-1}\|\vv u\|_{H^{k-1}}\bigr)\\
&\qquad+L^{-\f32}\|\na\vv u\|_{L^2}\bigl(\|\na\vv u\|_{H^{k-1}}+\|\vv z_L\|_{H^{k-1}}\bigr) \\
&\lesssim\|\na\vv z_L\|_{H^{k-2}}\|\vv z_L\|_{H^{k-1}}+ \|\na\vv u\|_{H^{k-1}}\|\vv z_L\|_{H^{k-1}}+L^{-1}\|\vv u\|_{H^{k-1}}\|\na\vv u\|_{H^{k-1}},
\end{align*}
which along with \eqref{eq:ansatz 1} implies
\beq\label{eq:c 4}
\|\HstabL\|_{H^{k-2}}^2
\leq C\|\na\vv z_L\|_{H^{k-2}}^2\|\vv z_L\|_{H^{k-1}}^2+ C\|\na\vv u\|_{H^{k-1}}^2\|\vv z_L\|_{H^{k-1}}^2+C\cE_{0,T}L^{-2}\|\na\vv u\|_{H^{k-1}}^2.
\eeq

{\it Step 3.2. Estimate for $(\HstabL\,|\,\vv z_L)$.} For the second term of $\HstabL$ in \eqref{eq:H a}, using \eqref{eq:est for N-0}, \eqref{eq:c 2a} and \eqref{eq:poincare} for $\int_{Q_{2L}}\vv z_L\,dx=0$, we obtain
\begin{align*}
\bigl|\bigl(\cN(\vv z_L,\vv u_e)\,\big|\,\vv z_L\bigr)\bigr|
&\lesssim\|\vv u_e\|_{L^3}\bigl(L^{-1}\|\vv z_L\|_{L^2}+\|\na\vv z_L\|_{L^2}\bigr)\|\na\vv z_L\|_{L^2}\\
&\lesssim\bigl(L^{\f12}\|\vv z_L\|_{L^2}+L^{-\f12}\|\vv u\|_{L^2}\bigr)\|\na\vv z_L\|_{L^2}^2.
\end{align*}

For the  remaining terms in \eqref{eq:H a}, using \eqref{eq:est for N-0},  we obtain
\begin{align*}
&\bigl|\bigl(\cN(\vv z_L,\vv u^L)\,\big|\,\vv z_L\bigr)\bigr|\lesssim\|\vv z_L\|_{L^3}\bigl(L^{-1}\|\vv u^L\|_{L^2}+\|\na\vv u^L\|_{L^2}\bigr)\|\na\vv z_L\|_{L^2}\\
&\bigl|\bigl(\cN(\vv w^L,\vv u_e)\,\big|\,\vv z_L\bigr)\bigr|\lesssim\|\vv w^L\|_{L^3}\bigl(L^{-1}\|\vv u_e\|_{L^2}+\|\na\vv u_e\|_{L^2}\bigr)\|\na\vv z_L\|_{L^2}\\
&\bigl|\bigl(\overline{\vv w_e}\cdot\na(\vv u^L-\vv u_e)\,\big|\,\vv z_L\bigr)\bigr|
\lesssim L|\overline{\vv w_e}|\cdot\|\na\vv u^L\|_{L^2}\|\vv z_L\|_{L^6}+L|\overline{\vv w_e}|\cdot\|\na\vv u_e\|_{L^2}\|\vv z_L\|_{L^6},
\end{align*}
which along with \eqref{eq:poincare}, \eqref{eq:c 4a}, \eqref{eq:c 2}, \eqref{eq:est for mean} and $L\geq 1$ imply
\begin{align*}
&\bigl|\bigl(\cN(\vv z_L,\vv u^L)\,\big|\,\vv z_L\bigr)\bigr|+\bigl|\bigl(\cN(\vv w^L,\vv u_e)\,\big|\,\vv z_L\bigr)\bigr|+\bigl|\bigl(\overline{\vv w_e}\cdot\na(\vv u^L-\vv u_e)\,\big|\,\vv z_L\bigr)\bigr|\\
&\leq C\|\vv z_L\|_{H^1}\|\na\vv u\|_{L^2}\|\na\vv z_L\|_{L^2}+C\|\na\vv u\|_{H^1}\bigl(\|\vv z_L\|_{L^2}+L^{-1}\|\vv u\|_{L^2}\bigr)\|\na\vv z_L\|_{L^2}\\
&\qquad+C\bigl[L^{-\f32}\|\vv u\|_{L^2}\|\na\vv u\|_{L^2}\|\na\vv z_L\|_{L^2}+L^{-\f12}\|\na\vv u\|_{L^2}\bigl(\|\vv z_L\|_{L^2}+L^{-\f12}\|\vv u\|_{L^2}\bigr)\|\na\vv z_L\|_{L^2}\bigr]\\
&\leq C\|\na\vv u\|_{H^1}\|\vv z_L\|_{H^1}\|\na\vv z_L\|_{L^2}+CL^{-1}\|\vv u\|_{L^2}\|\na\vv u\|_{H^1}\|\na\vv z_L\|_{L^2}\\
&\leq\f18\|\na\vv z_L\|_{L^2}^2+C\|\na\vv u\|_{H^1}^2\|\vv z_L\|_{H^1}^2+CL^{-2}\|\vv u\|_{L^2}^2\|\na\vv u\|_{H^1}^2.
\end{align*}

Combining the above estimates together with \eqref{eq:ansatz 1}, we derive that
\beq\label{eq:c 5}
\begin{aligned}
|(\HstabL\,|\,\vv z_L)|
&\leq\bigl(\f18+CL^{\f12}\|\vv z_L\|_{L^2}+CL^{-\f12}\|\vv u\|_{L^2}\bigr)\|\na\vv z_L\|_{L^2}^2\\
&\qquad+C\|\na\vv u\|_{H^1}^2\|\vv z_L\|_{H^1}^2+C\cE_{0,T}L^{-2}\|\na\vv u\|_{H^1}^2.
\end{aligned}\eeq 

{\it Step 3.3. Estimates for $\|\RcutL\|_{H^{k-2}}^2$ and $(\RcutL\,|\,\vv z_L)$.}
By virtue of \eqref{eq:residual pointwise} and \eqref{eq:residual pairing}, we have
\beq\label{eq:c 6}\begin{aligned}
&\|\RcutL\|_{H^{k-2}}^2
\leq C_0^we^{C\cE_{0,T}}L^{-2}
\|\na\vv u\|_{H^{k-1}}^2,\\
&|(\RcutL\,|\,\vv z_L)|
\leq\f18\|\na\vv z_L\|_{L^2}^2+C_0^we^{C\cE_{0,T}}L^{-2}
\|\na\vv u\|_{H^1}^2.
\end{aligned}\eeq

{\it Step 3.4. Closing the {\it a priori} estimate.}
Substituting the estimates \eqref{eq:c 4}, \eqref{eq:c 5} and \eqref{eq:c 6} into
\eqref{eq:raw continuous energy}, and using the fact that $k\geq 2$ and the inequality $x\leq e^x$ for $x>0$, we deduce 
\beq\label{eq:sr6}
\begin{aligned}
&\f12\frac{d}{dt}\|\vv z_L\|_{H^{k-1}}^2+\Bigl(\f12-C_1\bigl(L^{\f12}\|\vv z_L\|_{L^2}+L^{-\f12}\|\vv u\|_{L^2}+\|\vv z_L\|_{H^{k-1}}^2\bigr)\Bigr)\|\na\vv z_L\|_{H^{k-1}}^2\\
&\leq C_2\|\na\vv u\|_{H^{k-1}}^2\|\vv z_L\|_{H^{k-1}}^2+C_{01}^we^{C_3\cE_{0,T}}L^{-2}\|\na\vv u\|_{H^{k-1}}^2.
\end{aligned}
\eeq
Since $\ewL|_{t=0}=-\na\varphi_L\times\vv u_0$, using \eqref{eq:leibniz holder product} with $L\geq 1$ and \eqref{eq:est for mean}, we obtain 
\beno
\|\vv z_L|_{t=0}\|_{H^{k-1}}\lesssim\|\na\varphi_L\|_{W^{k-1,\infty}}\|\vv u_0\|_{H^{k-1}}+L^{\f32}|\overline{\vv w_e}(0)|\lesssim L^{-1}\|\vv u_0\|_{H^{k-1}},
\eeno
which implies 
\beq\label{eq:comp 2a}
\|\vv z_L|_{t=0}\|_{H^{k-1}}^2\leq C_{02}^wL^{-2}.
\eeq

In view of \eqref{eq:sr6} and \eqref{eq:comp 2a}, we close the {\it a priori} estimate for $\vv z_L$ by a standard continuity argument. Our initial ansatz is as follows:
\beq\label{eq:c 8a} 
{\max_{0\leq t\leq T}}\bigl(L^{\f12}\|\vv z_L\|_{L^2}+L^{-\f12}\|\vv u\|_{L^2}+\|\vv z_L\|_{H^{k-1}}^2\bigr)\leq\f1{4C_1}.
\eeq
By \eqref{eq:ansatz 1} and \eqref{eq:comp 2a}, the inequality in \eqref{eq:c 8a} holds strictly at $t=0$ for sufficiently large $L$.

Using \eqref{eq:c 8a}, we derive from \eqref{eq:sr6} that
\beq\label{eq:sr6a}
\begin{aligned}
&\frac{d}{dt}\|\vv z_L\|_{H^{k-1}}^2+\f12\|\na\vv z_L\|_{H^{k-1}}^2\leq 2C_2\|\na\vv u\|_{H^{k-1}}^2\|\vv z_L\|_{H^{k-1}}^2+2C_{01}^we^{C_3\cE_{0,T}}L^{-2}\|\na\vv u\|_{H^{k-1}}^2.
\end{aligned}
\eeq

Applying Gronwall's inequality to \eqref{eq:sr6a} and using \eqref{eq:comp 2a}, we derive that for every $t\in[0,T]$,
\begin{align*}
&\|\vv z_L\|_{H^{k-1}}^2+\f12\int_0^t\|\na\vv z_L\|_{H^{k-1}}^2d\tau\\
&\leq\exp\Bigl(2C_2\int_0^t\|\na\vv u\|_{H^{k-1}}^2d\tau\Bigr)\cdot\Bigl(C_{02}^wL^{-2}+2C_{01}^we^{C_3\cE_{0,T}}L^{-2}\int_0^t\|\na\vv u\|_{H^{k-1}}^2d\tau\Bigr),
\end{align*}
which along with \eqref{eq:ansatz 1} and the fact that $x\leq e^x$ for $x>0$ implies 
\beq\label{eq:c 7}
{\max_{0\leq t\leq T}}\|\vv z_L\|_{H^{k-1}}^2+\f12\int_0^T\|\na\vv z_L\|_{H^{k-1}}^2dt\leq C_{03}^we^{C_4\cE_{0,T}}L^{-2}=:A_1L^{-2},
\eeq 
where $C_{03}^w=2(C_{02}^w+2C_{01}^w)$ and $C_4=2C_2+C_3+1$. Using \eqref{eq:c 7} and \eqref{eq:ansatz 1}, we have
\begin{align*}
{\max_{0\leq t\leq T}}\bigl(L^{\f12}\|\vv z_L\|_{L^2}+L^{-\f12}\|\vv u\|_{L^2}+\|\vv z_L\|_{H^{k-1}}^2\bigr)&\leq \sqrt{A_1}L^{-\f12}+\sqrt{\cE_{0,T}}L^{-\f12}+A_1L^{-2}\\
&\leq3\bigl(C_{03}^we^{C_4\cE_{0,T}}L^{-1}\bigr)^{\f12}+C_{03}^we^{C_4\cE_{0,T}}L^{-2}.
\end{align*} 
Then, we take $L_{0,T}^w:=c_0^we^{c\cE_{0,T}}$ with 
$c_0^w=(25C_1)^2C_{03}^w$ and $c=\max\{C_4,c_1\}$, such that  for all $L\geq L_{0,T}^w$, 
\beno 
{\max_{0\leq t\leq T}}\bigl(L^{\f12}\|\vv z_L\|_{L^2}+L^{-\f12}\|\vv u\|_{L^2}+\|\vv z_L\|_{H^{k-1}}^2\bigr)\leq\f1{8C_1}.
\eeno 
This improves the initial ansatz \eqref{eq:c 8a} and closes the continuity argument. 

Thus, for all $L\geq L_{0,T}^w=c_0^we^{c\cE_{0,T}}$, we derive from \eqref{eq:c 7} that 
\beq\label{eq:c 9} 
\max_{0\leq t\leq T}\|\vv z_L\|_{H^{k-1}}^2+\int_0^{T}\|\na\vv z_L\|_{H^{k-1}}^2dt\leq C_{0}^we^{c\cE_{0,T}}L^{-2}.
\eeq 
By virtue of \eqref{eq:c 9} and \eqref{eq:ansatz 1},  we derive from \eqref{eq:est for mean 1}, \eqref{eq:c 2} and \eqref{eq:c 3} that 
\beq\label{eq:c 9a}
\max_{0\leq t\leq T}\bigl(L^{-2}\|\euL\|_{L^2}^2+\|\na\euL\|_{H^{k-1}}^2\bigr)\leq C_{0}^we^{c\cE_{0,T}}L^{-2},
\eeq
\beq\label{eq:c 10} 
\begin{aligned}
&\sup_{0\leq t\leq T}\bigl(\|\vv w_e\|_{H^{k-1}}^2+\|\na\euL\|_{H^{k-1}}^2
+\|\euL\|_{W^{k-1,6}}^2+\|\euL\|_{W^{k-2,\infty}}^2\bigr)\\
&\qquad\qquad\qquad\qquad+\int_0^T\|\na\vv w_e\|_{H^{k-1}}^2dt\leq C_{0}^we^{c\cE_{0,T}}L^{-2}.
\end{aligned}\eeq 

{\bf Step 4. Solvability of \eqref{eq:INS on Q 2L} and the total error estimates.} {First, the short-time existence of $(\vv w_p^L,\vv u_p^L)$ in $H^{k-1}(Q_{2L})\times H^k(Q_{2L})$ guarantees the short-time existence of a solution $(\vv z_L,\vv u_e)\in H^{k-1}(Q_{2L})\times H^k(Q_{2L})$ to \eqref{eq:comp 1}. For fixed  $L\ge L_{0,T}^w$, \eqref{eq:c 9} together with the continuity argument shows that the short-time solution can be extended to the time interval $[0,T]$. Consequently, the unique short-time solution $(\vv w_p^L,\vv u_p^L)$ of \eqref{eq:INS on Q 2L} extends to $[0,T]$ with $\vv w_p^L=\vv w^L-\overline{\vv w_e}-\vv z_L\in C\bigl([0,T];H^{k-1}(Q_{2L})\bigr)\cap L^2\bigl([0,T];H^{k}(Q_{2L})\bigr)$, and $\vv u_p^L=\vv u^L-\vv u_e\in C\bigl([0,T];H^k(Q_{2L})\bigr)\cap L^2\bigl([0,T];H^{k+1}(Q_{2L})\bigr)$.}

{\it Step 4.1. The error estimates for $\vv w-\vv w_p^L$.} We first decompose the error as follows:
\beno 
\vv w-\vv w_p^L=(\vv w-\vv w^L)+(\vv w^L-\vv w_p^L)
=(\vv w-\vv w^L)+\vv w_e.
\eeno
Since $\vv w-\vv w^L=(1-\varphi_L)\vv w$, we have 
\begin{align*}
&\|\vv w-\vv w^L\|_{H^{k-1}}^2
\lesssim\sum_{m=0}^{k-1}\sum_{j=0}^{m}\|\langle x\rangle^{-1}\na^{m-j}(1-\varphi_L)\|_{L^\infty}^2\|\langle x\rangle\na^j\vv w\|_{L^2}^2
\overset{L\geq 1}{\lesssim}L^{-2}\sum_{j=0}^{k-1}\|\langle x\rangle\na^j\vv w\|_{L^2}^2,
\end{align*}
which along with \eqref{eq:propagation 2a} and $c\geq c_1\geq 1$ implies
$\sup_{0\leq t\leq T}\|\vv w-\vv w^L\|_{H^{k-1}}^2
\leq C_0^we^{c\cE_{0,T}}L^{-2}. $
This together with \eqref{eq:c 10} yields
\beq\label{eq:c 11}
\sup_{0\leq t\leq T}\|\vv w-\vv w_p^L\|_{H^{k-1}(Q_{2L})}^2
\leq C_0^we^{c\cE_{0,T}}L^{-2}.
\eeq

For $\vv u-\vv u^L=(1-\varphi_L)\vv u$, a similar derivation as that for $\vv w-\vv w^L$ leads to
\begin{align*}
&\|\na(\vv u-\vv u^L)\|_{H^{k-1}}\lesssim L^{-1}\|\vv u\|_{H^{k-1}}+L^{-1}\sum_{j=0}^{k-1}\|\langle x\rangle\na^j\na\vv u\|_{L^2},
\end{align*}
{Using \eqref{eq:div-curl 3} with $\lambda=\langle x\rangle^2$ for which $\f{|\na\lambda|}{\sqrt\lambda}\lesssim 1$, we get}
\beno 
\|\langle x\rangle\na^j\na\vv u\|_{L^2}\lesssim\sum_{l=0}^j\|\langle x\rangle\na^l\curl\vv u\|_{L^2}+\|\vv u\|_{L^2},\quad j=0,\dots, k-1.
\eeno 
Hence, by virtue of \eqref{eq:ansatz 1}, \eqref{eq:propagation 2a} and $c\geq c_1\geq 1$, we obtain 
\begin{align*}
\sup_{0\leq t\leq T}\|\na(\vv u-\vv u^L)\|_{H^{k-1}}^2
&\leq C_0^we^{c\cE_{0,T}}L^{-2}.
\end{align*}
Using Sobolev inequalities that  $\|f\|_{L^6(\R^3)}\lesssim\|\na f\|_{L^2(\R^3)}$ and  $\|f\|_{L^\infty(\R^3)}\lesssim\|\na f\|_{H^1(\R^3)}$, we derive
\beno\begin{aligned}
&\sup_{0\leq t\leq T}\bigl(\|\na(\vv u-\vv u^L)\|_{H^{k-1}}^2+\|\vv u-\vv u^L\|_{W^{k-1,6}}^2+\|\vv u-\vv u^L\|_{W^{k-2,\infty}}^2\bigr)\\
&\quad\leq C\sup_{0\leq t\leq T}\|\na(\vv u-\vv u^L)\|_{H^{k-1}}^2\leq C_0^we^{c\cE_{0,T}}L^{-2},
\end{aligned}\eeno
which together with \eqref{eq:c 10} implies
\beq\label{eq:c 12}\begin{aligned}
&\sup_{0\leq t\leq T}\bigl(\|\na(\vv u-\vv u_p^L)\|_{H^{k-1}(Q_{2L})}^2+\|\vv u-\vv u_p^L\|_{W^{k-1,6}(Q_{2L})}^2+\|\vv u-\vv u_p^L\|_{W^{k-2,\infty}(Q_{2L})}^2\bigr)\\
&\quad\leq C_0^we^{c\cE_{0,T}}L^{-2}.
\end{aligned}\eeq
Combining \eqref{eq:c 11} and \eqref{eq:c 12}, we arrive at \eqref{eq:error estimate 2}.

{\it Step 4.2. Estimates for $\vv w_p^L$.} 
Taking $L^2$-inner product of \eqref{eq:eq for upl} with $\vv u_p^L$ and using $\div\vv u_p^L=0$, we derive
$
\f12\f{d}{dt}\|\vv u_p^L\|_{L^2}^2+\|\na\vv u_p^L\|_{L^2}^2=0,$
which yields the basic energy identity on $Q_{2L}$
\beq\label{eq:c 15}
\|\vv u_p^L\|_{L^2}^2+2\int_0^t\|\na\vv u_p^L\|_{L^2}^2d\tau=\|\P_0(\varphi_L\vv u_0)\|_{L^2}^2\leq\|\vv u_0\|_{L^2}^2\leq C_0^w,\quad\forall\,t\in[0,T].
\eeq

Since $\vv w_p^L=\vv w^L-\vv w_e=\varphi_L\na\times\vv u-\vv w_e$, using \eqref{eq:ansatz 1}, \eqref{eq:c 10} and $L\geq c_0^we^{c\cE_{0,T}}$, we obtain
\begin{align*}
\sup_{0\leq t\leq T}\|\vv w_p^L\|_{H^{k-1}}^2+\int_0^T\|\na\vv w_p^L\|_{H^{k-1}}^2dt&\leq \sup_{0\leq t\leq T}(C\|\vv w\|_{H^{k-1}}^2+2\|\vv w_e\|_{H^{k-1}}^2)
+C\int_0^T\|\na\vv u\|_{H^{k}}^2dt\\
&\quad
+2\int_0^T\|\na\vv w_e\|_{H^{k-1}}^2dt\leq C\cE_{0,T}+C_0^w,
\end{align*}
which along with $\vv w_p^L=\na\times\vv u_p^L$, $\div\vv u_p^L=0$ and \eqref{eq:c 15} implies
\beq\label{eq:c 16}
\sup_{0\leq t\leq T}(\|\vv u_p^L\|_{H^k}^2+\|\vv w_p^L\|_{H^{k-1}}^2)+\int_0^T(\|\na\vv u_p^L\|_{H^{k}}^2+\|\vv w_p^L\|_{H^{k}}^2)dt\leq C\cE_{0,T}+C_0^w.
\eeq
This together with \eqref{eq:poincare} gives rise to 
\eqref{eq:error estimate 2a}. The theorem is proved.
\end{proof}

\begin{remark}
The velocity error $\vv u-\vv u_p^L$ is estimated in $W^{k-1,6}(Q_{2L})\cap W^{k-2,\infty}(Q_{2L})$,  and in particular in $W^{1,6}(Q_{2L})\cap L^{\infty}(Q_{2L})$, rather than in $L^2(Q_{2L})$, since no spatial decay is assumed for $\vv u$. On the other hand, this choice allows the error estimate in \eqref{eq:error estimate 2} to be uniform in $T$ whenever $\cE_{0,T}$ is independent of $T$; equivalently, the coefficient of the bound depends on $T$ only through $\cE_{0,T}$. Moreover, the threshold $L_{0,T}^w$ for the box size depends on $T$ only through $\cE_{0,T}$, whereas the sufficient threshold in \cite[Theorem~1.1]{HLXY1} also contains the factor $e^{c_0T}$.
\end{remark}

\section{Fourier spectral approximation and numerical error analysis}
The preceding section has truncated the whole-space problem \eqref{eq:vorticity} to the periodic large-box system \eqref{eq:INS on torus}. We now discretize this periodic system by the Fourier spectral
method and the Lawson--Euler method introduced in \eqref{eq:scheme}, and estimate the error $(\vv w_p^L-\vv w^n,\ \vv u_p^L-\vv u^n)$ in Sobolev norms, in particular the $H^2$-norm of $\vv u_p^L-\vv u^n$.

\subsection{Auxiliary estimates for the numerical error}\label{subsec:error-analysis}
We first prove two auxiliary lemmas that will be used frequently in the subsequent analysis.

\begin{lemma}[Heat semigroup decay]\label{lem:heat-decay}
Let $l\in\Z_{\geq0}$ and let $f \in {H^l}(Q_{2L})$ be $4L$-periodic on $Q_{2L}$. There holds
\beq\label{eq:heat estimate}
 2t \, \| \nabla e^{t\Delta}f\|_{H^l}^2
 \le \|f\|_{H^l}^2-\| e^{t\Delta} f \|_{H^l}^2,\quad t > 0.
\eeq
Moreover, for $l\in\Z_{\geq1}$, there holds
\beq\label{eq:dissipation estimate}
t\| \nabla f\|_{H^{l-1}}^2 \lesssim \|f\|_{H^l}^2 -\| e^{t\Delta} f \|_{H^l}^2,\quad t\in(0,1].
\eeq
\end{lemma}
\begin{proof}
We prove \eqref{eq:heat estimate} and \eqref{eq:dissipation estimate} separately.

{\bf Step 1. Proof of \eqref{eq:heat estimate}.}
For simplicity, we write $u(t):=e^{t\Delta}f$ in place of $u(t,x):=e^{t\Delta}f(x)$. Since $f \in H^l(Q_{2L})$, 
$u\in C([0,\infty);H^l(Q_{2L}))\cap C^\infty((0,\infty);H^\infty(Q_{2L}))$
solves
\beno 
\p_tu-\Delta u=0,\quad u|_{t=0}=f.
\eeno
Taking the $L^2(Q_{2L})$-inner product with $u$ and integrating by parts, we get
\[
\frac12\frac{d}{dt}\|u(t)\|_{L^2}^2+\|\na u(t)\|_{L^2}^2=0,
\]
Integrating in time over $[0,t]$ yields the energy identity
\beq\label{eq:heat-1}
\|u(t)\|_{L^2}^2=\|f\|_{L^2}^2-2\int_0^t\|\na u(s)\|_{L^2}^2\,ds.
\eeq
Since $\na u$ also solves the heat equation, we have $\frac12\frac{d}{ds}\|\na u(s)\|_{L^2}^2=-\|\Delta u(s)\|_{L^2}^2\leq 0$ for $s>0$, so 
$\|\na u(s)\|_{L^2}^2$ is non-increasing. Thus, we have $\|\na u(s)\|_{L^2}^2\geq\|\na u(t)\|_{L^2}^2$ for $s\in(0,t\,]$ and 
\beno 
\int_0^t\|\na u(s)\|_{L^2}^2\,ds\geq t\|\na u(t)\|_{L^2}^2.
\eeno  
Substituting this into  \eqref{eq:heat-1} establishes \eqref{eq:heat estimate} for $l=0$. 

For $|\al|\leq l$,  applying the case $l=0$ to $\p^\al f\in L^2(Q_{2L})$ and using $e^{t\Delta}\p^\al f=\p^\al e^{t\Delta}f$, we get
\beno 
\| e^{t\Delta}\p^\al f \|_{L^2}^2 
\le \|\p^\al f\|_{L^2}^2 - 2t \, \| \nabla e^{t\Delta}\p^\al f\|_{L^2}^2.
\eeno
Summing over $|\al|\le l$ and noting $\|g\|_{H^l}^2=\sum_{|\al|\leq l}\|\p^\al g\|_{L^2}^2$, we obtain \eqref{eq:heat estimate}. 

{\bf Step 2. Proof of \eqref{eq:dissipation estimate}.} Let $\xi_{\vv k}:=\pi\vv k/(2L)$. Since the zero mode cancels, applying Parseval's identity \eqref{eq:Fourier norm} gives
\beno 
\|f\|_{H^l}^2 -\| e^{t\Delta} f \|_{H^l}^2\sim(4L)^{-3}\sum_{\vv k\in\Z^3\setminus\{\vv 0\}}\sum_{j=0}^{l}|\xi_{\vv k}|^{2j}\bigl(1-e^{-2t|\xi_{\vv k}|^2}\bigr)|f^{(\vv k)}|^2.
\eeno
Let $h(\lambda):=\sum_{j=0}^{l}\lambda^{j}(1-e^{-2t\lambda})$ with $\lambda>0$ and $t\in(0,1]$. If $t\lambda\leq 1$, we have $1-e^{-2t\lambda}\geq\f12t\lambda$ and hence $h(\lambda)\geq\f12t\lambda\sum_{j=0}^{l}\lambda^{j}$. If $t\lambda>1$, using $t\in(0,1]$, we have $\lambda>1\geq t$ and hence $h(\lambda)\geq(1-e^{-2})t\lambda\sum_{j=0}^{l-1}\lambda^j$. Consequently, we obtain $h(\lambda)\geq\f{t}{2}\lambda\sum_{j=0}^{l-1}\lambda^j$, and thus 
\beno 
\|f\|_{H^l}^2 -\| e^{t\Delta} f \|_{H^l}^2\gtrsim\f{t}{2}\cdot (4L)^{-3}\sum_{\vv k\in\Z^3\setminus\{\vv 0\}}|\xi_{\vv k}|^2\sum_{j=0}^{l-1}|\xi_{\vv k}|^{2j}|f^{(\vv k)}|^2\mathrel{\rev{\sim}}\f{t}{2}\|\na f\|_{H^{l-1}}^2.
\eeno
This establishes \eqref{eq:dissipation estimate} and  completes the proof.
\end{proof}

\begin{lemma}[Discrete-in-time Sobolev bound]\label{lem:discrete-sup-H2}
Let \(T>0\), \(M\in \Z_{\geq 1}\), \(\tau = T/M\in(0,1]\), \(t_n = n\tau\) and \(I_n=[t_n, t_{n+1}]\). Let $L_{0,T}^w:=c_0^we^{c\cE_{0,T}}$ be the quantity determined in  Theorem \ref{thm:t3}. Then, under the assumptions of Theorem \ref{cor:c1} with $k\in\Z_{\geq 3}$ and $\gamma=1$, for all $L\geq L_{0,T}^w$, we have
\beq\label{eq:stability}
\tau \sum_{n=0}^{M-1}\sup_{t\in I_n}\|\vv w_p^L(t)\|_{H^{k-1}(Q_{2L})}^2
\le C_0^w+C\cE_{0,\!T}+C\tau\cE_{0,\!T}^2.
\eeq
Here and in what follows, $\vv w_p^L(t)$ abbreviates $\vv w_p^L(t,x)$, and the same convention applies to analogous notations.
\end{lemma}
\begin{proof}
Thanks to Theorem \ref{thm:t3}, we have 
$\vv w_p^L\in C([0,T];H^{k-1}(Q_{2L}))\cap L^2([0,T];H^{k}(Q_{2L}))$. By the equation for $\vv w_p^L$ in \eqref{eq:INS on Q 2L}, using \eqref{eq:est for N} with $r=k-1$ and then \eqref{eq:poincare} for zero-mean $\vv w_p^L$ and $\vv u_p^L$, we get
\begin{align*}
\|\p_t\vv w_p^L\|_{H^{k-2}}
&\lesssim\|\vv w_p^L\|_{H^k}+\|\na\vv w_p^L\|_{H^{k-2}}\|\na\vv u_p^L\|_{H^{k-1}}\lesssim(1+\|\vv w_p^L\|_{H^{k-1}})\|\vv w_p^L\|_{H^k},
\end{align*}
which along with \eqref{eq:c 16} implies
\beq\label{eq:st 1} 
\int_0^T\|\p_t\vv w_p^L\|_{H^{k-2}}^2dt\leq C
(1+\sup_{0\leq t\leq T}\|\vv w_p^L\|_{H^{k-1}}^2)\int_0^T\|\vv w_p^L\|_{H^k}^2dt\leq C_0^w+C\cE_{0,T}+C\cE_{0,T}^2.
\eeq 

By continuity in time, for each $n\in\{0,1,\dots,M-1\}$, there exists $s_n\in I_n$ such that
\beno
\|\vv w_p^L(s_n)\|_{H^{k-1}}^2
=\sup_{t\in I_n}\|\vv w_p^L(t)\|_{H^{k-1}}^2.
\eeno
Then for any $t\in I_n$,  we have
\begin{align}\label{eq:st 2}
\|\vv w_p^L(s_n)\|_{H^{k-1}}^2
&=\|\vv w_p^L(t)\|_{H^{k-1}}^2
+\int_t^{s_n}\frac{d}{ds}\|\vv w_p^L(s)\|_{H^{k-1}}^2\,ds\notag\\*
&\leq\|\vv w_p^L(t)\|_{H^{k-1}}^2
+C\int_{t_n}^{t_{n+1}}\|\p_s\vv w_p^L(s)\|_{H^{k-2}}\|\vv w_p^L(s)\|_{H^k}\,ds.
\end{align}

Integrating \eqref{eq:st 2} over $t\in I_n$, and summing the resulting inequalities over $n$, we derive
\begin{align*}
\tau\sum_{n=0}^{M-1}\sup_{t\in I_n}\|\vv w_p^L(t)\|_{H^{k-1}}^2
&\leq\int_0^T\|\vv w_p^L\|_{H^{k-1}}^2\,dt
+C\tau\int_0^T\bigl(\|\p_t\vv w_p^L\|_{H^{k-2}}^2+\|\vv w_p^L\|_{H^k}^2\bigr)\,dt,
\end{align*}
which together with \eqref{eq:c 16}, \eqref{eq:st 1}, and $0<\tau\leq1$ implies
\beno
\tau\sum_{n=0}^{M-1}\sup_{t\in I_n}\|\vv w_p^L(t)\|_{H^{k-1}}^2\leq C_0^w+C\cE_{0,T}+C\tau\cE_{0,T}^2.
\eeno
This establishes \eqref{eq:stability} and proves the lemma.
\end{proof}

\subsection{Scheme-form representation of the exact periodic solution}
To compare the exact solution with the numerical solution, we express the exact solution  at
the grid points in the same algebraic form as that used in the scheme \eqref{eq:scheme}, up to remainder terms. 

Let $M\in\Z_{\geq 1}$, $\tau=\f{T}{M}$ and $t_n=n\tau$ for $n=0,\cdots,M$, so that
$
[0,T]=\bigcup_{n=0}^{M-1}[t_n,t_{n+1}].
$
Applying Duhamel's formula to the equation for $\vv w_p^L$ in \eqref{eq:INS on Q 2L}, we obtain
\begin{align}\label{eq:mild-split}
\vv w_p^L(t_{n+1})
&=e^{\tau\Delta}\vv w_p^L(t_n)
+\int_{t_n}^{t_{n+1}}e^{(t_{n+1}-s)\Delta}\,\mathcal N(\vv w_p^L,\vv u_p^L)(s)\,ds\notag \\
&=e^{\tau\Delta}\vv w_p^L(t_n)
+\int_{t_n}^{t_{n+1}}e^{(t_{n+1}-s)\Delta}\,\mathcal N_N(\vv w_p^L,\vv u_p^L)(s)\,ds
+R_0^{n+1}, 
\end{align}
where $\mathcal N_N(\vv f,\vv g)=\Pi_N[\cN(\Pi_N\vv f,\Pi_N\vv g)]$ and the remainder $R_0^{n+1}$ is defined by
\begin{equation}\label{eq:R0}
R_0^{n+1}
:=\int_{t_n}^{t_{n+1}}e^{(t_{n+1}-s)\Delta}
\Big(\mathcal N-\mathcal N_N\Big)(\vv w_p^L,\vv u_p^L)(s)\,ds.
\end{equation}

Next, applying left-endpoint quadrature to the full integrand yields
\begin{equation}\label{eq:midpoint-quadrature}
\int_{t_n}^{t_{n+1}} e^{(t_{n+1}-s)\Delta}\,\mathcal N_N(\vv w_p^L,\vv u_p^L)(s)\,ds
=
\tau e^{\tau\Delta}\,
\mathcal N_N(\vv w_p^L,\vv u_p^L)(t_n)
+R_1^{n+1},
\end{equation}
where the remainder $R_1^{n+1}$ is given by
\begin{equation}\label{eq:R1}
R_1^{n+1}
:=
\int_{t_n}^{t_{n+1}} \Bigl[
e^{(t_{n+1}-s)\Delta}\,
\mathcal N_N(\vv w_p^L,\vv u_p^L)(s)
-e^{\tau\Delta}\,
\mathcal N_N(\vv w_p^L,\vv u_p^L)(t_n)
\Bigr]\,ds.
\end{equation}

Since $\vv u_p^L$ satisfies the elliptic equation in \eqref{eq:INS on Q 2L}, we use the zero-mean operator $\mathcal K_L$ defined in \eqref{eq:periodic a} to recover $\vv u_p^L$ from $\vv w_p^L$ as follows
\beq\label{eq:u in K} 
\vv u_p^L(t)=\mathcal K_L (\vv w_p^L(t)).
\eeq

Combining \eqref{eq:mild-split} and \eqref{eq:midpoint-quadrature} with \eqref{eq:u in K}, we obtain
\begin{equation}\label{eq:solution}
\left\{
\begin{aligned}
&\vv u_p^L(t_n)=\mathcal K_L(\vv w_p^L(t_n)),
\quad x\in Q_{2L},\\
&\vv w_p^L(t_{n+1})
=
e^{\tau\Delta}\vv w_p^L(t_n)
+\tau e^{\tau\Delta}\,
\mathcal N_N(\vv w_p^L,\vv u_p^L)(t_n)
+R_0^{n+1}+R_1^{n+1}.
\end{aligned}
\right.
\end{equation}

\subsection{Numerical error estimates and proof of Theorem \ref{thm:t5}}
Motivated by \eqref{eq:solution}, given  \(\vv w^0=\Pi_N[\na\times(\varphi_L\vv u_0)]\), we define the numerical scheme for $\vv u^n$ and $\vv w^n$ as follows
\beq\label{eq:scheme a}
\left\{
\begin{aligned}
&\vv u^n=\cK_L\vv w^n,\quad x\in Q_{2L},\\
&\vv w^{n+1}
=
e^{\tau\Delta}\vv w^n
+\tau e^{\tau\Delta}\,
\mathcal N_N(\vv w^n,\vv u^n).
\end{aligned}
\right.
\eeq
This is precisely the numerical scheme given in \eqref{eq:scheme}. 

For $n=0,1,\cdots,M$, we define the errors
\[
\vv e_u^n:=\vv u_p^L(t_n)-\vv u^n,
\quad \vv e_w^n:=\vv w_p^L(t_n)-\vv w^n. 
\]
By virtue of \eqref{eq:solution} and \eqref{eq:scheme a}, we have
\begin{equation}\label{eq:velocity-errors-refined}
\vv e_u^n
=\mathcal K_L\vv e_w^n,\quad\na\times\vv e_u^n=\vv e_w^n.
\end{equation}
We remark that $\vv w_p^L$, $\vv u_p^L$, $\vv w^n$, $\vv u^n$, $\vv e_w^n$, and $\vv e_u^n$ all satisfy the zero-mean condition.

We are now in  a position to prove the main theorem (Theorem \ref{thm:t5}).

\begin{proof}[Proof of Theorem \ref{thm:t5}] Under the assumptions of Theorem \ref{thm:t5}, there exist constants \(c_0^{w} \gg 1\) and $c\geq 1$, such that for all
\(
L \ge L_{0,T}^{w} := c_0^{w}e^{c\cE_{0,T}}\geq 1,
\) 
Theorem \ref{thm:t3}  holds. For simplicity, we set $m:=k-1\geq 2$ and let $\vv w_p^L\in C\bigl([0,T];H^m(Q_{2L})\bigr)\cap L^2\bigl(0,T;H^{m+1}(Q_{2L})\bigr)$ denote the solution to \eqref{eq:INS on torus} obtained in Theorem \ref{thm:t3}. Moreover, $\vv u_p^L\in C\bigl([0,T];H^{m+1}(Q_{2L})\bigr)$ and $\vv u_p^L\in L^2\bigl(0,T;H^{m+2}(Q_{2L})\bigr)$. 

We first derive the error estimates for $\vv e_w^n$ and $\vv e_u^n$. Combining these with the error estimate for $\vv w-\vv w_p^L$ given in \eqref{eq:error estimate 2}, we obtain the total error estimate stated in \eqref{eq:error}. We divide the proof into several steps.

{\bf Step 1. The error equation for $\vv e_u^n$.} 
To derive the error estimates for  $\vv e_w^n$ and  $\vv e_u^n$, it suffices to estimate the velocity error $\vv e_u^n$, which yields the estimate for $\vv e_w^n=\na\times\vv e_u^n$.

From the definitions, the operators $\cK_L$, $\Pi_N$, $\P_0$, and $e^{\tau\Delta}$ commute with each other. Then, by virtue of \eqref{eq:N to u}, we obtain
\beq\label{eq:s 1}\begin{aligned}
\vv u_p^L(t_{n+1})&=
e^{\tau\Delta}\vv u_p^L(t_n)
+\tau e^{\tau\Delta}\cB_N(\vv u_p^L,\vv u_p^L)(t_n)
+\vv\r_0^{n+1}+\vv\r_1^{n+1},\\
\vv u^{n+1}&=e^{\tau\Delta}\vv u^n
+\tau e^{\tau\Delta}\cB_N(\vv u^n,\vv u^n),
\end{aligned}\eeq
where $\cB(\vv f,\vv g):=-\P_0(\vv f\cdot\na\vv g),\,\, \cB_N(\vv f,\vv g):=\Pi_N\cB(\Pi_N\vv f,\Pi_N\vv g)$ and
\beq\label{eq:def of rho 0}
\vv\r_0^{n+1}:=\cK_L R_0^{n+1}=\int_{t_n}^{t_{n+1}}e^{(t_{n+1}-s)\Delta}
\big(\cB-\cB_N\big)(\vv u_p^L,\vv u_p^L)(s)\,ds,
\eeq
\beq\label{eq:def of rho 1}
\vv\r_1^{n+1}:=\cK_L R_1^{n+1}=\int_{t_n}^{t_{n+1}} \Bigl[
e^{(t_{n+1}-s)\Delta}\,
\cB_N(\vv u_p^L,\vv u_p^L)(s)
-e^{\tau\Delta}\,
\cB_N(\vv u_p^L,\vv u_p^L)(t_n)
\Bigr]\,ds.
\eeq

Thus, we derive from \eqref{eq:s 1} that
\begin{equation}\label{eq:error-eqn-main-compact}
\vv{e}_u^{n+1}
= e^{\tau\Delta}\,\vv{e}_u^n
  +\tau\,\Phi^{n+1}
  +\vv\rho^{n+1},
\end{equation}
where $\vv\rho^{n+1}:=\vv\rho_0^{n+1}+\vv\rho_1^{n+1}$ and  $\Phi^{n+1}:=\Phi^{n+1}_1+\Phi^{n+1}_2$ with
\beq\label{def:phin}
\Phi_1^{n+1}
=e^{\tau\Delta}\big[
\cB_N\bigl(\vv e_u^n,\vv u_p^L(t_n)\bigr)
+\cB_N\bigl(\vv u_p^L(t_n),\vv e_u^n\bigr)\big],
\quad \Phi_2^{n+1}:=-e^{\tau\Delta}\big[\cB_N\bigl(\vv e_u^n,\vv e_u^n\bigr)\big].
\eeq

{\bf Step 2. Estimate for $\vv e_u^{n+1}$.} 
Taking the $H^2$-norm squared on both sides of
\eqref{eq:error-eqn-main-compact}, we get 
\beq\label{eq:s 3}\begin{aligned}
\|\vv{e}_u^{n+1}\|_{H^2}^2
&\le
\|e^{\tau\Delta}\vv{e}_u^n\|_{H^2}^2
+2\tau^2\,\|\Phi^{n+1}\|_{H^2}^2
+2\|\vv\rho^{n+1}\|_{H^2}^2
+2\bigl(\tau\Phi^{n+1}+\vv\rho^{n+1}\,\big|\, e^{\tau\Delta}\vv{e}_u^n\bigr)_{H^2}.
\end{aligned}
\eeq

In view of Lemma \ref{lem:heat-decay}, we introduce the heat dissipation for the velocity error as follows:
\beno
\cD_n:=\|\vv{e}_u^{n}\|_{H^2}^2-\|e^{\tau\Delta}\vv{e}_u^{n}\|_{H^2}^2.
\eeno
Then, we have $\|e^{\tau\Delta}\vv{e}_u^n\|_{H^2}^2=\|\vv{e}_u^{n}\|_{H^2}^2-\cD_n$. By virtue of \eqref{eq:heat estimate}, \eqref{eq:dissipation estimate} and $\tau\in(0,1)$, we get
\beq\label{eq:s 5}
\tau\,\|\nabla e^{\tau\Delta}\vv{e}_u^n\|_{H^2}^2\leq\f12\cD_n,\quad \tau\,\|\nabla\vv{e}_u^n\|_{H^1}^2\leq C\cD_n.
\eeq

For the last term in \eqref{eq:s 3}, using integration by parts together with Young's inequality, we obtain
\begin{align*}
2\bigl(\tau\Phi^{n+1}+\vv\rho^{n+1}\,\big|\, e^{\tau\Delta}\vv{e}_u^n\bigr)_{H^2}&\leq 2(\tau\Phi^{n+1}+\vv\rho^{n+1}\,|\,e^{\tau\Delta}\vv{e}_u^n)+\tau\,\|\nabla e^{\tau\Delta}\vv{e}_u^n\|_{H^2}^2\\
&\qquad
+2\tau\,\|\Phi^{n+1}\|_{H^1}^2
+\frac{2}{\tau}\,\|\vv\rho^{n+1}\|_{H^1}^2.
\end{align*}
Using $\|e^{\tau\Delta}\vv{e}_u^n\|_{H^2}^2=\|\vv{e}_u^n\|_{H^2}^2-\cD_n$, \eqref{eq:s 5} and $\tau\in(0,1)$, we derive from \eqref{eq:s 3} that 
\beq\label{eq:s 4}\begin{aligned} 
\|\vv{e}_u^{n+1}\|_{H^2}^2+\f12\cD_n
&\leq\|\vv{e}_u^n\|_{H^2}^2+4\tau\,\|\Phi^{n+1}\|_{H^1}^2+2\tau^2\,\|\nabla^2\Phi^{n+1}\|_{L^2}^2+\frac{4}{\tau}\|\vv\rho^{n+1}\|_{H^1}^2\\
&\qquad
+2\|\na^2\vv\rho^{n+1}\|_{L^2}^2+2(\tau\Phi^{n+1}+\vv\rho^{n+1}\,|\,e^{\tau\Delta}\vv{e}_u^n).
\end{aligned}\eeq

{\bf Step 3. Bounds for the RHS terms in \eqref{eq:s 4}.} We estimate these terms one by one. 
\smallskip

{\it Step 3.1. Bound of $\tau\bigl(\Phi^{n+1} \,|\, e^{\tau\Delta}\vv e_u^n\bigr)$.} 
Since $\cB_N(\vv f,\vv g)=-\Pi_N\P_0[\Pi_N\vv f\cdot\na\Pi_N\vv g]$, using the self-adjointness of $\P_0$, $e^{\tau\Delta}$ and $\Pi_N$ on $L^2(Q_{2L})$, together with integration by parts and $\div\vv u_p^L=0$, we obtain
\begin{align*}
&\bigl|\bigl(\Phi^{n+1}_1\,|\, e^{\tau\Delta}\vv e_u^n\bigr)\bigr|
=\bigl|\bigl(\Pi_N\vv e_u^n\cdot\na\Pi_N\vv u_p^L(t_n)\,|\,\P_0\Pi_N[e^{2\tau\Delta}\vv e_u^n]\bigr)
-\bigl(\Pi_N\vv e_u^n\,|\,\Pi_N\vv u_p^L(t_n)\cdot\na\P_0\Pi_N[e^{2\tau\Delta}\vv e_u^n]\bigr)\bigr|\\
&\quad\lesssim\|\Pi_N\vv e_u^n\|_{L^3}\|\na\Pi_N\vv u_p^L(t_n)\|_{L^2}\|\P_0\Pi_N[e^{2\tau\Delta}\vv e_u^n]\|_{L^6}
+\|\Pi_N\vv u_p^L(t_n)\|_{L^\infty}\|\Pi_N\vv e_u^n\|_{L^2}\|\na\P_0\Pi_N[e^{2\tau\Delta}\vv e_u^n]\|_{L^2},
\end{align*}
\begin{align*}
\bigl|\bigl(\Phi^{n+1}_2\,|\, e^{\tau\Delta}\vv e_u^n\bigr)\bigr|&=\bigl|\bigl(\Pi_N\vv e_u^n\cdot\na\Pi_N\vv e_u^n\,|\, \P_0\Pi_N[e^{2\tau\Delta}\vv e_u^n]\bigr)\bigr|\lesssim\|\Pi_N\vv e_u^n\|_{L^3}\|\na\Pi_N\vv e_u^n\|_{L^2}\|\P_0\Pi_N[e^{2\tau\Delta}\vv e_u^n]\|_{L^6}.
\end{align*}
Using \eqref{eq:sobolev}, \eqref{eq:poincare}, and the facts that $\|e^{\tau\Delta} f\|_{L^2}\leq\| f\|_{L^2}$ (see \eqref{eq:heat estimate}), $\|\Pi_Nf\|_{H^j}\leq\|f\|_{H^j}$ and $\|\P_0f\|_{H^j}\leq\|f\|_{H^j}$, for $j\in\Z_{\geq 0}$, we derive  
\begin{align*}
\tau\bigl|\bigl(\Phi^{n+1} \,|\, e^{\tau\Delta}\vv e_u^n\bigr)\bigr|&\lesssim\tau\|\vv e_u^n\|_{H^1}\|\na\vv u_p^L(t_n)\|_{H^1}\|\na e^{\tau\Delta}\vv e_u^n\|_{L^2}
+\tau\|\vv e_u^n\|_{H^1}\|\na\vv e_u^n\|_{H^1}\|\na e^{\tau\Delta}\vv e_u^n\|_{L^2}\\
&\lesssim\tau^{\f12}\|\vv e_u^n\|_{H^1}\|\na\vv u_p^L(t_n)\|_{H^1}\cdot\cD_n^{\f12}+\|\vv e_u^n\|_{H^1}\cdot\cD_n,
\end{align*}
where we used \eqref{eq:s 5} in the last inequality. By Young's inequality, we obtain 
\beq\label{eq:f 1}
\tau\bigl|\bigl(\Phi^{n+1} \,|\, e^{\tau\Delta}\vv e_u^n\bigr)\bigr|\leq\bigl(\f{1}{16}+C_5\|\vv e_u^n\|_{H^1}\bigr)\cD_n+C\tau\|\na\vv u_p^L(t_n)\|_{H^1}^2\|\vv e_u^n\|_{H^1}^2.
\eeq

{\it Step 3.2. Bound of \( \tau \| \Phi^{n+1}\|_{H^1}^2+ \tau^2 \|\nabla^2 \Phi^{n+1}\|_{L^2}^2\).} {First, we recall that $\cB(\vv f,\vv g)=-\P_0(\vv f\cdot\na\vv g)$. For any $4L$-periodic divergence-free $\vv f,\vv g\in H^{r+1}(Q_{2L})$ with zero-mean, } using \eqref{eq:morse estimate}, \eqref{eq:sobolev}, and \eqref{eq:poincare}, we obtain
\beq\label{eq:s 6}
\begin{aligned} 
\|\cB(\vv f,\vv g)\|_{H^r}&\lesssim\|\vv f\|_{L^\infty}\|\na \vv g\|_{H^r}+\|\vv f\|_{W^{r,6}}\|\na\vv g\|_{L^3}\\
&\lesssim\|\na\vv f\|_{H^1}\|\na\vv g\|_{H^r}+\|\na\vv f\|_{H^r}\|\na\vv g\|_{H^1},\quad r\in\Z_{\geq 1}.
\end{aligned}\eeq 

By virtue of \eqref{def:phin} and the estimates
\begin{align}\label{eq:semi}
\|e^{\tau\Delta} f\|_{L^2}\leq\| f\|_{L^2},\quad \tau^{1/2}\| \nabla e^{\tau \Delta} f \|_{L^2}\lesssim \| f\|_{L^2},
\end{align}
we obtain
\begin{align*}
\|\Phi^{n+1}\|_{H^1}+\tau^{\f12}\|\nabla^2\Phi^{n+1}\|_{L^2}
&\lesssim\|\cB_N\bigl(\vv e_u^n,\vv u_p^L(t_n)\bigr)
+\cB_N\bigl(\vv u_p^L(t_n),\vv e_u^n\bigr)-\cB_N\bigl(\vv e_u^n,\vv e_u^n\bigr)\|_{H^1}.
\end{align*}
Since $\cB_N(\vv f,\vv g)=\Pi_N[\cB(\Pi_N\vv f,\Pi_N\vv g)]$, using \eqref{eq:s 6} with $r=1$, the fact that  $\|\Pi_Nf\|_{H^j}\leq\|f\|_{H^j}$ for $j\in\Z_{\geq 0}$ and \eqref{eq:s 5}, we deduce that
\beq\label{eq:f 2}
\begin{aligned}
\tau\|\Phi^{n+1}\|_{H^1}^2+\tau^2\|\na^2\Phi^{n+1}\|_{L^2}^2&\leq C
\tau\|\na\vv u_p^L(t_n)\|_{H^1}^2\|\na\vv e_u^n\|_{H^1}^2+C\tau\|\na\vv e_u^n\|_{H^1}^4\\
&\leq C
\tau\|\na\vv u_p^L(t_n)\|_{H^1}^2\|\vv e_u^n\|_{H^2}^2+C_6\|\vv e_u^n\|_{H^2}^2\cdot\cD_n.
\end{aligned}
\eeq

{\it Step 3.3. Bounds of  \((\vv\rho_0^{n+1}\,|\, e^{\tau\Delta}\vv{e}_u^n)\), \(\tau^{-1}\|\vv\rho_0^{n+1}\|_{H^1}^2\) and \(\|\nabla^2\vv\rho_0^{n+1}\|_{L^2}^2\).}
In view of \eqref{eq:def of rho 0}, we first have
\begin{align*}
\vv\rho_0^{n+1}
&=\int_0^\tau e^{(\tau-s)\Delta}(\cB- \cB_N)(\vv u_p^L, \vv u_p^L)(t_n+s)\,ds.
\end{align*}
Letting \(I_n=[t_n,t_{n+1}]\), and using H\"older's inequality and \eqref{eq:semi}, we obtain
\beq\label{eq:r 0}
|(\vv\rho_0^{n+1}\,|\, e^{\tau\Delta}\vv{e}_u^n)|
\leq\bigl\|e^{\tau\Delta}\vv e_u^n\bigr\|_{L^2}
\|\vv\rho_0^{n+1}\|_{L^2}\le C\tau \|\vv e_u^n\|_{L^2}
 \sup_{t\in I_n}\|(\cB- \cB_N)(\vv u_p^L, \vv u_p^L)(t)\|_{L^2}.
\eeq
Similarly, we have
\begin{align*}
\|\vv\rho_0^{n+1}\|_{H^1}
\lesssim\tau\sup_{t\in I_n}\|(\cB- \cB_N)(\vv u_p^L, \vv u_p^L)(t)\|_{H^1},
\end{align*}
\begin{align*}
\|\na^2\vv\rho_0^{n+1}\|_{L^2}
&\lesssim\int_0^\tau(\tau-s)^{-\f12}ds\cdot\sup_{s\in[0,\tau]}\bigl\|(\tau-s)^{\f12}\nabla e^{(\tau-s)\Delta}\cdot\na\big[(\cB- \cB_N)(\vv u_p^L, \vv u_p^L)(t_n+s)\big]\bigr\|_{L^2}\\
&\lesssim\tau^{\f12}\sup_{t\in I_n}\|\na(\cB- \cB_N)(\vv u_p^L, \vv u_p^L)(t)\|_{L^2},
\end{align*}
which imply that
\beq\label{eq:r 0a}
\begin{aligned}
&\tau^{-1}\|\vv\rho_0^{n+1}\|_{H^1}^2+\|\na^2\vv\rho_0^{n+1}\|_{L^2}^2\lesssim\tau\sup_{t\in I_n}\|(\cB- \cB_N)(\vv u_p^L, \vv u_p^L)(t)\|_{H^1}^2.
\end{aligned}
\eeq

We now estimate $\sup_{t\in I_n}\|(\cB- \cB_N)(\vv u_p^L, \vv u_p^L)(t)\|_{H^1}$.  Since $\cB_N(\vv f,\vv g)=\Pi_N[\cB(\Pi_N\vv f,\Pi_N\vv g)]$, we have
\begin{align*}
(\cB- \cB_N)(\vv u_p^L, \vv u_p^L)
&=(I-\Pi_{N})\cB(\vv u_p^L,\vv u_p^L) 
+\Pi_N\bigl[\cB\bigl((I-\Pi_N)\vv u_p^L,\vv u_p^L\bigr)+\cB\bigl(\Pi_{N}\vv u_p^L,(I-\Pi_N)\vv u_p^L\bigr)\bigr],
\end{align*}
Using \eqref{eq:Bernstein} and \eqref{eq:s 6},  we get
\begin{align*}
&\|(I-\Pi_{N})\cB(\vv u_p^L,\vv u_p^L)\|_{H^1}
\lesssim(NL^{-1})^{1-m}\|\cB(\vv u_p^L,\vv u_p^L)\|_{H^m}\lesssim(NL^{-1})^{1-m}\|\nabla\vv u_p^L\|_{H^1}\|\nabla\vv u_p^L\|_{H^m},
\end{align*}
\begin{align*}
&\bigl\|\Pi_N\bigl[\cB\bigl((I-\Pi_N)\vv u_p^L,\vv u_p^L\bigr)+\cB\bigl(\Pi_{N}\vv u_p^L,(I-\Pi_N)\vv u_p^L\bigr)\bigr]\bigr\|_{H^1}\\
&\lesssim\|(I-\Pi_N)\na\vv u_p^L\|_{H^1} \|\nabla \vv u_p^L\|_{H^1}\lesssim(NL^{-1})^{1-m}\|\na\vv u_p^L\|_{H^m} \|\na\vv u_p^L\|_{H^1},
\end{align*}
which imply 
\begin{align}\label{eq:b 16}
 \|(\cB- \cB_N)(\vv u_p^L, \vv u_p^L)\|_{H^1} 
 &\lesssim (NL^{-1})^{1-m}\|\na\vv u_p^L\|_{H^1}\|\na\vv u_p^L\|_{H^m}.
\end{align}

Substituting \eqref{eq:b 16} into \eqref{eq:r 0} and \eqref{eq:r 0a}, we obtain
\beq\label{eq:f 3}
\begin{aligned}
2|(\vv\rho_0^{n+1}\,&|\, e^{\tau\Delta}\vv{e}_u^n)|
\lesssim\tau (NL^{-1})^{1-m} \|\vv e_u^n\|_{L^2}
\sup_{t\in I_n}\|\na\vv u_p^L\|_{H^1}\|\na\vv u_p^L\|_{H^m}\\
&\lesssim\tau\sup_{t\in I_n}\|\na\vv u_p^L\|_{H^1}^2\cdot\|\vv e_u^n\|_{L^2}^2+ \tau (NL^{-1})^{2(1-m)}
\sup_{t\in I_n}\|\na\vv u_p^L\|_{H^m}^2,
\end{aligned}\eeq
\beq\label{eq:f 4}
\tau^{-1}\|\vv\rho_0^{n+1}\|_{H^1}^2
+\|\nabla^2\vv\rho_0^{n+1}\|_{L^2}^2
\lesssim\tau (NL^{-1})^{2(1-m)}\sup_{t\in I_n}\bigl(\|\na\vv u_p^L\|_{H^1}^2\|\na\vv u_p^L\|_{H^m}^2\bigr).
\eeq

{\it Step 3.4. Bounds of \( (\vv\rho_1^{n+1}\,| \, e^{\tau\Delta}\vv{e}_u^n)\), \(\tau^{-1}\|\vv\rho_1^{n+1}\|_{H^1}^2\) and \(\|\na^2\vv\rho_1^{n+1}\|_{L^2}^2\).} By the definition of $\vv\rho_1^{n+1}$ in \eqref{eq:def of rho 1} and $\tau=t_{n+1}-t_n$, we have
\begin{align}\label{eq:r1}
\vv\rho_1^{n+1}
=\int_{t_n}^{t_{n+1}}\int_{t_n}^s
 e^{(t_{n+1}-t)\Delta}
 (\p_t-\Delta)\cB_N(\vv u_p^L,\vv u_p^L)(t)\,dt\,ds,
\end{align}
where we used the formula
\[
\frac{d}{dt}\Bigl[e^{(t_{n+1}-t)\Delta}
\cB_N(\vv u_p^L,\vv u_p^L)(t)\Bigr]
=e^{(t_{n+1}-t)\Delta}
(\p_t-\Delta)\cB_N(\vv u_p^L,\vv u_p^L)(t).
\]

In view of \eqref{eq:r1}, using H\"older's inequality and \eqref{eq:semi}, we obtain 
\beq\label{eq:r1 a}
|(\vv\rho_1^{n+1}\,| \, e^{\tau\Delta}\vv{e}_u^n)|
\leq\|e^{\tau\Delta}\vv{e}_u^n\|_{L^2}\|\vv\rho_1^{n+1}\|_{L^2}\lesssim\tau^2\|\vv{e}_u^n\|_{L^2}\sup_{t\in I_n}\|(\p_t-\Delta)\cB_N(\vv u_p^L,\vv u_p^L)(t)\|_{L^2}.
\eeq
Similarly, we have
\begin{align*} 
&\|\vv\rho_1^{n+1}\|_{H^1}
\lesssim\tau^2\sup_{t\in I_n}
\|(\p_t-\Delta)\cB_N(\vv u_p^L,\vv u_p^L)(t)\|_{H^1},\\
\|\na^2\vv\rho_1^{n+1}\|_{L^2}
&\lesssim\int_{t_n}^{t_{n+1}}\int_{t_n}^s
(t_{n+1}-t)^{-1/2}\,dt\,ds\cdot
\sup_{t\in I_n}\|(\p_t-\Delta)\na\cB_N(\vv u_p^L,\vv u_p^L)(t)\|_{L^2}\\
&\lesssim\tau^{3/2}\sup_{t\in I_n}
\|(\p_t-\Delta)\cB_N(\vv u_p^L,\vv u_p^L)(t)\|_{H^1},
\end{align*}
which imply that
\beq\label{eq:r1 b}
\tau^{-1}\|\vv\rho_1^{n+1}\|_{H^1}^2+\|\na^2\vv\rho_1^{n+1}\|_{L^2}^2\lesssim\tau^3\sup_{t\in I_n}
\|(\p_t-\Delta)\cB_N(\vv u_p^L,\vv u_p^L)(t)\|_{H^1}^2.
\eeq 

We now estimate $\sup_{t\in I_n}\|(\p_t-\Delta)\cB_N(\vv u_p^L,\vv u_p^L)(t)\|_{H^1}$. Since  $\p_t\vv u_p^L-\Delta\vv u_p^L=\cB(\vv u_p^L,\vv u_p^L)$ (see \eqref{eq:eq for upl}), by the definition of $\cB_N(\vv f,\vv g)$, and the commutation between the operators $\Pi_N$ and the spatial derivatives, we derive
\begin{align*}
(\p_t-\Delta)\cB_N(\vv u_p^L,\vv u_p^L)
&=\cB_N\bigl(\cB(\vv u_p^L,\vv u_p^L),\vv u_p^L\bigr)
+\cB_N\bigl(\vv u_p^L,\cB(\vv u_p^L,\vv u_p^L)\bigr)
-2\sum_{j=1}^3\cB_N(\p_j\vv u_p^L,\p_j\vv u_p^L).
\end{align*}

Using \eqref{eq:s 6} with $r=1$ and $r=2$, and the fact that  $\|\Pi_Nf\|_{H^j}\leq\|f\|_{H^j}$ for $j\in\Z_{\geq 0}$ , we obtain
\beq\label{eq:b 21}\begin{aligned}
\|(\p_t-\Delta)\cB_N(\vv u_p^L,\vv u_p^L)(t)\|_{H^1}
&\lesssim\|\cB(\vv u_p^L,\vv u_p^L)\|_{H^2}\|\na\vv u_p^L\|_{H^1}+\|\na^2\vv u_p^L\|_{H^1}^2\\
&\lesssim\|\na\vv u_p^L\|_{H^2}^3+\|\na\vv u_p^L\|_{H^2}^2.
\end{aligned}
\eeq

Substituting \eqref{eq:b 21} into \eqref{eq:r1 a} and \eqref{eq:r1 b}, we obtain
\beq\label{eq:f 5}
\begin{aligned}
|(\vv\rho_1^{n+1}\,&|\,e^{\tau\Delta}\vv e_u^n)|
\lesssim\tau^2\|\vv e_u^n\|_{L^2}
\sup_{t\in I_n}\bigl[\|\na\vv u_p^L\|_{H^2}^3+\|\na\vv u_p^L\|_{H^2}^2\bigr]\\
&\lesssim\tau
\sup_{t\in I_n}\|\na\vv u_p^L\|_{H^2}^2\cdot\|\vv e_u^n\|_{L^2}^2+\tau^3\sup_{t\in I_n}\bigl[\|\na\vv u_p^L\|_{H^2}^4+\|\na\vv u_p^L\|_{H^2}^2\bigr],
\end{aligned}\eeq
\begin{align}\label{eq:f 6}
\tau^{-1}\|\vv\rho_1^{n+1}\|_{H^1}^2+\|\na^2\vv\rho_1^{n+1}\|_{L^2}^2
&\lesssim\tau^3\sup_{t\in I_n}\bigl[\|\na\vv u_p^L\|_{H^2}^6+\|\na\vv u_p^L\|_{H^2}^4\bigr].
\end{align}

{\bf Step 4. Closing the error estimates.} Combining the estimates \eqref{eq:f 1}, \eqref{eq:f 2}, \eqref{eq:f 3}, \eqref{eq:f 4},
\eqref{eq:f 5} and \eqref{eq:f 6}, and using $m=k-1\geq2$, we derive from \eqref{eq:s 4} that 
\begin{align*}
&\|\vv e_u^{n+1}\|_{H^2}^2+\Bigl(\f38-C_5\|\vv e_u^n\|_{H^1}-C_6\|\vv e_u^n\|_{H^2}^2\bigr)\cD_n\le
\|\vv e_u^n\|_{H^2}^2+
C\tau\sup_{t\in I_n}\|\na\vv u_p^L(t)\|_{H^2}^2\cdot\|\vv e_u^n\|_{H^2}^2\\
&\qquad\qquad\qquad+C\tau\sup_{t\in I_n}\bigl[\|\na\vv u_p^L\|_{H^{k-1}}^2
\bigl(1+\|\na\vv u_p^L\|_{H^2}^4\bigr)\bigr]\cdot\bigl[(NL^{-1})^{-2(k-2)}+\tau^2\bigr].
\end{align*}
By Lemma \ref{lem:velocity-operator} and $\vv u_p^L=\cK_L\vv w_p^L$, we have $\|\na\vv u_p^L\|_{H^r}\lesssim\|\vv w_p^L\|_{H^r}$ for $r\in\Z_{\geq0}$. 
Using the fact that
$\sup_{t\in I_n}\|\vv w_p^L(t)\|_{H^{k-1}}
\leq\sup_{0\leq t\leq T}\|\vv w_p^L(t)\|_{H^{k-1}}$,
and \eqref{eq:error estimate 2a}, we obtain
\beq\label{eq:b 22}
\begin{aligned}
&\|\vv e_u^{n+1}\|_{H^2}^2+\Bigl(\f38-C_5\|\vv e_u^n\|_{H^1}-C_6\|\vv e_u^n\|_{H^2}^2\bigr)\cD_n
\leq\|\vv e_u^n\|_{H^2}^2
+C_7\tau\sup_{t\in I_n}\|\vv w_p^L(t)\|_{H^2}^2\cdot\|\vv e_u^n\|_{H^2}^2\\
&\qquad\qquad\qquad+\bigl(C_{04}^w+C_8\cE_{0,T}^2\bigr)\tau
\sup_{t\in I_n}\|\vv w_p^L(t)\|_{H^{k-1}}^2
\bigl[(NL^{-1})^{-2(k-2)}+\tau^2\bigr].
\end{aligned}
\eeq

Since $\vv w_p^L|_{t=0}=\na\times(\varphi_L\vv u_0)$ and $\vv w^0=\Pi_N[\na\times(\varphi_L\vv u_0)]$, using $\cK_L\curl=\P_0$, we get $\vv e_u^0=(I-\Pi_N)\P_0(\varphi_L\vv u_0)$, from which and \eqref{eq:Bernstein}, we deduce that
\beq\label{eq:s 2}
\|\vv e_u^0\|_{H^2}^2\leq C(NL^{-1})^{-2(k-2)}\|\varphi_L\vv u_0\|_{H^k}^2\leq C_{05}^w(NL^{-1})^{-2(k-2)}.
\eeq

We now derive the estimate for $\max_{0\leq n\leq M}\|\vv e_u^n\|_{H^2}$
by using a discrete bootstrap argument combined with the discrete Gronwall
inequality. For simplicity, we denote by
\beno
\varepsilon:=(NL^{-1})^{-2(k-2)}+\tau^2\leq 2,
\eeno
\beno
 a_n:=C_7\sup_{t\in I_n}\|\vv w_p^L(t)\|_{H^2}^2,
 \quad
 b_n:=\bigl(C_{04}^w+C_8\cE_{0,T}^2\bigr)
 \sup_{t\in I_n}\|\vv w_p^L(t)\|_{H^{k-1}}^2.
\eeno

For $0\leq J<M$, we assume that
\beq\label{eq:b 24}
\max_{0\leq n\leq J}\bigl(C_5\|\vv e_u^n\|_{H^2}+C_6\|\vv e_u^n\|_{H^2}^2\bigr)\leq\f18.
\eeq
By virtue of \eqref{eq:b 24}, we have $\f38-C_5\|\vv e_u^n\|_{H^1}-C_6\|\vv e_u^n\|_{H^2}^2\geq\f14$. Then
using the notations $\varepsilon,\,a_n,\,b_n$, we derive from \eqref{eq:b 22} that, for $n=0,1,\ldots,J$,
\beq\label{eq:b 25}
\|\vv e_u^{n+1}\|_{H^2}^2
\leq(1+\tau a_n)\|\vv e_u^n\|_{H^2}^2+\tau\varepsilon b_n.
\eeq

Applying the discrete Gronwall inequality to \eqref{eq:b 25} yields
\beq\label{eq:b 25a}
\|\vv e_u^n\|_{H^2}^2
\leq\exp\Bigl(\tau\sum_{j=0}^{n-1}a_j\Bigr)
\Bigl(\|\vv e_u^0\|_{H^2}^2+\tau\varepsilon\sum_{j=0}^{n-1}b_j\Bigr),
\quad 1\leq n\leq J+1.
\eeq
By Lemma~\ref{lem:discrete-sup-H2} and $M\tau=T$, we get
\begin{align*}
\tau\sum_{n=0}^{M-1}a_n
&=C_7\tau\sum_{n=0}^{M-1}
\sup_{t\in I_n}\|\vv w_p^L(t)\|_{H^2}^2
\leq C_{06}^w+C_9\cE_{0,T}^2.
\end{align*}
Similarly, we have $\tau\sum_{n=0}^{M-1}b_n\leq C_{0}^w+C\cE_{0,T}^4$.
Hence, using the fact that
$(1+s^2/2)e^s\leq e^{2s}$ for $s>0$, we derive from
\eqref{eq:b 25a} that
\beq\label{eq:b 26}
\max_{0\leq n\leq J+1}\|\vv e_u^n\|_{H^2}^2
\leq C_{07}^we^{2C_9\cE_{0,T}^2}\e,
\eeq
where $C_{07}^w\geq C_{05}^w$. Using \eqref{eq:b 26a} and $\e\leq 2\e^{\f12}$ for $\e\in(0,2]$, we obtain
\beq\label{eq:b 26a} 
\max_{0\leq n\leq J+1}\bigl(C_5\|\vv e_u^n\|_{H^2}+C_6\|\vv e_u^n\|_{H^2}^2\bigr)\leq
(C_5+2C_6)C_{07}^we^{2C_9\cE_{0,T}^2}\e^{\f12}.
\eeq

Now we choose sufficiently large $N\geq L$ and sufficiently small $\tau$ such that $(C_5+2C_6)C_{07}^we^{2C_9\cE_{0,T}^2}\e^{\f12}\leq\f{1}{16}$, i.e.,
\beno
(NL^{-1})^{-2(k-2)}+\tau^2
\leq[16(C_5+2C_6)C_{07}^w]^{-2}e^{-4C_9\cE_{0,T}^2}.
\eeno
Indeed, for fixed $L\geq L_{0,T}^w$, with $L_{0,T}^w$
determined in Theorem~\ref{thm:t3}, there exist $c_*:=2C_9>1$ and $\wt c_0^w:=16\sqrt2(C_5+2C_6)C_{07}^w>1$ such that for all
\begin{align*}
N\geq N_{0,T,L}^w&:=\bigl(\wt c_0^w e^{c_*\cE_{0,T}^2}\bigr)^{\f{1}{k-2}}L,\quad
0<\tau\leq\tau_{0,T}^w:=\bigl(\wt c_0^w e^{c_*\cE_{0,T}^2}\bigr)^{-1},
\end{align*}
we derive from \eqref{eq:b 26a} that
\beno
\max_{0\leq n\leq J+1}\bigl(C_5\|\vv e_u^n\|_{H^2}+C_6\|\vv e_u^n\|_{H^2}^2\bigr)\leq\f{1}{16}.
\eeno
With these thresholds, \eqref{eq:s 2} and $C_{05}^w\leq C_{07}^w$ also give \eqref{eq:b 24} for $J=0$. The preceding estimate propagates the bound from $J$ to $J+1$, so \eqref{eq:b 26} holds through $n=M$ by induction. 

Consequently, using \eqref{eq:poincare} and $\vv e_w^n=\na\times\vv e_u^n$, we derive from \eqref{eq:b 26} that
\beq\label{eq:b 27}
\begin{aligned}
&\max_{0\leq n\leq M}\bigl(\|\vv e_u^n\|_{W^{1,6}}+\|\vv e_u^n\|_{L^\infty}+\|\vv e_w^{n}\|_{H^1}\bigr)\\
&\leq C\max_{0\leq n\leq M}\|\vv e_u^n\|_{H^2}\leq C_0^we^{C\cE_{0,T}^2}[(NL^{-1})^{-(k-2)}+\tau].
\end{aligned}\eeq

{\bf Step 5. Proof of error estimates \eqref{eq:error}.} Notice that
\begin{align*}
&\vv w(t_n)-\vv w^n=\bigl(\vv w(t_n)-\vv w_p^L(t_n)\bigr)+\vv e_w^{n},\quad \vv u(t_n)-\vv u^n=\bigl(\vv u(t_n)-\vv u_p^L(t_n)\bigr)+\vv e_u^n.
\end{align*}
Using the estimates \eqref{eq:error estimate 2} (for $k\geq3$) and \eqref{eq:b 27} , we obtain 
\beq\label{eq:b 28}
\begin{aligned}
&\max_{0\leq n\leq M}\bigl(\|\vv w(t_n)-\vv w^n\|_{H^1(Q_{2L})}+\|\vv u(t_n)-\vv u^n\|_{W^{1,6}(Q_{2L})}+\|\vv u(t_n)-\vv u^n\|_{L^\infty(Q_{2L})}\bigr)\\
&\leq C_0^w\bigl(e^{C\cE_{0,T}^2}[(NL^{-1})^{-(k-2)}+\tau]+e^{C\cE_{0,T}}L^{-1}\bigr).
\end{aligned}\eeq

{For the solution on the tail region of the large box $Q_{2L}$, since $\vv w=\vv w(1-\varphi_L)$ on $\R^3\setminus Q_{2L}$, we obtain
\begin{align*}
\|\vv w\|_{H^1(\R^3\setminus Q_{2L})}
&\lesssim\|\vv w(1-\varphi_L)\|_{H^1(\R^3)}\\
&\lesssim\|\langle x\rangle^{-1}(1-\varphi_L)\|_{L^\infty}\bigl(\|\langle x\rangle\vv w\|_{L^2}+\|\langle x\rangle\na\vv w\|_{L^2}\bigr)+\|\na\varphi_L\|_{L^\infty}\|\vv w\|_{L^2},
\end{align*}
which along with \eqref{eq:propagation 2a} implies
\beno 
\max_{t\in[0,T]}\|\vv w\|_{H^1(\R^3\setminus Q_{2L})}
\leq C_0^we^{c_1\cE_{0,T}}L^{-1}.
\eeno 
Similarly, since $\vv u=\vv u(1-\varphi_L)$ on $\R^3\setminus Q_{2L}$, we have
\begin{align*}
&\|\vv u\|_{W^{1,6}(\R^3\setminus Q_{2L})}+\|\vv u\|_{L^\infty(\R^3\setminus Q_{2L})}
\lesssim\|\na[\vv u(1-\varphi_L)]\|_{H^1}\\
&\lesssim \|\langle x\rangle^{-1}(1-\varphi_L)\|_{L^\infty}\bigl(\|\langle x\rangle\na\vv u\|_{L^2}+\|\langle x\rangle\na^2\vv u\|_{L^2}\bigr)+\|\na\varphi_L\|_{L^\infty}\|\vv u\|_{H^1}+\|\na^2\varphi_L\|_{L^\infty}\|\vv u\|_{L^2},
\end{align*}
which along with \eqref{eq:div-curl 3} and \eqref{eq:propagation 2a} implies
\beno 
\max_{t\in[0,T]}\bigl(\|\vv u\|_{W^{1,6}(\R^3\setminus Q_{2L})}+\|\vv u\|_{L^\infty(\R^3\setminus Q_{2L})}\bigr)
\leq C_0^we^{c_1\cE_{0,T}}L^{-1}.
\eeno 
These estimates together with \eqref{eq:b 28} establish \eqref{eq:error}.}
Thus, it completes the proof of Theorem \ref{thm:t5}.
\end{proof}

\raggedbottom
\section{Numerical experiments}\label{sec:numerical-illustration}

In this section, we present numerical experiments to illustrate the rates in Theorem~\ref{thm:t5} by comparing numerical vorticities with respect to the box size $L$, the frequency cutoff $N$, and the time step size $\tau$ separately.

\Needspace{14\baselineskip}
\subsection{Experimental setup}\label{subsec:numerical-setup}

\textbf{$\bullet$ Initial data and spatial cutoff.}
We consider the divergence-free initial velocity field
\beq\label{eq:compt 1}
 \vv u_0=\curl A_0,\qquad
 A_0(x)=\bigl(0,0,\rho(x)^{-\beta/2}\sin\sqrt{\rho(x)}\bigr),\qquad
 \rho(x)=1+|x|^2,
\eeq
where the parameter {$\beta>0$} governs the algebraic decay of the initial vorticity. {Denoting by $f$ the third component of $A_0$,} we obtain
\[
 |\partial^\alpha f(x)|\leq C_{\alpha,\beta}\langle x\rangle^{-\beta},
\]
for every multi-index $\alpha$. Since $\vv w_0=\curl\curl A_0$, we have $|\na^j\vv w_0(x)|\lesssim\langle x\rangle^{-\beta}$ for $0\leq j\leq k-1$, and consequently
\[
 \|\langle x\rangle^\gamma\na^j\vv w_0\|_{L^2(\R^3)}^2
 \lesssim 1+\int_1^\infty r^{2+2\gamma-2\beta}\,dr<\infty
 \qquad\text{whenever}\quad \beta>\gamma+\tfrac32.
\]
We choose $\beta=2.51$ and $\beta=3.51$, which satisfy this condition with $\gamma=1$ and $\gamma=2$, respectively; in particular, both initial fields satisfy \eqref{eq:ansatz 2}. Throughout the experiments, we rescale the initial velocity as $\vv u_{0,\ell}(x)=\ell\vv u_0(x/\ell)$ with $\ell=4$. Since $\curl\vv u_{0,\ell}(x)=\vv w_0(x/\ell)$, this fixed rescaling preserves the algebraic decay rates.

We solve scheme~\eqref{eq:scheme} on the periodic cube $Q_{2L}=[-2L,2L]^3$ and denote the discrete vorticity by $\vv w_{N,\tau}^L$. To initialize \eqref{eq:scheme}, we use the tensor-product cutoff $\varphi_L(x)=\prod_{j=1}^{3}\chi(x_j/L)$, where the one-dimensional smooth cutoff function is given by
\[
 \chi(s)=
 \begin{cases}
  1, & |s|\leq 1,\\[2pt]
  \displaystyle\frac{e^{-1/(2-|s|)}}{e^{-1/(2-|s|)}+e^{-1/(|s|-1)}}, & 1<|s|<2,\\[6pt]
  0, & |s|\geq 2.
 \end{cases}
\]
By construction, $\varphi_L\equiv 1$ on $Q_L$ and $\varphi_L\equiv 0$ outside $Q_{2L}$. To approximate $\vv w^0$, we sample $\varphi_L\vv u_{0,\ell}$ on $2(2N+1)$ points per direction, retain the FFT coefficients with $\|\vv k\|_\infty\le N$, and {compute the curl in  Fourier space.} For quadratic products we use a padded FFT length $P>3N$, {so that no aliasing occurs in the retained modes.}

\medskip 

\textbf{$\bullet$ Error measures and diagnostics.}
We compare the computed vorticities in $H^1$ as $L$, $N$, and $\tau$ vary, and record their accumulated $H^2$ norm.
\begin{itemize}
 \item \emph{Two-box difference.} { As the reference, we take the solution on the doubled domain $Q_{4L}$, computed with the same time step and physical frequency cutoff ($N_{2L}=2N_L$). We then define}
 \begin{equation}\label{eq:numerical-cauchy-error}
  E_L(T)^2
  :=\underbrace{\|\vv w_{N_L,\tau}^{L}(T)-\vv w_{N_{2L},\tau}^{2L}(T)\|_{H^1(Q_{2L})}^2}_{E_{\mathrm{in}}^2}
   +\underbrace{\|\vv w_{N_{2L},\tau}^{2L}(T)\|_{H^1(Q_{4L}\setminus Q_{2L})}^2}_{E_{\mathrm{out}}^2}.
 \end{equation}
 Here, $E_{\mathrm{in}}$ and $E_{\mathrm{out}}$ denote the interior difference and the outer-shell norm, respectively. With $N/L$ and $\tau$ fixed, the spectral and temporal terms in \eqref{eq:error} remain fixed as $L$ varies. Thus $E_L$ measures the agreement between the two computations, including { the tail region of the larger box.}
 The reference solution is periodic on $Q_{4L}$, but its restriction
 to $Q_{2L}$ need not be periodic on the smaller cube. We evaluate both
 solutions and their first derivatives from their Fourier representations
 on a common quadrature grid in $Q_{2L}$. The integrals defining
 $E_{\mathrm{in}}$ are then approximated by the tensor-product trapezoidal rule.

 \item \emph{Fourier refinement difference.} At fixed $L$ and $\tau$, and with a reference frequency cutoff $N_{\mathrm{ref}}$, we define
 \begin{equation}\label{eq:numerical-fourier-difference}
  E_N(T):=\|\vv w_{N,\tau}^L(T)-\vv w_{N_{\mathrm{ref}},\tau}^L(T)\|_{H^1(Q_{2L})}.
 \end{equation}

 \item \emph{Time-step difference.} At fixed $L$ and $N$, and with $\tau/2$ as the reference time step, we define
 \begin{equation}\label{eq:numerical-time-difference}
  E_\tau(T):=\|\vv w_{N,\tau}^L(T)-\vv w_{N,\tau/2}^L(T)\|_{H^1(Q_{2L})}.
 \end{equation}

 \item \emph{Accumulated vorticity norm.} To monitor the long-time dissipation of the solution, we also track
 \begin{equation}\label{eq:numerical-energy-diagnostic}
  I_L(T):=\frac{\tau}{2}\sum_{n=0}^{M-1}\left(\|\vv w_{N_L,\tau}^L(t_n)\|_{H^2(Q_{2L})}^2+\|\vv w_{N_L,\tau}^L(t_{n+1})\|_{H^2(Q_{2L})}^2\right),
 \end{equation}
{ where $t_n=n\tau$, $M=T/\tau\in\mathbb{N}$, and the periodic $H^2$ norm is defined by
\[
{\|g\|_{H^2(Q_{2L})}^2=(4L)^{-3}\sum_{\vv k\in\Z^3}(1+|\xi_{\vv k}|^2)^2|g^{(\vv k)}|^2.}
\]}
\end{itemize}

\subsection{Slowly decaying initial data: \texorpdfstring{$\beta=2.51$}{beta=2.51}}
\label{subsec:numerical-slow-tail}

\begin{figure}[!htbp]
\centering
\includegraphics[width=0.95\textwidth,trim=0 28bp 0 0,clip]{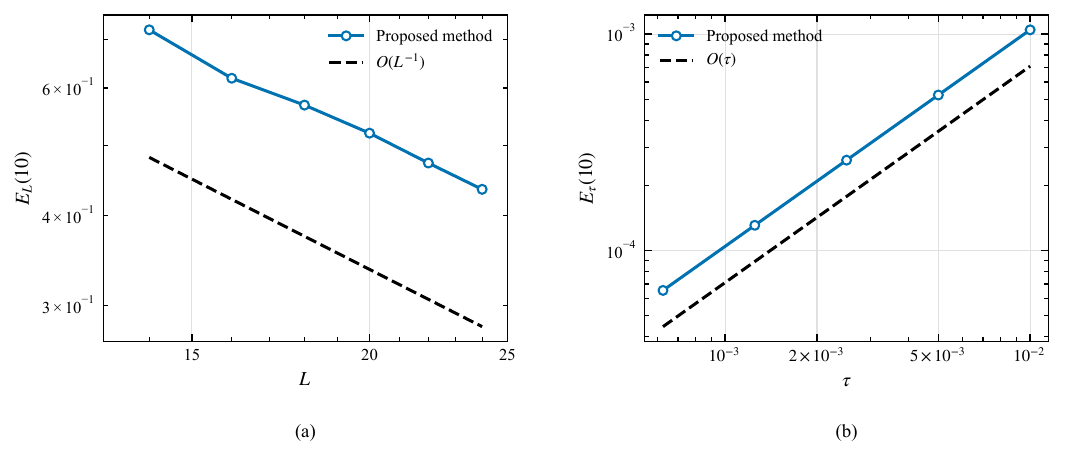}
\caption{Box-size and temporal convergence for $\beta=2.51$.
Left: $E_L(10)$ versus $L$. Right: $E_\tau(10)$ versus $\tau$.
The dashed lines indicate the reference slopes $O(L^{-1})$ and $O(\tau)$, respectively.}
\label{fig:example1-L}
\end{figure}

We first consider the slowly decaying case $\beta=2.51$, which satisfies \eqref{eq:ansatz 2} with $\gamma=1$, and examine the spatial and temporal refinement differences as well as the long-time behavior of the numerical solution. For the box-size convergence test, we fix $N/L=2.5$ and vary $L$. We take six equally spaced values of $L$ from $14$ to $24$ and fix $\tau=0.005$. As shown in the left panel of Figure~\ref{fig:example1-L}, $E_L(10)$ decreases monotonically with $L$ and approaches the $O(L^{-1})$ reference slope for larger boxes, consistent with the box-size error bound in \eqref{eq:error}. For the temporal convergence test, we fix $L=12$ and $N=30$ and vary the time step as $\tau=0.01\times 2^{-j}$ for $j=0,\ldots,4$. The right panel of Figure~\ref{fig:example1-L} shows a reduction in $E_\tau(10)$, closely matching the $O(\tau)$ reference slope, consistent with the first-order temporal accuracy of \eqref{eq:scheme}.

\begin{figure}[!htbp]
\centering
\includegraphics[width=0.90\textwidth]{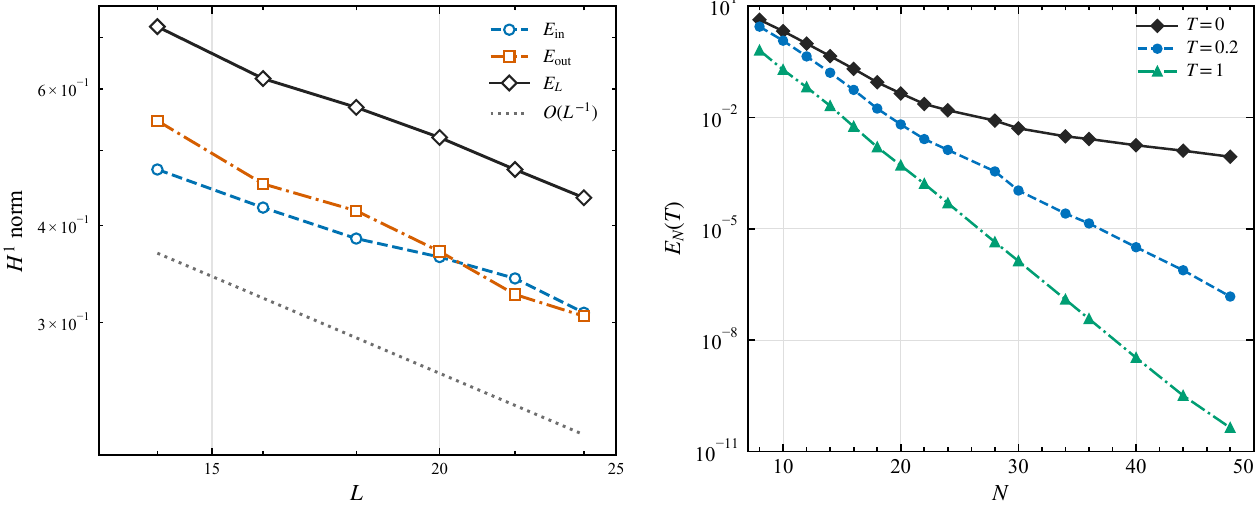}
\caption{Two-box difference decomposition and Fourier convergence for $\beta=2.51$.
Left: interior difference $E_{\mathrm{in}}$, outer-shell norm $E_{\mathrm{out}}$, and total two-box difference $E_L$ at $T=10$, together with an $O(L^{-1})$ reference slope.
Right: $E_N(T)$ at $T=0,0.2,1$ for $L=12$, $\tau=0.005$, and $N_{\mathrm{ref}}=96$.}
\label{fig:example1-domain-and-N}
\end{figure}

Figure~\ref{fig:example1-domain-and-N} shows the interior and outer-shell contributions to the two-box difference in the left panel, and convergence with respect to $N$ in the right panel. 
In the left panel, the interior difference $E_{\mathrm{in}}$ and the outer-shell norm $E_{\mathrm{out}}$ are comparable in magnitude at $T=10$.
To assess the Fourier refinement difference, we fix $L=12$ and $\tau=0.005$, increase $N$ up to $48$, and set $N_{\mathrm{ref}}=96$. 
As displayed in the right panel of Figure~\ref{fig:example1-domain-and-N}, $E_N(T)$ at $T=0,0.2,1$ decays rapidly with $N$. The later-time curves have smaller magnitudes and exhibit steeper decay with $N$. At $T=1$, the curve is nearly linear on the semilogarithmic scale over the displayed range.

\begin{figure}[!htbp]
\centering
\includegraphics[width=0.95\textwidth,trim=0 28bp 0 0,clip]{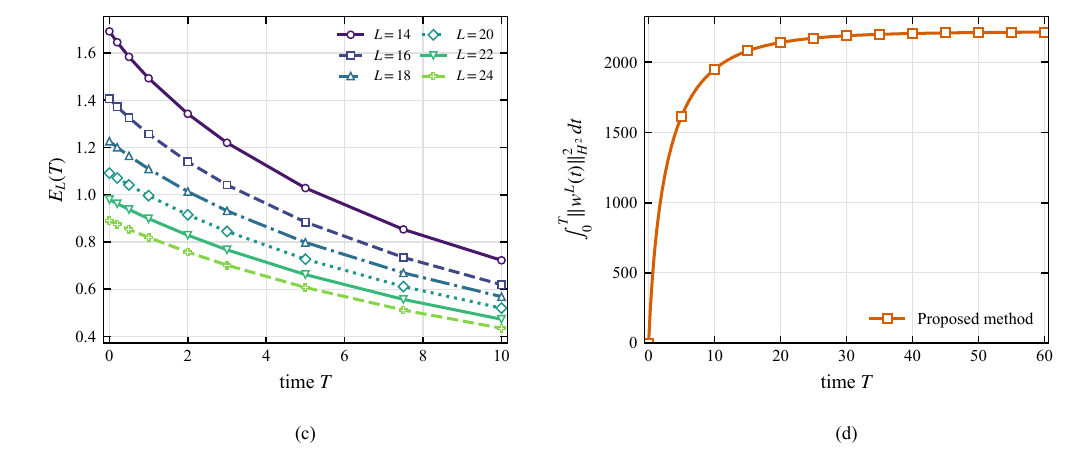}
\caption{Time evolution for $\beta=2.51$.
Left: two-box difference $E_L(T)$ for six values of $L$.
Right: accumulated squared $H^2$ norm $I_{16}(T)$ up to $T=60$.}
\label{fig:example1-evolution}
\end{figure}

Next, we examine the temporal evolution of the two-box difference and the accumulated vorticity norm. {We track $E_L(T)$ up to $T=10$ for the same six box sizes. The } left panel of Figure~\ref{fig:example1-evolution} shows that the difference decays over time and decreases as $L$ increases. For the long-time diagnostic $I_{16}(T)$, computed up to $T=60$ with $L=16$ and $\tau=0.005$, the right panel of Figure~\ref{fig:example1-evolution} reveals rapid initial growth followed by gradual saturation, indicating diminishing contributions from later times.

\begin{figure}[!htbp]
\centering
\includegraphics[width=\textwidth]{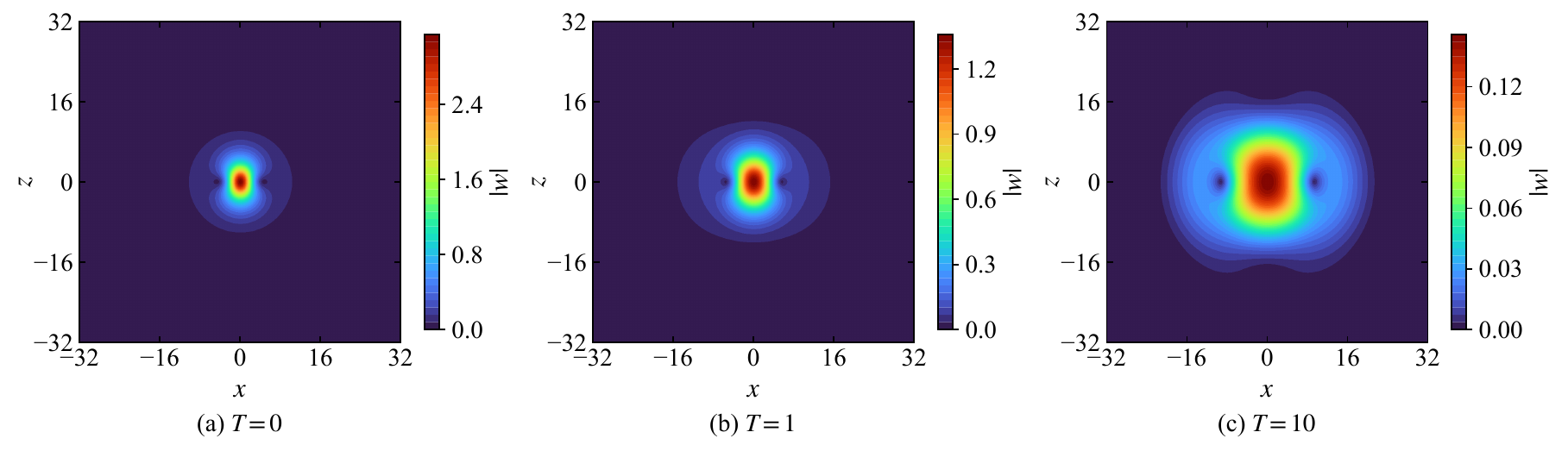}
\par\smallskip
\includegraphics[width=\textwidth]{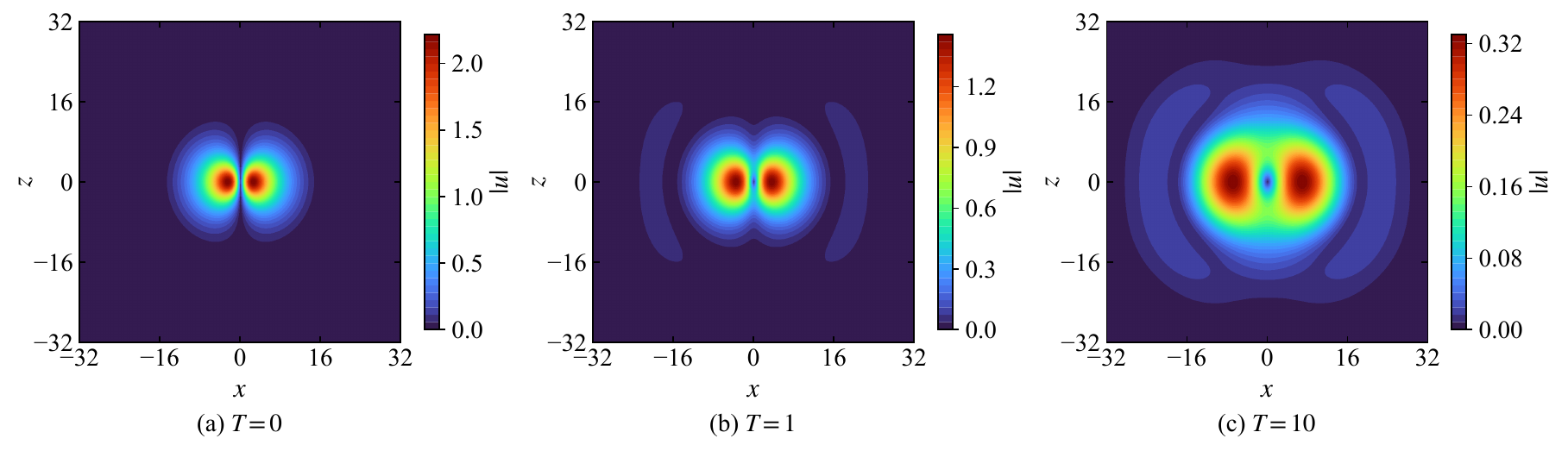}
\caption{Vorticity magnitude (top) and velocity magnitude (bottom) for $\beta=2.51$ on the plane $y=0$ at $T=0,1,10$. Each panel uses its own absolute color scale.}
\label{fig:example1-solution-slices}
\end{figure}

\begin{figure}[!htbp]
\centering
\includegraphics[width=0.45\textwidth]{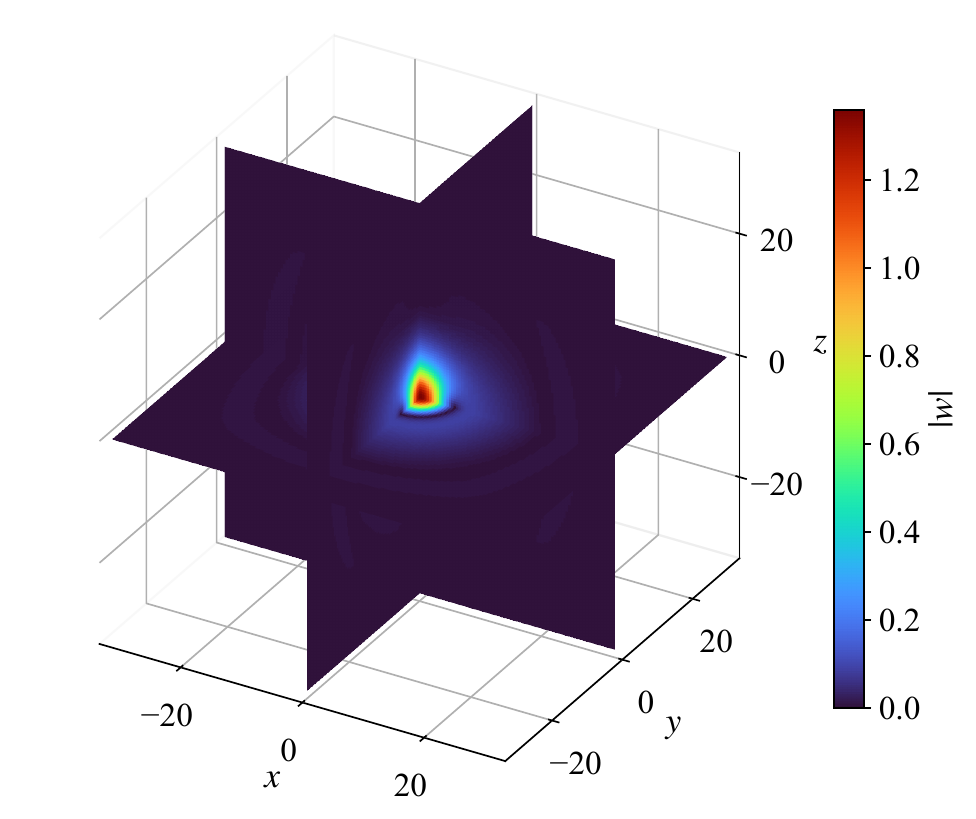}
\hfill
\includegraphics[width=0.45\textwidth]{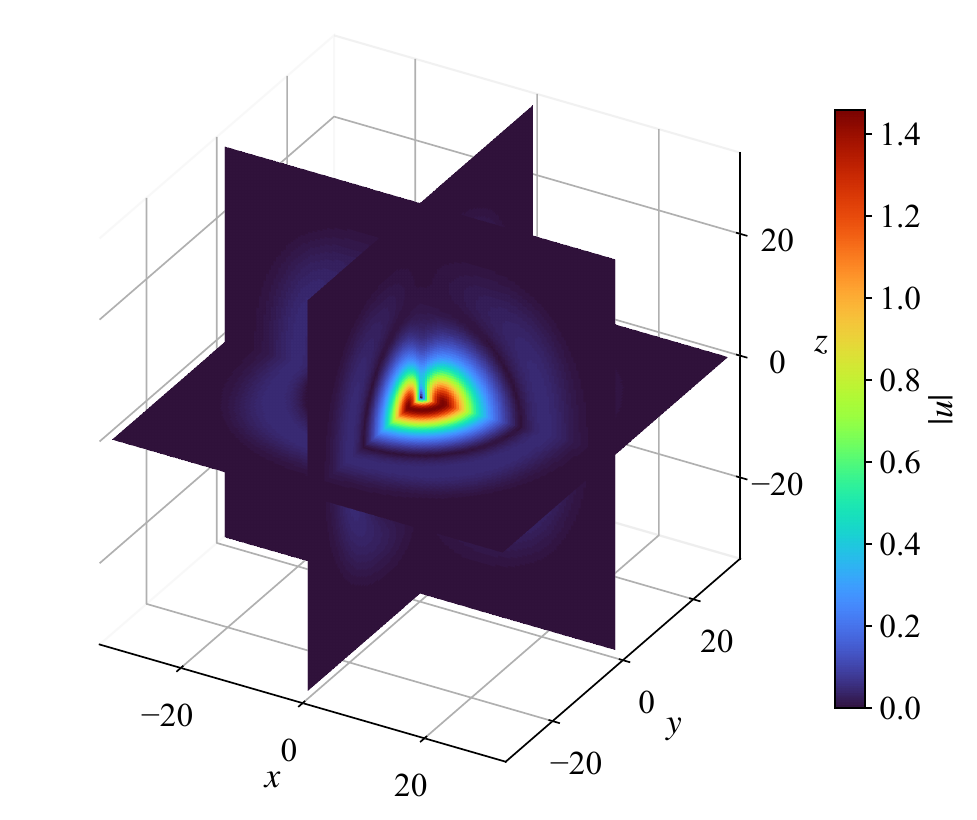}
\caption{Vorticity magnitude (left) and velocity magnitude (right) for $\beta=2.51$ at $T=1$ on the coordinate planes $x=0$, $y=0$, and $z=0$. The three planes share a common color scale within each panel.}
\label{fig:example1-coordinate-slices}
\end{figure}

Finally, to illustrate the flow structure, Figure~\ref{fig:example1-solution-slices} displays the vorticity and velocity magnitudes across the plane $y=0$ in $Q_{32}$ at $T=0,1,10$. As the flow evolves, the central vorticity peak diffuses and weakens, while the two-lobed velocity distribution expands outward with decreasing amplitude. Figure~\ref{fig:example1-coordinate-slices} presents the corresponding three-dimensional structure at $T=1$ on the coordinate planes $x=0$, $y=0$, and $z=0$.

\subsection{Faster-decaying initial data: \texorpdfstring{$\beta=3.51$}{beta=3.51}}
\label{subsec:numerical-faster-tail}

\begin{figure}[!htbp]
\centering
\includegraphics[width=0.95\textwidth,trim=0 28bp 0 0,clip]{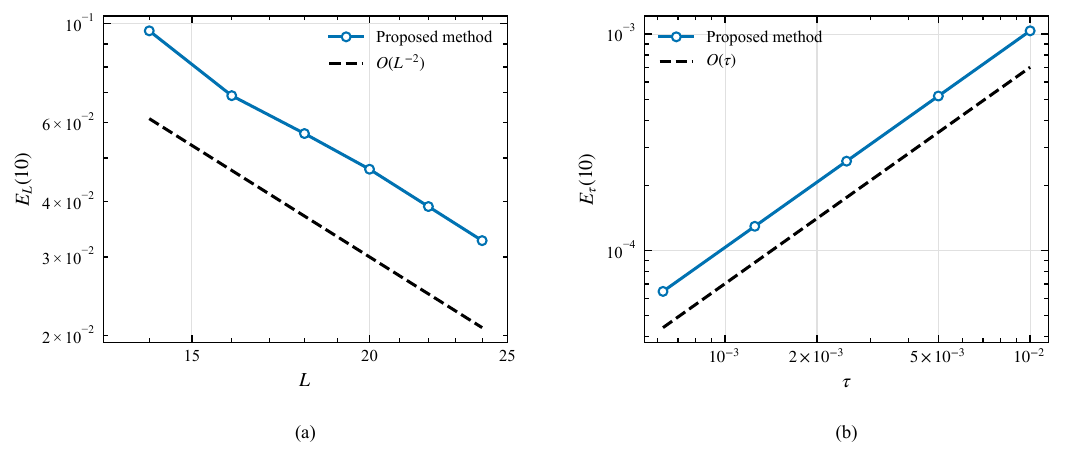}
\caption{Box-size and temporal convergence for $\beta=3.51$.
Left: $E_L(10)$ versus $L$. Right: $E_\tau(10)$ versus $\tau$.
The dashed lines indicate the reference slopes $O(L^{-2})$ and $O(\tau)$, respectively.}
\label{fig:example2-L}
\end{figure}

We next consider the faster-decaying case $\beta=3.51$, for which the initial vorticity satisfies the weighted integrability condition with $\gamma=2$. We repeat the convergence tests and evolution diagnostics of Section~\ref{subsec:numerical-slow-tail} using the same numerical parameters.
As shown in the left panel of Figure~\ref{fig:example2-L}, $E_L(10)$ approaches the $O(L^{-2})$ reference slope for larger boxes. For this datum, $\vv u_{0,\ell}$, $\vv w_{0,\ell}:=\curl\vv u_{0,\ell}$ and $\na\vv w_{0,\ell}$ all belong to $L^2(\R^3,\langle x\rangle^4\,dx)$. Under its strong-solution hypothesis, \cite[Theorem~1.1]{HLXY1} therefore gives an $O(L^{-2})$ continuous-vorticity error on $Q_{2L}$, consistent with the observed two-box slope.
Meanwhile, the right panel of Figure~\ref{fig:example2-L} shows that the time-step difference $E_\tau(10)$ retains the same first-order $O(\tau)$ convergence observed for $\beta=2.51$.

\begin{figure}[!htbp]
\centering
\includegraphics[width=0.90\textwidth]{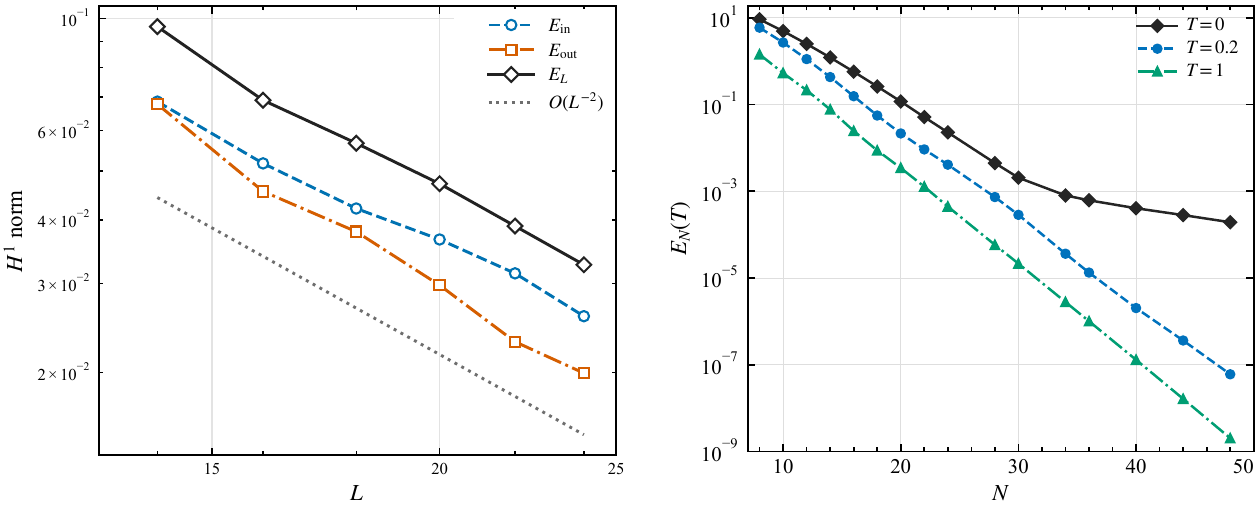}
\caption{Two-box difference decomposition and Fourier convergence for $\beta=3.51$.
Left: interior difference $E_{\mathrm{in}}$, outer-shell norm $E_{\mathrm{out}}$, and total two-box difference $E_L$ at $T=10$, together with an $O(L^{-2})$ reference slope.
Right: $E_N(T)$ at $T=0,0.2,1$ for $L=12$, $\tau=0.005$, and $N_{\mathrm{ref}}=96$.}
\label{fig:example2-domain-and-N}
\end{figure}

Figure~\ref{fig:example2-domain-and-N} displays the decomposition of the two-box difference and the Fourier convergence for this case.
In the left panel, both the interior difference $E_{\mathrm{in}}$ and the outer-shell norm $E_{\mathrm{out}}$ decrease as $L$ increases, and the total two-box difference $E_L(10)$ closely follows the $O(L^{-2})$ reference slope. The right panel shows rapid decay of the Fourier refinement difference $E_N(T)$ at $T=0,0.2,1$. As in the previous example, the later-time curves have smaller magnitudes and exhibit steeper decay with $N$.

\begin{figure}[!htbp]
\centering
\includegraphics[width=0.95\textwidth,trim=0 28bp 0 0,clip]{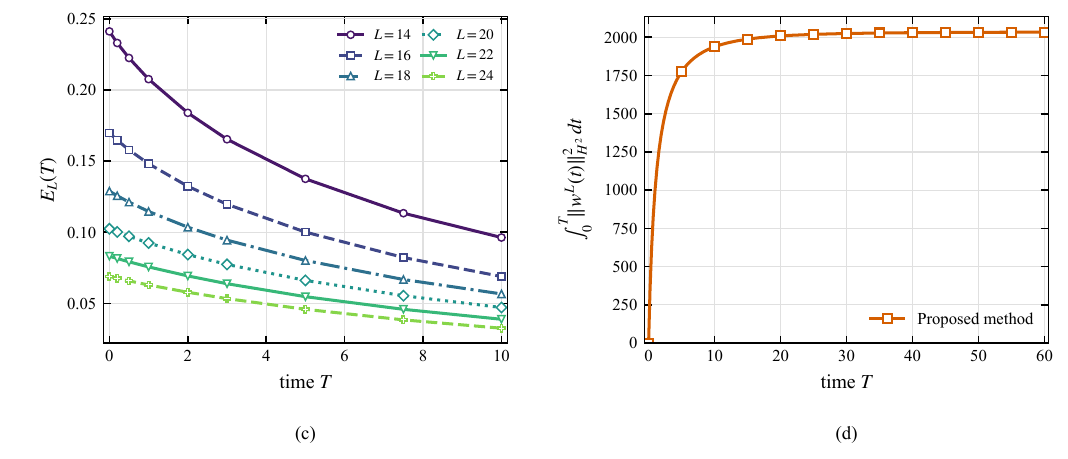}
\caption{Time evolution for $\beta=3.51$.
Left: two-box difference $E_L(T)$ for six values of $L$.
Right: accumulated squared $H^2$ norm $I_{16}(T)$ up to $T=60$.}
\label{fig:example2-evolution}
\end{figure}

Finally, Figure~\ref{fig:example2-evolution} shows qualitatively similar temporal behavior to that observed for $\beta=2.51$: $E_L(T)$ decays over time and decreases systematically with $L$ (left panel), whereas the accumulated squared $H^2$ norm $I_{16}(T)$ grows rapidly at early times before gradually saturating (right panel).

\section*{Acknowledgments} 
The work of L.-B. He was partially supported by the NSFC under grant 12141102 and New Cornerstone Investigator Program 100001127. The work of B. Li was partially supported by the National Natural Science Foundation of China (NSFC project no. 12525111). The work of L. Xu was partially supported by NSFC under grant 12571229.


\begin{thebibliography}{99}
\hypersetup{pdfborder={0 0 0}}
\bibitem{BealeMajda} J.~T.~Beale and A.~Majda,
\href{https://doi.org/10.1090/S0025-5718-1981-0628693-0}{Rates of convergence for viscous splitting of the Navier--Stokes equations},
\textit{Math. Comp.}, \textbf{37} (1981), no.~156, 243--259.

\bibitem{CLWYKdV} J.~Cao, B.~Li, Y.~Wu and F.~Yao,
\href{https://doi.org/10.1137/25M176177X}{Computing rough solutions of the KdV equation below $L^2$},
\textit{SIAM J. Numer. Anal.}, \textbf{64} (2026), no.~4, 1505--1538.

\bibitem{Ch-Ga} J.-Y.~Chemin and I.~Gallagher,
\href{https://doi.org/10.1016/j.ansens.2006.07.002}{On the global wellposedness of the 3-D Navier--Stokes equations with large initial data},
\textit{Ann. Sci. \'Ec. Norm. Sup\'er.}, \textbf{39} (2006), no.~4, 679--698.

\bibitem{CLWFourier} X.~Cheng, Z.~Luo and S.~Wang,
Viscosity-uniform error estimates for a semi-implicit Fourier method in Besov spaces,
preprint (2026), \href{https://arxiv.org/abs/2406.12320v2}{arXiv:2406.12320v2}.

\bibitem{ELiu} W.~E and J.-G.~Liu,
\href{https://doi.org/10.1137/0732047}{Projection method I: Convergence and numerical boundary layers},
\textit{SIAM J. Numer. Anal.}, \textbf{32} (1995), no.~4, 1017--1057.

\bibitem{FOS20} F.~Flandoli, C.~Olivera and M.~Simon,
\href{https://doi.org/10.1137/20M1328993}{Uniform approximation of 2 dimensional Navier--Stokes equation by stochastic interacting particle systems},
\textit{SIAM J. Math. Anal.}, \textbf{52} (2020), no.~6, 5339--5362.

\bibitem{Fujita-Kato} H.~Fujita and T.~Kato,
\href{https://doi.org/10.1007/BF00276188}{On the Navier--Stokes initial value problem. I},
\textit{Arch. Ration. Mech. Anal.}, \textbf{16} (1964), no.~4, 269--315.

\bibitem{GMS} J.~L.~Guermond, P.~Minev and J.~Shen,
\href{https://doi.org/10.1016/j.cma.2005.10.010}{An overview of projection methods for incompressible flows},
\textit{Comput. Methods Appl. Mech. Engrg.}, \textbf{195} (2006), nos.~44--47, 6011--6045.

\bibitem{Guo} B.-Y.~Guo,
\textit{Spectral Methods and Their Applications},
World Scientific, Singapore, 1998.

\bibitem{HLXY1} L.-B.~He, B.~Li, L.~Xu and F.~Yao,
Quantitative error estimates for periodic large-box approximations of incompressible Navier--Stokes flows on $\R^3$,
preprint (2026).

\bibitem{Heywood-Rannacher} J.~G.~Heywood and R.~Rannacher,
\href{https://doi.org/10.1137/0719018}{Finite element approximation of the nonstationary Navier--Stokes problem. I. Regularity of solutions and second-order error estimates for spatial discretization},
\textit{SIAM J. Numer. Anal.}, \textbf{19} (1982), no.~2, 275--311.

\bibitem{HO10} M.~Hochbruck and A.~Ostermann,
\href{https://doi.org/10.1017/S0962492910000048}{Exponential integrators},
\textit{Acta Numer.}, \textbf{19} (2010), 209--286.

\bibitem{ILY} A.~Iserles, B.~Li and F.~Yao,
Convergence of a moving window method for the Schr\"odinger equation with potential on $\R^d$,
preprint (2024), \href{https://arxiv.org/abs/2408.09463}{arXiv:2408.09463}.


\bibitem{Kelliher08} J.~P.~Kelliher,
\href{https://doi.org/10.1007/s00220-007-0388-y}{Expanding domain limit for incompressible fluids in the plane},
\textit{Comm. Math. Phys.}, \textbf{278} (2008), no.~3, 753--773.

\bibitem{KT01} H.~Koch and D.~Tataru,
\href{https://doi.org/10.1006/aima.2000.1937}{Well-posedness for the Navier--Stokes equations},
\textit{Adv. Math.}, \textbf{157} (2001), no.~1, 22--35.

\bibitem{Leray} J.~Leray,
\href{https://doi.org/10.1007/BF02547354}{Sur le mouvement d'un liquide visqueux emplissant l'espace},
\textit{Acta Math.}, \textbf{63} (1934), 193--248.

\bibitem{LRZZ} B.~Li, Q.~Rao, H.~Zhang and Z.~Zhou,
Numerical analysis of 2D Navier--Stokes equations with nonsmooth initial value in the critical space,
\textit{IMA J. Numer. Anal.}, to appear, \href{https://arxiv.org/abs/2510.00393}{arXiv:2510.00393} (2025).

\bibitem{DongLi21} D.~Li,
\href{https://doi.org/10.4208/aam.OA-2021-0003}{Effective maximum principles for spectral methods},
\textit{Ann. Appl. Math.}, \textbf{37} (2021), no.~2, 131--290.

\bibitem{LiSu26} S.~Li and X.~Su,
\href{https://doi.org/10.1090/qam/1730}{Spacetime decay of mild solutions and conditional quantitative transfer of regularity of the incompressible Navier--Stokes equations from $\R^n$ to bounded domains},
\textit{Quart. Appl. Math.}, \textbf{84} (2026), no.~3, 439--463.

\bibitem{MarionTemam} M.~Marion and R.~Temam,
\href{https://doi.org/10.1137/0726063}{Nonlinear Galerkin methods},
\textit{SIAM J. Numer. Anal.}, \textbf{26} (1989), no.~5, 1139--1157.

\bibitem{OpenAINS26} OpenAI,
\href{https://cdn.openai.com/pdf/32d9f210-8b73-45e0-91bc-82a30aef8a9a/navier-stokes.pdf}{Finite time blowup for Navier--Stokes},
preprint (2026).

\bibitem{OpenAIEuler26} OpenAI,
\href{https://cdn.openai.com/pdf/315b36cd-ec98-4023-8342-93345194ece1/euler.pdf}{Finite time blowup for the Euler equation},
preprint (2026).

\bibitem{Ozanski} W.~S.~O\.za\'nski,
\href{https://doi.org/10.1007/s00021-021-00623-w}{Quantitative transfer of regularity of the incompressible Navier--Stokes equations from $\R^3$ to the case of a bounded domain},
\textit{J. Math. Fluid Mech.}, \textbf{23} (2021), no.~4, article~98.

\bibitem{Robinson} J.~C.~Robinson,
\href{https://doi.org/10.1088/1361-6544/ac2673}{Using periodic boundary conditions to approximate the Navier--Stokes equations on $\R^3$ and the transfer of regularity},
\textit{Nonlinearity}, \textbf{34} (2021), no.~11, 7683--7704.

\bibitem{Tao13} T.~Tao,
\href{https://doi.org/10.2140/apde.2013.6.25}{Localisation and compactness properties of the Navier--Stokes global regularity problem},
\textit{Anal. PDE}, \textbf{6} (2013), no.~1, 25--107.

\bibitem{Temam} R.~Temam,
\textit{Navier--Stokes Equations: Theory and Numerical Analysis},
North-Holland, Amsterdam, 1977.

\bibitem{Temam1} R.~Temam,
\textit{Navier--Stokes Equations and Nonlinear Functional Analysis},
2nd ed., SIAM, Philadelphia, 1995.


\bibitem{Wang21NS} C.~Wang,
\href{https://doi.org/10.3934/era.2021019}{Convergence analysis of Fourier pseudo-spectral schemes for three-dimensional incompressible Navier--Stokes equations},
\textit{Electron. Res. Arch.}, \textbf{29} (2021), no.~5, 2915--2944.
\end{thebibliography}
\end{document}